\documentclass[12pt]{amsart}
\usepackage{graphicx}
\usepackage{tikz}
\usetikzlibrary{patterns}
\usepackage{amssymb, amsthm, amsmath}
\usepackage{mathrsfs}
\usepackage[justification=justified]{caption}
\usepackage{hyperref}
\usepackage[letterpaper,margin=1.1in]{geometry}

\definecolor{PTblue}{HTML}{0077BB}
\definecolor{PTmagenta}{HTML}{EE3377}

\newtheorem{theorem}{Theorem}[section]
\newtheorem{proposition}[theorem]{Proposition}
\newtheorem{lemma}[theorem]{Lemma}
\newtheorem{corollary}[theorem]{Corollary}

\theoremstyle{definition}
\newtheorem{definition}[theorem]{Definition}

\theoremstyle{remark}
\newtheorem{remark}[theorem]{Remark}

\newcommand{\Haus}{\mathcal{H}}
\newcommand{\RR}{\mathbb{R}}
\newcommand{\E}{\mathbb{E}}
\newcommand{\hU}{\widehat{U}}
\numberwithin{equation}{section}
\numberwithin{figure}{section}

\def\res{\hbox{ {\vrule height .22cm}{\leaders\hrule\hskip.2cm} } }

\newcommand{\loc}{\mathrm{loc}}

\newcommand{\dist}{\mathop\mathrm{dist}\nolimits}
\newcommand{\spt}{\mathop\mathrm{spt}\nolimits}
\newcommand{\tr}{\mathop\mathrm{tr}\nolimits}

\allowdisplaybreaks[2]
\title[Universal dimension drop]{Universal dimension drop for harmonic measure}
\date{December 9, 2026}
\author{Matthew Badger}
\author{Ritik Jain}
\subjclass[2020]{Primary 31B15, Secondary 28A78, 31B05, 31B25, 35J08, 37A10.}
\keywords{harmonic measure, Hausdorff dimension, dimension drop, Bourgain's constant, Wolff's constant, Green function, subharmonic functions, blow-ups, invariant distributions, gradient trajectories}
\address{Department of Mathematics\\ University of Connecticut\\ Storrs, CT 06269-1009, USA}
\email{matthew.badger@uconn.edu}
\address{Department of Mathematics\\ University of Connecticut\\ Storrs, CT 06269-1009, USA}
\email{ritik.jain@uconn.edu}
\begin{document}

\begin{abstract}
We prove that there is an absolute constant $\delta>0$ such that harmonic measure on every domain in $\RR^n$, $n\geq3$, is carried by a set of Hausdorff dimension less than $n-1+e^{-2}-\delta$. This rules out the conjecture of Bishop and Jones that the sharp dimension drop is $1/(n-1)$. We characterize the dimension of harmonic measure in $\RR^n$ by an attained variational problem on probability distributions on subharmonic functions invariant under rescaling and recentering at typical points of their Riesz measures. At a maximizer the Riesz measures are almost surely exact-dimensional, with this dimension. The characterization yields a new proof of Bourgain's theorem. Using conservation of flux along gradient trajectories, we express the extremal dimension in terms of the average normalized curvature of level sets. A geometric analysis of these potentials gives the uniform dimension drop. We also obtain explicit dimension-dependent bounds, including an upper bound strictly less than $2.083$ in dimension three.
\end{abstract}
\maketitle

\setcounter{tocdepth}{1}
\tableofcontents

\section{Introduction}\label{sec:intro}

Let $\Omega\subsetneq\RR^n$ be a domain, i.e.~a connected, open set, and let $\omega_\Omega=\omega_\Omega^x$ denote harmonic measure on $\partial\Omega$ with pole at $x\in\Omega$. Harmonic measure represents Perron--Wiener--Brelot solutions of the Dirichlet problem for Laplace's equation \cite{GM05,Hel09,AG01,PT26}. On unbounded domains we use harmonic measure on the finite boundary, obtained by exhaustion with bounded domains (so its total mass may be less than one). The \emph{upper Hausdorff dimension} $\overline{\dim}_H\,\mu$ of a locally finite Borel measure $\mu$ is the least Hausdorff dimension of a Borel set carrying $\mu$. By Harnack's inequality, $\overline{\dim}_H\,\omega_\Omega$ is independent of the pole. Bourgain \cite{Bou87} proved that this dimension is bounded away from $n$ by a positive number depending only on $n$. Our first theorem gives an absolute margin below $n-1+e^{-2}$, where $e^{-2}\approx0.1353$.

\begin{theorem}\label{thm:main}
There exists an absolute constant $\delta>0$ such that for every $n\geq3$ and every domain $\Omega\subsetneq\RR^n$ with nonzero harmonic measure,
\[
 \overline{\dim}_H\,\omega_\Omega<n-1+e^{-2}-\delta.
\]
\end{theorem}

In particular, the dimension drop is greater than $1-e^{-2}\approx0.8647$ in every dimension. The proof gives a uniform strict improvement by compactness, without an explicit value of $\delta$.

For $n\geq2$, the \emph{dimension of harmonic measure in $\RR^n$} is the supremum $d_n$ of the upper Hausdorff dimensions of harmonic measure over all domains in $\RR^n$ with nonzero harmonic measure. \emph{Bourgain's constant} is $b_n:=n-d_n$. Thus, Bourgain's theorem asserts that $b_n>0$ for every $n\geq3$. Following Albert, Badger, and Genschaw \cite[\S2]{ABG26}, we also introduce \emph{Wolff's constant}
\begin{equation}\label{eq:bourgain}
 w_n:=d_n-(n-1)=1-b_n.
\end{equation}
Thus, $w_n$ measures how much larger the dimension of harmonic measure in $\RR^n$ is than its value $n-1$ on a half-space. Jones and Wolff \cite{JW88} proved $b_2=1$, or equivalently $w_2=0$, following Makarov's theorem for simply connected domains \cite{Mak85}. The examples of Wolff \cite{Wol95} in $\RR^3$ and Lewis, Verchota, and Vogel \cite{LVV05} in higher dimensions give $w_n>0$ for $n\geq3$. Taking cylinders shows that $b_n$ is nonincreasing and $w_n$ is nondecreasing \cite[\S1]{ABG26}. Write $b_\infty=\lim_n b_n$ and $w_\infty=\lim_n w_n=1-b_\infty$. In terms of Wolff's constant, Theorem \ref{thm:main} asserts that $w_\infty<e^{-2}$.

The method also gives bounds in each fixed dimension.

\begin{theorem}\label{thm:dimensions}
For each $n\geq3$, let $q>2$ be the unique solution of $q^{1/(q-1)}=2(n-1)/n$. Then
\[
 w_n<\frac{n}{4(n-2)q-n}.
\]
Moreover, in low dimensions,
\[
 w_3<0.083,\qquad w_4<0.099,\qquad w_5<0.107.
\]
\end{theorem}

The analytic bound is simpler to prove than Theorem \ref{thm:main} but weaker for large $n$. The three numerical bounds are proved with the help of a finite computation (Appendix \ref{sec:finite-certificates}). Theorem \ref{thm:joined-bound} gives a strict improvement on the formula in every fixed dimension.

While this manuscript was in preparation, Colbrook and Sadeghi announced the bounds $d_3<102/49$ and $d_n<n-1+e^{-2}$ for each $n\geq4$ \cite[Theorem 1.2]{CS26}. Their preprint was released first. We obtained Theorems \ref{thm:main} and \ref{thm:dimensions} independently, before learning of their work. The two proofs are different and are compared at the end of \S\ref{sec:contact-story}. The strict inequalities $w_n<e^{-2}$ for each finite $n$ do not imply the uniform gap $w_\infty<e^{-2}$ of Theorem \ref{thm:main}. In Theorem \ref{thm:dimensions} our bounds for $4\leq n\leq13$ are less than $e^{-2}$, while in dimension three their bound $w_3<4/49$ improves our bound $w_3<0.083$.

The exact value of $w_n$ is open for every $n\geq3$. For example, Grebenkov, Lebedev, Filoche, and Sapoval \cite[Eq.~(11)]{GLFS05} estimated the information dimension of harmonic measure on the concave cubic Koch surface to be $2.007\pm0.002$. It is not known how close this is to the extremal dimension, which in $\RR^3$ is less than $102/49$ by \cite{CS26}.

Bishop \cite[Conjecture 7]{Bis92} proposed the upper bound $\overline{\dim}_H\,\omega_\Omega\leq n-1/(n-1)$. The conjecture that this bound is sharp, or equivalently that $b_n=1/(n-1)$ for all $n\geq3$, is recorded as a conjecture of Bishop and Jones in \cite[\S6, after Question 6.5]{Tol26}. Both Theorem \ref{thm:main} and \cite[Theorem 1.1]{CS26} strictly improve Bishop's proposed upper bound in every dimension $n\geq3$ and rule out the conjectured sharp value.

Earlier quantitative bounds were obtained by refining Bourgain's alternative: at each scale, either the boundary has a large hole, which yields an efficient cover, or the absence of holes creates a barrier that Brownian motion is unlikely to cross. Badger and Genschaw \cite{BG24} obtained the first explicit lower bounds, including $b_3\geq10^{-15}$, $b_4\geq2\times10^{-26}$, and bounds of order $n^{-2n(n-1)}/\log n$ for large $n$. Albert, Badger, and Genschaw \cite{ABG26} improved these bounds to
\[
 b_n\geq(n-1)^{-(2n+6.12\sqrt n)},
\]
which gives $b_3>10^{-5}$ but tends to zero as $n\rightarrow\infty$. Theorem \ref{thm:main} answers the Exponential Bound Challenge of \cite[\S2]{ABG26}, which asks for a bound $b_n\geq10^{-Cn}$, and Theorem \ref{thm:dimensions} answers the One Decimal Challenge, which asks for a proof of $b_3\geq0.1$ or of $b_3\leq0.9$. For packing dimension, Guill\'en-Mola \cite{GM26} constructed, in every dimension $n\geq2$, a bounded domain whose harmonic measure has upper packing dimension $n$.

A second main result, Theorem \ref{thm:variational}, characterizes $d_n$ by an attained variational problem on a space of potentials, without reference to domains. We first explain this characterization, then the identity relating dimension to curvature along gradient trajectories, and finally the geometric counting argument that gives the uniform dimension drop.

\subsection{Green functions and invariant distributions of potentials}\label{sec:outline}

Our first idea is to study the distribution of blow-ups of a Green function at boundary points rather than an individual blow-up. A single limit of rescalings need not be homogeneous, and the apparent vanishing order can oscillate from scale to scale. By averaging the rescalings over centers and logarithmic scales, we obtain an invariant distribution on a space of functions. The mean vanishing order survives this limiting procedure, and the invariances let us transfer information between scales and between typical boundary points.

The simultaneous rescaling of domains, Green functions, and harmonic measures is a powerful tool in free boundary regularity, as in the work of Kenig and Toro \cite{KT99,KT06} and Kenig, Preiss, and Toro \cite[\S3]{KPT09}. Weak compactness of rescaled Green functions on rough domains also plays an important role in the work of Tolsa and Volberg \cite{TV18}. Here we retain the potential and its Riesz measure, but have no geometric hypotheses on the domain and do not seek convergence of the domains themselves.

To see the connection with dimension, recall that in NTA domains the Green function at an interior corkscrew point at scale $r$ is comparable to $r^{2-n}\omega(B(x,r))$ for a distant pole \cite{CFMS81}, \cite[Lemma 4.8]{JK82}. At the level of exponents, dimension $n-\rho$ corresponds to boundary vanishing of order $2-\rho$. This motivates the \emph{extremal vanishing order} $a_n:=2-b_n=1+w_n$. In particular,
\[
 d_n=n-b_n=n-1+w_n=n-2+a_n.
\]
Thus, $a_2=1$ and $a_n$ is nondecreasing with limit $a_\infty:=1+w_\infty=2-b_\infty$.

Without corkscrew points we use Gaussian averages of the Green function. Suppose that $\overline{\dim}_H\,\omega_\Omega>n-\rho$. In \S\ref{sec:modified} we smooth the pole and select a compact part $F$ of the boundary of positive harmonic measure on which $\omega(B(x,r))\leq Cr^{n-\rho}$ for all $x\in F$ and $r>0$. The resulting bounded, compactly supported potential $G\geq0$ vanishes almost everywhere with respect to normalized harmonic measure $\nu$ on $F$. Integrating $\partial_t e^{t\Delta}G=e^{t\Delta}\Delta G$ using the mass bound gives $e^{t\Delta}G(x)\lesssim t^{1-\rho/2}$ at $\nu$-almost every $x$. A further modification gives a pointwise boundary decay estimate (Proposition \ref{lem:green}).

Write $\gamma_n$ for standard Gaussian measure and consider $G(x+r\,\cdot)/\int G(x+rz)\,d\gamma_n(z)$, with a small quadratic-scale correction in \eqref{eq:blowup-family}. Sampling $x$ from $\nu$ and averaging over logarithmic scales gives distributions on normalized potentials. Although doubling estimates are unavailable, the scale average of the Gaussian Rayleigh quotient $\mathcal{R}(u)=\int|\nabla u|^2\,d\gamma_n/\int u^2\,d\gamma_n$, a Gaussian analogue of Almgren's frequency, provides compactness. A separate averaged estimate ensures that the mean vanishing order survives the limit (Proposition \ref{prop:realization}).

\begin{figure}[t]
\begin{center}
\begin{tabular}{@{}c@{\hspace{0.7cm}}c@{}}
\begin{tikzpicture}[>=stealth, every node/.style={font=\small}]
  \def\bdry{(0.00,0.00) -- (0.03,-0.06) -- (0.07,-0.05) -- (0.10,-0.11) -- (0.13,-0.13) -- (0.17,-0.19) -- (0.20,-0.15) -- (0.24,-0.23) --
    (0.27,-0.20) -- (0.30,-0.25) -- (0.34,-0.21) -- (0.37,-0.25) -- (0.40,-0.21) -- (0.44,-0.20) -- (0.47,-0.17) -- (0.50,-0.25) --
    (0.54,-0.23) -- (0.57,-0.19) -- (0.60,-0.23) -- (0.64,-0.29) -- (0.67,-0.37) -- (0.71,-0.40) -- (0.74,-0.35) -- (0.77,-0.36) --
    (0.81,-0.31) -- (0.84,-0.36) -- (0.87,-0.38) -- (0.91,-0.45) -- (0.94,-0.49) -- (0.97,-0.56) -- (1.01,-0.55) -- (1.04,-0.47) --
    (1.07,-0.47) -- (1.11,-0.41) -- (1.14,-0.46) -- (1.18,-0.49) -- (1.21,-0.51) -- (1.24,-0.48) -- (1.28,-0.44) -- (1.31,-0.48) --
    (1.34,-0.42) -- (1.38,-0.44) -- (1.41,-0.38) -- (1.44,-0.46) -- (1.48,-0.49) -- (1.51,-0.53) -- (1.55,-0.52) -- (1.58,-0.55) --
    (1.61,-0.65) -- (1.65,-0.69) -- (1.68,-0.65) -- (1.71,-0.68) -- (1.75,-0.59) -- (1.78,-0.53) -- (1.81,-0.57) -- (1.85,-0.53) --
    (1.88,-0.51) -- (1.91,-0.53) -- (1.95,-0.48) -- (1.98,-0.49) -- (2.02,-0.50) -- (2.05,-0.57) -- (2.08,-0.53) -- (2.12,-0.47) --
    (2.15,-0.42) -- (2.18,-0.36) -- (2.22,-0.42) -- (2.25,-0.37) -- (2.28,-0.40) -- (2.32,-0.42) -- (2.35,-0.47) -- (2.39,-0.48) --
    (2.42,-0.43) -- (2.45,-0.47) -- (2.49,-0.48) -- (2.52,-0.49) -- (2.55,-0.42) -- (2.59,-0.41) -- (2.62,-0.47) -- (2.65,-0.42) --
    (2.69,-0.38) -- (2.72,-0.32) -- (2.75,-0.32) -- (2.79,-0.34) -- (2.82,-0.33) -- (2.86,-0.36) -- (2.89,-0.32) -- (2.92,-0.22) --
    (2.96,-0.19) -- (2.99,-0.15) -- (3.02,-0.22) -- (3.06,-0.16) -- (3.09,-0.18) -- (3.12,-0.18) -- (3.16,-0.25) -- (3.19,-0.24) --
    (3.22,-0.29) -- (3.26,-0.26) -- (3.29,-0.27) -- (3.33,-0.34) -- (3.36,-0.36) -- (3.39,-0.43) -- (3.43,-0.50) -- (3.46,-0.52) --
    (3.49,-0.51) -- (3.53,-0.57) -- (3.56,-0.53) -- (3.59,-0.58) -- (3.63,-0.53) -- (3.66,-0.53) -- (3.70,-0.48) -- (3.73,-0.49) --
    (3.76,-0.45) -- (3.80,-0.36) -- (3.83,-0.32) -- (3.86,-0.27) -- (3.90,-0.32) -- (3.93,-0.27) -- (3.96,-0.22) -- (4.00,-0.17) --
    (4.03,-0.22) -- (4.06,-0.14) -- (4.10,-0.16) -- (4.13,-0.14) -- (4.17,-0.21) -- (4.20,-0.25) -- (4.23,-0.25) -- (4.27,-0.27) --
    (4.30,-0.22) -- (4.33,-0.25) -- (4.37,-0.23) -- (4.40,-0.25) -- (4.43,-0.21) -- (4.47,-0.29) -- (4.50,-0.31) -- (4.54,-0.32) --
    (4.57,-0.36) -- (4.60,-0.28) -- (4.64,-0.28) -- (4.67,-0.26) -- (4.70,-0.32) -- (4.74,-0.30) -- (4.77,-0.28) -- (4.80,-0.31) --
    (4.84,-0.38) -- (4.87,-0.39) -- (4.90,-0.46) -- (4.94,-0.49) -- (4.97,-0.43) -- (5.01,-0.43) -- (5.04,-0.46) -- (5.07,-0.38) --
    (5.11,-0.39) -- (5.14,-0.33) -- (5.17,-0.33) -- (5.21,-0.23) -- (5.24,-0.18) -- (5.27,-0.20) -- (5.31,-0.22) -- (5.34,-0.24) --
    (5.38,-0.18) -- (5.41,-0.18) -- (5.44,-0.25) -- (5.48,-0.29) -- (5.51,-0.31) -- (5.54,-0.26) -- (5.58,-0.27) -- (5.61,-0.22) --
    (5.64,-0.26) -- (5.68,-0.28) -- (5.71,-0.27) -- (5.74,-0.25) -- (5.78,-0.21) -- (5.81,-0.17) -- (5.85,-0.24) -- (5.88,-0.15) --
    (5.91,-0.11) -- (5.95,-0.14) -- (5.98,-0.09) -- (6.01,-0.11) -- (6.05,-0.05) -- (6.08,-0.11) -- (6.11,-0.10) -- (6.15,-0.06) --
    (6.18,-0.10) -- (6.21,-0.07) -- (6.25,-0.10) -- (6.28,-0.15) -- (6.32,-0.12) -- (6.35,-0.01) -- (6.38,0.02) -- (6.42,0.08) --
    (6.45,0.02) -- (6.48,0.07) -- (6.52,0.08) -- (6.55,0.06) -- (6.58,0.07) -- (6.62,0.09) -- (6.65,0.10) -- (6.69,0.07) --
    (6.72,0.12) -- (6.75,0.04) -- (6.79,0.06) -- (6.82,0.07) -- (6.85,-0.03) -- (6.89,0.01) -- (6.92,0.02) -- (6.95,0.03) --
    (6.99,0.02) -- (7.02,0.02) -- (7.05,-0.09) -- (7.09,-0.08) -- (7.12,-0.06) -- (7.16,-0.03) -- (7.19,-0.08) -- (7.22,-0.11) --
    (7.26,-0.22) -- (7.29,-0.22) -- (7.32,-0.16) -- (7.36,-0.20) -- (7.39,-0.18) -- (7.42,-0.20) -- (7.46,-0.16) -- (7.49,-0.24) --
    (7.52,-0.26) -- (7.56,-0.22) -- (7.59,-0.21) -- (7.63,-0.25) -- (7.66,-0.24) -- (7.69,-0.26) -- (7.73,-0.26) -- (7.76,-0.30) --
    (7.79,-0.25) -- (7.83,-0.20) -- (7.86,-0.24) -- (7.89,-0.23) -- (7.93,-0.19) -- (7.96,-0.25) -- (8.00,-0.31) -- (8.03,-0.29) --
    (8.06,-0.30) -- (8.10,-0.23) -- (8.13,-0.25) -- (8.16,-0.25) -- (8.20,-0.24) -- (8.23,-0.20) -- (8.26,-0.24) -- (8.30,-0.17) --
    (8.33,-0.11) -- (8.36,-0.11) -- (8.40,-0.12) -- (8.43,-0.06) -- (8.47,-0.01) -- (8.50,-0.08) -- (8.53,-0.05) -- (8.57,-0.03) --
    (8.60,0.00)}
  \def\Fparta{(1.75,-0.59) -- (1.78,-0.53) -- (1.81,-0.57) -- (1.85,-0.53) -- (1.88,-0.51) -- (1.91,-0.53) -- (1.95,-0.48) -- (1.98,-0.49) --
    (2.02,-0.50) -- (2.05,-0.57) -- (2.08,-0.53) -- (2.12,-0.47) -- (2.15,-0.42) -- (2.18,-0.36) -- (2.22,-0.42) -- (2.25,-0.37) --
    (2.28,-0.40) -- (2.32,-0.42) -- (2.35,-0.47) -- (2.39,-0.48) -- (2.42,-0.43) -- (2.45,-0.47) -- (2.49,-0.48) -- (2.52,-0.49) --
    (2.55,-0.42) -- (2.59,-0.41) -- (2.62,-0.47)}
  \def\Fpartb{(3.63,-0.53) -- (3.66,-0.53) -- (3.70,-0.48) -- (3.73,-0.49) -- (3.76,-0.45) -- (3.80,-0.36) -- (3.83,-0.32) -- (3.86,-0.27) --
    (3.90,-0.32) -- (3.93,-0.27) -- (3.96,-0.22) -- (4.00,-0.17) -- (4.03,-0.22) -- (4.06,-0.14) -- (4.10,-0.16) -- (4.13,-0.14) --
    (4.17,-0.21) -- (4.20,-0.25) -- (4.23,-0.25) -- (4.27,-0.27) -- (4.30,-0.22) -- (4.33,-0.25) -- (4.37,-0.23) -- (4.40,-0.25) --
    (4.43,-0.21) -- (4.47,-0.29) -- (4.50,-0.31) -- (4.54,-0.32) -- (4.57,-0.36) -- (4.60,-0.28) -- (4.64,-0.28) -- (4.67,-0.26) --
    (4.70,-0.32) -- (4.74,-0.30) -- (4.77,-0.28) -- (4.80,-0.31) -- (4.84,-0.38) -- (4.87,-0.39) -- (4.90,-0.46) -- (4.94,-0.49) --
    (4.97,-0.43) -- (5.01,-0.43) -- (5.04,-0.46) -- (5.07,-0.38) -- (5.11,-0.39)}
  \def\Fpartc{(5.85,-0.24) -- (5.88,-0.15) -- (5.91,-0.11) -- (5.95,-0.14) -- (5.98,-0.09) -- (6.01,-0.11) -- (6.05,-0.05) -- (6.08,-0.11) --
    (6.11,-0.10) -- (6.15,-0.06) -- (6.18,-0.10) -- (6.21,-0.07) -- (6.25,-0.10) -- (6.28,-0.15) -- (6.32,-0.12) -- (6.35,-0.01) --
    (6.38,0.02) -- (6.42,0.08) -- (6.45,0.02) -- (6.48,0.07) -- (6.52,0.08) -- (6.55,0.06) -- (6.58,0.07)}
  \draw[black!55] \bdry;
  \draw[PTblue, line width=1.5pt] \Fparta;
  \draw[PTblue, line width=1.5pt] \Fpartb;
  \draw[PTblue, line width=1.5pt] \Fpartc;
  \node[PTblue] at (2.08,-0.95) {$F$};
  \node[black!60] at (8.2,0.26) {$\partial\Omega$};
  \draw[dashed] (4.43,-0.21) circle (1.900);
  \draw[dashed] (4.43,-0.21) circle (0.950);
  \draw[dashed] (4.43,-0.21) circle (0.475);
  \fill (4.43,-0.21) circle (1.6pt) node[below=7pt] {$x$};
  \draw[->] (4.43,-0.21) -- ++(52:1.900) node[pos=0.72, left=1pt] {$r$};
  \begin{scope}
    \clip (0.58,2.44) rectangle (2.78,4.64);
    \draw[black!55, shift={(1.684,3.541)}, scale=0.4316, shift={(-4.434,0.209)}] \bdry;
    \draw[PTblue, line width=1.5pt, shift={(1.684,3.541)}, scale=0.4316, shift={(-4.434,0.209)}] \Fparta;
    \draw[PTblue, line width=1.5pt, shift={(1.684,3.541)}, scale=0.4316, shift={(-4.434,0.209)}] \Fpartb;
    \draw[PTblue, line width=1.5pt, shift={(1.684,3.541)}, scale=0.4316, shift={(-4.434,0.209)}] \Fpartc;
    \draw[dashed] (1.68,3.54) circle (0.82);
    \fill (1.68,3.54) circle (1.6pt);
  \end{scope}
  \draw (0.58,2.44) rectangle (2.78,4.64);
  \node[above] at (1.68,4.64) {$U_{x,t}$};
  \draw[densely dotted] (4.43,-0.21) ++(128:1.900) -- (1.68,2.44);
  \begin{scope}
    \clip (3.33,2.44) rectangle (5.53,4.64);
    \draw[black!55, shift={(4.434,3.541)}, scale=0.8632, shift={(-4.434,0.209)}] \bdry;
    \draw[PTblue, line width=1.5pt, shift={(4.434,3.541)}, scale=0.8632, shift={(-4.434,0.209)}] \Fparta;
    \draw[PTblue, line width=1.5pt, shift={(4.434,3.541)}, scale=0.8632, shift={(-4.434,0.209)}] \Fpartb;
    \draw[PTblue, line width=1.5pt, shift={(4.434,3.541)}, scale=0.8632, shift={(-4.434,0.209)}] \Fpartc;
    \draw[dashed] (4.43,3.54) circle (0.82);
    \fill (4.43,3.54) circle (1.6pt);
  \end{scope}
  \draw (3.33,2.44) rectangle (5.53,4.64);
  \node[above] at (4.43,4.64) {$U_{x,t/4}$};
  \draw[densely dotted] (4.43,-0.21) ++(90:0.950) -- (4.43,2.44);
  \begin{scope}
    \clip (6.08,2.44) rectangle (8.28,4.64);
    \draw[black!55, shift={(7.184,3.541)}, scale=1.7263, shift={(-4.434,0.209)}] \bdry;
    \draw[PTblue, line width=1.5pt, shift={(7.184,3.541)}, scale=1.7263, shift={(-4.434,0.209)}] \Fparta;
    \draw[PTblue, line width=1.5pt, shift={(7.184,3.541)}, scale=1.7263, shift={(-4.434,0.209)}] \Fpartb;
    \draw[PTblue, line width=1.5pt, shift={(7.184,3.541)}, scale=1.7263, shift={(-4.434,0.209)}] \Fpartc;
    \draw[dashed] (7.18,3.54) circle (0.82);
    \fill (7.18,3.54) circle (1.6pt);
  \end{scope}
  \draw (6.08,2.44) rectangle (8.28,4.64);
  \node[above] at (7.18,4.64) {$U_{x,t/16}$};
  \draw[densely dotted] (4.43,-0.21) ++(52:0.475) -- (7.18,2.44);
\end{tikzpicture}
&
\begin{tikzpicture}[>=stealth, every node/.style={font=\small}]
  \draw[PTblue, line width=1.1pt] (0.00,0.00) -- (0.04,0.08) -- (0.09,0.04) -- (0.13,-0.02) -- (0.17,-0.07) -- (0.22,-0.06) -- (0.26,-0.05) -- (0.31,-0.02) --
    (0.35,-0.01) -- (0.39,0.01) -- (0.44,-0.04) -- (0.48,-0.10) -- (0.52,-0.08) -- (0.57,-0.07) -- (0.61,-0.08) -- (0.66,-0.05) --
    (0.70,-0.03) -- (0.74,-0.04) -- (0.79,-0.09) -- (0.83,-0.15) -- (0.88,-0.14) -- (0.92,-0.18) -- (0.96,-0.14) -- (1.01,-0.10) --
    (1.05,-0.03) -- (1.09,0.01) -- (1.14,-0.05) -- (1.18,0.00) -- (1.22,0.09) -- (1.27,0.11) -- (1.31,0.09) -- (1.36,0.01) --
    (1.40,-0.03) -- (1.44,-0.12) -- (1.49,-0.11) -- (1.53,-0.16) -- (1.57,-0.09) -- (1.62,-0.07) -- (1.66,-0.13) -- (1.71,-0.17) --
    (1.75,-0.27) -- (1.79,-0.30) -- (1.84,-0.29) -- (1.88,-0.23) -- (1.92,-0.21) -- (1.97,-0.17) -- (2.01,-0.18) -- (2.06,-0.20) --
    (2.10,-0.33) -- (2.14,-0.25) -- (2.19,-0.29) -- (2.23,-0.35) -- (2.27,-0.39) -- (2.32,-0.33) -- (2.36,-0.40) -- (2.41,-0.40) --
    (2.45,-0.51) -- (2.49,-0.48) -- (2.54,-0.48) -- (2.58,-0.46) -- (2.62,-0.54) -- (2.67,-0.48) -- (2.71,-0.42) -- (2.76,-0.39) --
    (2.80,-0.34) -- (2.84,-0.35) -- (2.89,-0.29) -- (2.93,-0.26) -- (2.97,-0.33) -- (3.02,-0.38) -- (3.06,-0.35) -- (3.11,-0.35) --
    (3.15,-0.24) -- (3.19,-0.18) -- (3.24,-0.20) -- (3.28,-0.14) -- (3.32,-0.15) -- (3.37,-0.10) -- (3.41,-0.05) -- (3.46,-0.01) --
    (3.50,-0.06) -- (3.54,-0.16) -- (3.59,-0.15) -- (3.63,-0.18) -- (3.67,-0.14) -- (3.72,-0.10) -- (3.76,-0.01) -- (3.81,-0.03) --
    (3.85,-0.03) -- (3.89,-0.02) -- (3.94,0.08) -- (3.98,0.02) -- (4.02,0.06) -- (4.07,-0.00) -- (4.11,-0.02) -- (4.16,0.00) --
    (4.20,-0.07) -- (4.24,-0.04) -- (4.29,-0.13) -- (4.33,-0.10) -- (4.38,-0.13) -- (4.42,-0.14) -- (4.46,-0.14) -- (4.51,-0.17) --
    (4.55,-0.13) -- (4.59,-0.07) -- (4.64,-0.13) -- (4.68,-0.11) -- (4.72,-0.09) -- (4.77,0.03) -- (4.81,0.10) -- (4.86,0.05) --
    (4.90,0.12) -- (4.94,0.10) -- (4.99,0.15) -- (5.03,0.23) -- (5.07,0.22) -- (5.12,0.20) -- (5.16,0.11) -- (5.21,0.18) --
    (5.25,0.16) -- (5.29,0.10) -- (5.34,0.00) -- (5.38,-0.01) -- (5.42,-0.01) -- (5.47,0.02) -- (5.51,0.03) -- (5.56,0.06) --
    (5.60,0.00);
  \node[PTblue] at (0.35,0.40) {$\spt\mu_u$};
  \draw[densely dotted, black!60] (2.55,2.55) circle (0.90);
  \draw[densely dotted, black!60] (2.55,2.55) circle (1.80);
  \draw[densely dotted, black!60] (2.55,2.55) circle (2.70);
  \draw[->, thick] (1.49,-0.11) -- (2.55,2.55);
  \draw[->, thick, PTmagenta] (4.29,-0.13) -- (2.55,2.55) node[pos=0.5, right=2pt] {$z-b$};
  \fill (1.49,-0.11) circle (1.6pt) node[below left=1pt] {$0$};
  \fill[PTmagenta] (4.29,-0.13) circle (1.6pt) node[above right=1pt] {$b$};
  \fill (2.55,2.55) circle (1.6pt) node[above=2pt] {$z$};
\end{tikzpicture}\\[2pt]
(a) & (b)
\end{tabular}
\end{center}
\caption{The two operations behind the invariant distributions. (a) At a center $x\in F$, the potential is magnified at the spatial scales $r=\sqrt{2t}$ and normalized by its Gaussian mean. Averaging over centers and logarithmic scales gives a probability distribution on normalized potentials. (b) In normalized coordinates, the observation point $z$ is kept and the origin is moved from $0$ to a point $b\in\spt\mu_u$, chosen with weight proportional to $e^{-|z-b|^2/2}$ against $\mu_u$. The observation point has coordinate $z-b$ in the recentered potential.}
\label{fig:blowups}
\end{figure}
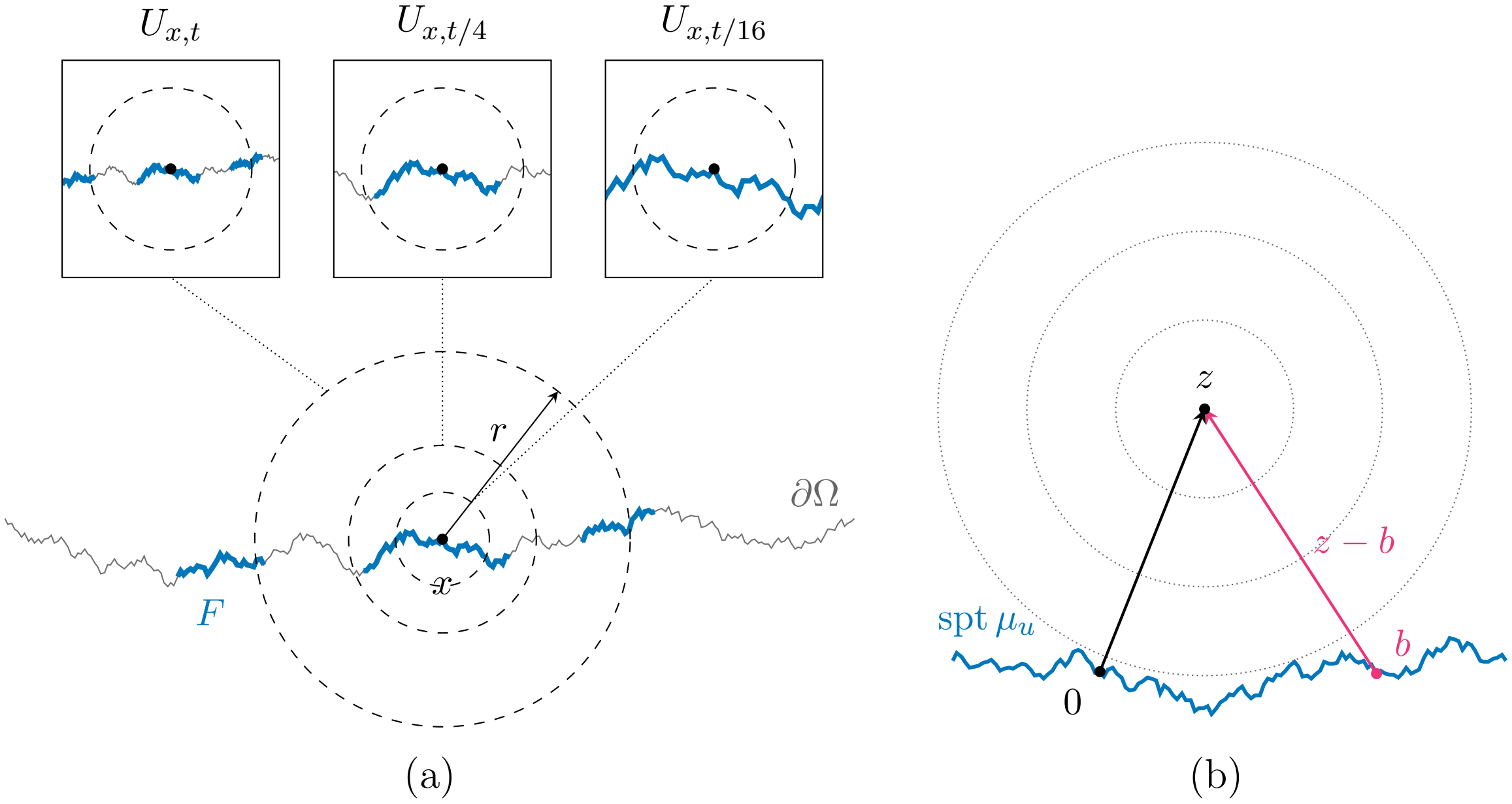

As $T\rightarrow\infty$, a subsequence converges to a distribution $\Pi$ that is invariant under dilation and recentering (Figure \ref{fig:blowups}). Dilating and normalizing again simply shifts the interval of logarithmic scales. Recentering comes from the following observation: if $x$ is sampled from $\nu$ and $y$ from the Gaussian centered at $x$, then resampling $x$ conditional on $y$ preserves the joint distribution. In normalized coordinates, sample $z$ from $\gamma_n$, choose a new origin $b$ from the Riesz measure $\mu_u=\Delta u$ with weight proportional to $e^{-|z-b|^2/2}$, and renormalize the translated potential. The recentered potential together with $z-b$ has the same joint distribution as the original potential together with $z$. The other parts of the Laplacian disappear in the rescalings, and for nonconstant limiting potentials, $u\geq0$, $\Delta u\geq0$, $u\Delta u=0$, and $0\in\spt\Delta u$. Dilation invariance recovers growth exponents by ergodic arguments, while recentering transfers information at the origin to typical Riesz points. The domain no longer enters the problem. In the half-space example the distribution is concentrated on $u(z)=\sqrt{2\pi}(z_n)_+$, whereas for a general domain the limits can vary with center and scale.

Let $\mathcal{P}_n$ be the class of probability distributions on nonconstant, nonnegative subharmonic potentials in $L^2(\gamma_n)$, normalized by $\int u\,d\gamma_n=1$ and satisfying the two invariances (Definition \ref{def:admissible}). For $\Pi\in\mathcal{P}_n$ put $M_u(r)=\int u(rz)\,d\gamma_n(z)$ and $D_u=\mathsf{P}_1\mu_u$, where $\mathsf{P}_1$ denotes convolution with the standard Gaussian density. Define the mean vanishing order $\mathcal{G}$ and the Fisher information $\mathcal{I}$, the latter a Gaussian average of the squared logarithmic gradient of the smoothed Riesz measure, by
\[
 \mathcal{G}(\Pi)=\int\frac{-\log M_u(1/2)}{\log 2}\,d\Pi(u),\qquad
 \mathcal{I}(\Pi)=\iint|\nabla\log D_u(z)|^2\,d\gamma_n(z)\,d\Pi(u).
\]
Since $M_u(1)=1$ and $\Pi$ is dilation invariant, $\mathcal{G}(\Pi)$ is the mean exponent of $M_u$ over each dyadic step. For example, for volume measure on a $k$-plane through zero, Gaussian smoothing gives a density whose logarithmic gradient is minus the normal projection of $z$, and the Gaussian integral of its squared norm is $n-k$. Recall that a measure $\mu$ is \emph{exact-dimensional} of dimension $s$ if $\log\mu(B(x,r))/\log r\rightarrow s$ as $r\downarrow0$ for $\mu$-almost every $x$. For $\Pi$-almost every $u$, the Riesz measure $\mu_u$ is exact-dimensional, with a dimension that can depend on $u$; $\mathcal{I}(\Pi)$ is their mean codimension. Put $d_u:=D_u(0)=M_u'(1)$.

\begin{theorem}[Variational characterization]\label{thm:variational}
For every $n\geq3$,
\[
 \begin{aligned}
 d_n&=n-2+\max_{\Pi\in\mathcal{P}_n}\mathcal{G}(\Pi),\\
 b_n&=\min_{\Pi\in\mathcal{P}_n}\mathcal{I}(\Pi).
 \end{aligned}
\]
Both extrema are attained. In fact, letting $U$ denote a potential sampled from $\Pi$, we have
\[
 a_n=\max_{\Pi\in\mathcal{P}_n}\mathcal{G}(\Pi)=\max_{\Pi\in\mathcal{P}_n}\E_\Pi d_U
 =\max_{\Pi\in\mathcal{P}_n}\E_\Pi\mathcal{R}(U).
\]
For every distribution attaining $a_n$, almost surely $\mu_U$ is exact-dimensional of dimension $d_n$, and $M_U(r)=r^{a_n+o(1)}$ as $r\rightarrow0$ and as $r\rightarrow\infty$.
\end{theorem}

For every $\Pi\in\mathcal{P}_n$, the mean Rayleigh quotient and the mean of $d_u$ equal $\mathcal{G}(\Pi)=2-\mathcal{I}(\Pi)$ (Theorem \ref{thm:growth}). A Frostman exponent $n-\rho$ gives an invariant distribution with mean vanishing order at least $2-\rho$. For the converse, the maximum principle and Kato's inequality compare the Riesz measure restricted to any compact subset of a potential's zero set with harmonic measure on an auxiliary bounded domain (Proposition \ref{prop:dimension-comparison}). By the ergodic theorem the Gaussian growth exponents at zero and infinity agree almost surely. Recentering and the comparison of Gaussian averages with ball masses in \S\ref{sec:modified} identify this common exponent $\alpha(u)$ with the dimension of $\mu_u$ minus $n-2$ (Proposition \ref{prop:local-dimension}). The comparison with domains implies $\alpha(u)\leq a_n$. At a maximizing distribution its mean is $a_n$, so $\alpha(u)=a_n$ almost surely. Whether a domain attains $d_n$ is a separate question.

As a first application of the variational characterization, we obtain a new proof of Bourgain's theorem that $b_n>0$ for every $n\geq3$. Indeed, the Fisher information is positive for every invariant distribution. If it vanished, the Riesz measure of almost every potential would be a positive multiple of Lebesgue measure, contradicting $u\mu_u=0$ and $\int u\,d\gamma_n=1$. Attainment of the minimum therefore implies strict positivity (see \S\ref{sec:extremal}).

Carleson \cite{Car85} and Wolff \cite{Wol95} used invariant measures in recursive constructions of harmonic measure. In Wolff's snowflakes a shift supplied by the construction allows the use of ergodic and entropy theorems (see also \cite[\S7, Lemmas 7.3--7.4]{LNV13}). Here dilation acts on the normalized potentials of arbitrary domains.

The recentering identity is related to tangent distributions of measures, introduced for self-similar measures by Bandt \cite{Ban92} and Graf \cite{Gra95}. M\"orters and Preiss \cite{MP98} established a Palm property for $s$-dimensional tangent distributions, relating their law at the origin to their law at typical points of the measure. Hochman \cite[Theorem 1.7]{Hoc10} proved that mass-normalized tangent distributions at typical points are scale invariant and quasi-Palm (recentering preserves null sets), hence are fractal distributions (see also \cite[Theorem 1.3]{KSS15s}). In \S\ref{sec:extremal} we recover this property for the Riesz measures of our invariant potentials. Keeping the potential and using an exact Gaussian recentering identity also lets us relate dimension to growth at infinity and follow its gradient.

\subsection{From boundary decay to gradient flux}\label{sec:gradient-story}

The equality of the exponents at zero and infinity in Theorem \ref{thm:variational} is the starting point for our second idea. Following gradient trajectories of an extremal potential allows us to recover this common exponent from a single local geometric quantity: the normalized second derivative in the gradient direction.

We now observe a potential at points where it is positive and has nonzero gradient, rather than at a point where it vanishes. Write $V$ for a positive multiple of an extremal potential; the Gaussian normalization is no longer natural at such points. At a point $x$ with $V(x)>0$ and $|\nabla V(x)|>0$, the natural length scale is the \emph{gradient length} $\ell(x)=V(x)/|\nabla V(x)|$. The normalized potential is
\[
 \phi_x(y)=\frac{V(x+\ell(x)y)}{V(x)}.
\]
Thus, $\phi_x(0)=|\nabla\phi_x(0)|=1$. Let $\kappa$ denote the second derivative of $\phi_x$ in its gradient direction at zero. At almost every observation point the heat-limit Hessian has trace zero, by singularity of the Riesz measure. Thus, $\kappa$ is also minus the sum of the principal curvatures of the level surface, in units of $\ell(x)$. The potentials need not be smooth, so these curvatures are defined by heat regularization (Remark \ref{rem:level-geometry}).

The appropriate weighting of the observation points comes from conservation of gradient flux. Brelot and Choquet \cite[Theorem 23]{BC51} studied Green lines, the trajectories orthogonal to the equipotentials of a Green function. The coarea formula identifies $|\nabla V|^2/V\,dx$ with level-surface flux $|\nabla V|\,d\Haus^{n-1}$ integrated in log potential $s=\log V$. Level curves and their orthogonal trajectories also enter the construction of good elliptic operators by David and Mayboroda \cite[\S\S2--4]{DM21}. Here the operator is fixed. Starting from the extremal distribution $\Pi$, we construct a $\sigma$-finite measure $\mathcal{M}$ on potentials that is invariant under translations. Under the weight $|\nabla V(0)|^2/V(0)$, the pair $(\log V(0),\log\ell(0))$ is distributed as a multiple of Lebesgue measure, and independently of them the normalized potential $\phi_0$ has a probability distribution $\mathfrak{f}$, the \emph{flux law} (Figure \ref{fig:observations}).

Parametrize a gradient trajectory $x_s$ by $V(x_s)=e^sV(x_0)$ and renormalize the potential at each $x_s$ as above. The resulting process of normalized potentials is stationary, with distribution $\mathfrak{f}$ at each time (Proposition \ref{prop:flux}). For example, when $V(x)=(x_n)_+$, the normalized potential is always $\phi_x(y)=(1+y_n)_+$, regardless of the height of the observation point. In general, it is the distribution of the functions, not the functions themselves, that is preserved along the flow.

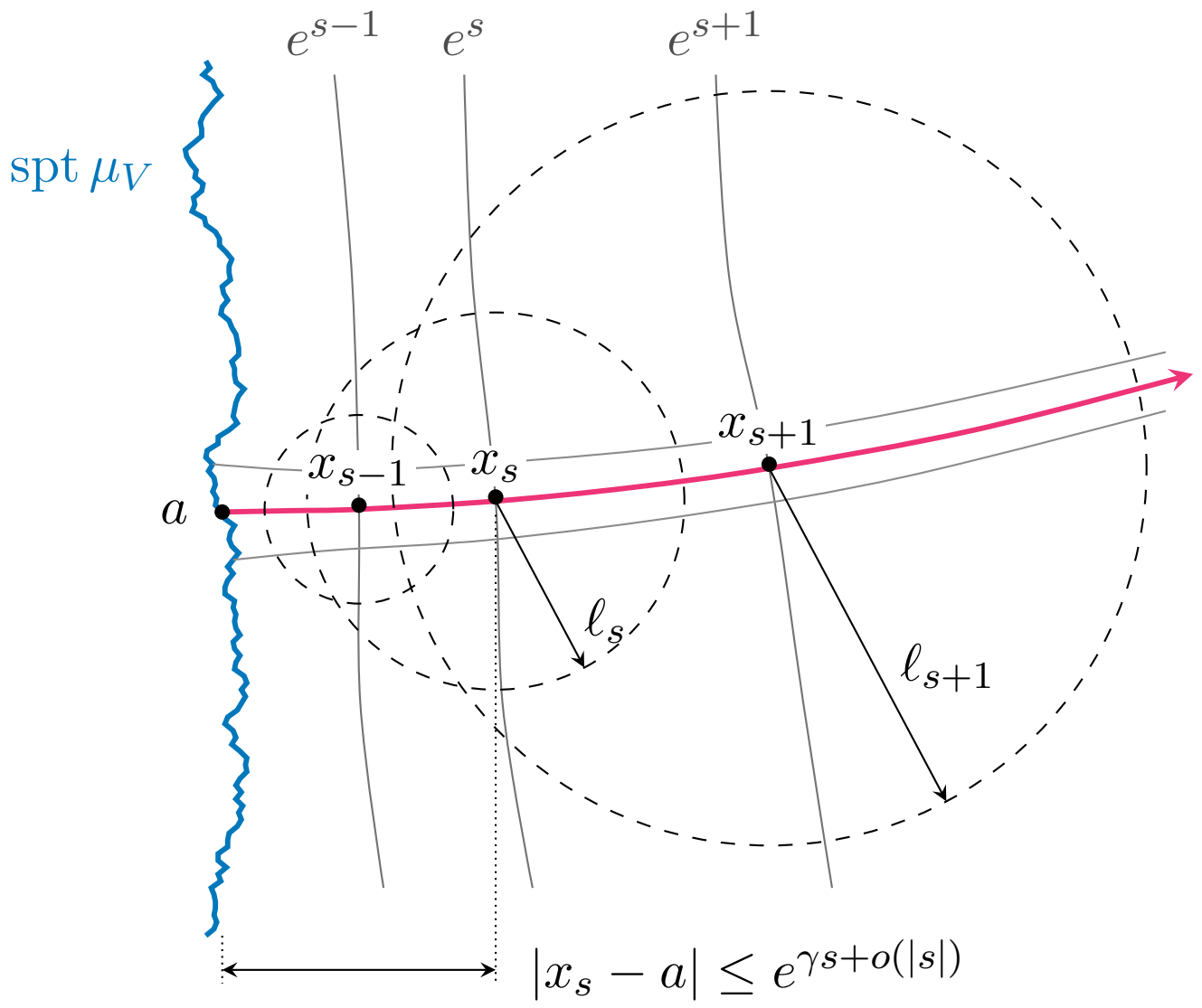
\begin{figure}[t]
\begin{center}
\begin{tikzpicture}[>=stealth, every node/.style={font=\small}]
  \draw[PTblue, line width=1.1pt] (0.00,-3.10) -- (0.06,-3.05) -- (0.08,-3.00) -- (0.06,-2.95) -- (0.07,-2.90) -- (0.07,-2.85) -- (0.06,-2.80) -- (0.04,-2.75) --
    (0.11,-2.70) -- (0.09,-2.65) -- (0.15,-2.60) -- (0.09,-2.55) -- (0.09,-2.50) -- (0.16,-2.45) -- (0.16,-2.40) -- (0.17,-2.35) --
    (0.23,-2.30) -- (0.26,-2.25) -- (0.24,-2.20) -- (0.27,-2.15) -- (0.22,-2.10) -- (0.26,-2.05) -- (0.22,-2.00) -- (0.25,-1.95) --
    (0.30,-1.90) -- (0.29,-1.85) -- (0.30,-1.80) -- (0.25,-1.75) -- (0.19,-1.70) -- (0.22,-1.65) -- (0.20,-1.60) -- (0.14,-1.55) --
    (0.16,-1.50) -- (0.23,-1.45) -- (0.26,-1.40) -- (0.29,-1.35) -- (0.26,-1.30) -- (0.30,-1.25) -- (0.28,-1.20) -- (0.21,-1.15) --
    (0.22,-1.10) -- (0.25,-1.05) -- (0.21,-1.00) -- (0.20,-0.95) -- (0.25,-0.90) -- (0.22,-0.85) -- (0.21,-0.80) -- (0.22,-0.75) --
    (0.20,-0.70) -- (0.21,-0.65) -- (0.14,-0.60) -- (0.14,-0.55) -- (0.16,-0.50) -- (0.20,-0.45) -- (0.16,-0.40) -- (0.20,-0.35) --
    (0.24,-0.30) -- (0.19,-0.25) -- (0.17,-0.20) -- (0.18,-0.15) -- (0.21,-0.10) -- (0.14,-0.05) -- (0.12,0.00) -- (0.07,0.05) --
    (0.08,0.10) -- (0.05,0.15) -- (0.07,0.20) -- (0.06,0.25) -- (0.02,0.30) -- (0.05,0.35) -- (-0.00,0.40) -- (0.01,0.45) --
    (0.09,0.50) -- (0.09,0.55) -- (0.17,0.60) -- (0.23,0.65) -- (0.20,0.70) -- (0.21,0.75) -- (0.22,0.80) -- (0.24,0.85) --
    (0.28,0.90) -- (0.22,0.95) -- (0.21,1.00) -- (0.21,1.05) -- (0.19,1.10) -- (0.24,1.15) -- (0.24,1.20) -- (0.23,1.25) --
    (0.22,1.30) -- (0.19,1.35) -- (0.17,1.40) -- (0.11,1.45) -- (0.12,1.50) -- (0.16,1.55) -- (0.13,1.60) -- (0.12,1.65) --
    (0.18,1.70) -- (0.17,1.75) -- (0.17,1.80) -- (0.19,1.85) -- (0.15,1.90) -- (0.10,1.95) -- (0.10,2.00) -- (0.07,2.05) --
    (-0.00,2.10) -- (-0.01,2.15) -- (-0.10,2.20) -- (-0.08,2.25) -- (-0.09,2.30) -- (-0.03,2.35) -- (-0.02,2.40) -- (-0.08,2.45) --
    (-0.07,2.50) -- (-0.11,2.55) -- (-0.14,2.60) -- (-0.15,2.65) -- (-0.09,2.70) -- (-0.03,2.75) -- (-0.03,2.80) -- (-0.04,2.85) --
    (-0.02,2.90) -- (0.02,2.95) -- (0.06,3.00) -- (0.11,3.05) -- (0.07,3.10) -- (0.05,3.15) -- (-0.02,3.20) -- (0.03,3.25) --
    (0.00,3.30);
  \node[PTblue, left] at (-0.22,2.50) {$\spt\mu_V$};
  \draw[black!55] plot[smooth, tension=0.6] coordinates {(1.30,-2.75) (1.13,-1.40) (1.12,0.02) (1.07,1.70) (0.94,3.20)};
  \node[black!70, above] at (0.94,3.20) {$e^{s-1}$};
  \draw[black!55] plot[smooth, tension=0.6] coordinates {(2.39,-2.75) (2.17,-1.40) (2.12,0.08) (1.95,1.70) (1.89,3.20)};
  \node[black!70, above] at (1.89,3.20) {$e^{s}$};
  \draw[black!55] plot[smooth, tension=0.6] coordinates {(4.58,-2.75) (4.37,-1.40) (4.12,0.32) (3.83,1.70) (3.73,3.20)};
  \node[black!70, above] at (3.73,3.20) {$e^{s+1}$};
  \draw[black!45, thin] plot[smooth, tension=0.6] coordinates {(0.05,0.35) (0.92,0.30) (2.12,0.36) (3.62,0.50) (5.12,0.74) (7.02,1.17)};
  \draw[black!45, thin] plot[smooth, tension=0.6] coordinates {(0.20,-0.35) (0.92,-0.28) (2.12,-0.20) (3.62,-0.01) (5.12,0.26) (7.02,0.74)};
  \draw[PTmagenta, line width=1.1pt, ->] plot[smooth, tension=0.6] coordinates {(0.12,0.00) (0.62,0.01) (1.12,0.02) (2.12,0.08) (3.12,0.18) (4.12,0.32) (5.62,0.60) (7.22,1.01)};
  \draw[dashed] (1.12,0.02) circle (0.690);
  \draw[dashed] (2.12,0.08) circle (1.380);
  \draw[dashed] (4.12,0.32) circle (2.760);
  \draw[->] (4.12,0.32) -- ++(-62:2.760) node[pos=0.6, right=1pt] {$\ell_{s+1}$};
  \draw[->] (2.12,0.08) -- ++(-62:1.380) node[pos=0.72, right=1pt] {$\ell_{s}$};
  \fill (1.12,0.05) circle (1.6pt) node[above=2pt, fill=white, inner sep=1pt] {$x_{s-1}$};
  \fill (2.12,0.11) circle (1.6pt) node[above=2pt, fill=white, inner sep=1pt] {$x_s$};
  \fill (4.12,0.35) circle (1.6pt) node[above=2pt, fill=white, inner sep=1pt] {$x_{s+1}$};
  \fill (0.12,0.00) circle (1.6pt) node[left=3pt] {$a$};
  \draw[densely dotted] (0.12,-3.10) -- (0.12,-3.45) (2.12,-0.02) -- (2.12,-3.45);
  \draw[<->] (0.12,-3.35) -- (2.12,-3.35);
  \node[right] at (2.22,-3.35) {$|x_s-a|\leq e^{\gamma s+o(|s|)}$};
\end{tikzpicture}
\end{center}
\caption{A gradient trajectory $x_s$ with $V(x_s)=e^s$, backward endpoint $a$, and speed $\ell_s$. Dashed circles have radii equal to the gradient lengths. The neighboring trajectories bound a tube of constant flux, equal to the Riesz mass at its base.}
\label{fig:squeeze}
\end{figure}

Along a gradient trajectory the speed is $\ell_s$, and differentiating $\ell=V/|\nabla V|$ gives $(\log\ell_s)'=1-\kappa_s$ (Figure \ref{fig:squeeze}). If the common forward and backward time average of $1-\kappa_s$ is $\gamma$, then $\ell_s=e^{\gamma s+o(|s|)}$. The potential reaches level $e^s$ (after normalizing its initial value to one) at distance at most $\int_0^s\ell_t\,dt$ from the starting point. Growth of order $a_n$ at infinity forces $\gamma\geq1/a_n>0$. In particular, the trajectory has finite backward length and converges to an endpoint that is typical for the Riesz measure. Its distance from this endpoint at time $s\rightarrow-\infty$ is at most $e^{\gamma s+o(|s|)}$. The vanishing estimate of order $a_n$ at the endpoint then forces $\gamma\leq1/a_n$. Taking expectations gives the identity
\begin{equation}\label{eq:intro-curvature}
 \int\kappa\,d\mathfrak{f}=\frac{a_n-1}{a_n}=\frac{w_n}{1+w_n}.
\end{equation}
Thus, bounding the dimension reduces to bounding average normalized curvature under the flux law. Equivalently, $\kappa_s$ is the logarithmic rate of change of the gradient magnitude, zero in the half-space model.

Conservation of flux has two roles in this argument. It supplies the stationary weighting and it ensures that finite backward endpoints are typical for the Riesz measure, allowing the boundary vanishing estimate to be applied there. The potentials need not have open positivity sets or continuous gradients, so the trajectories are constructed as a measure on paths using the superposition principle of Ambrosio and Trevisan \cite{AT17}, which represents a solution of a continuity equation by a measure on integral curves of its velocity field (compare DiPerna and Lions \cite{DL89}).

\subsection{Contact transport and the dimension drop}\label{sec:contact-story}

Our third idea is to count contacts of the potential with radial upper supports twice. At the centers of the supports, a subset of the contacts has a known total mass. At the touching points, the same mass is controlled by the Hessian of the potential. Comparing the counts restricts the curvature distribution. The change of variables at the touching points is related to geometric proofs of the Alexandroff--Bakelman--Pucci estimate (see Savin \cite[Lemma 2.1]{Sav07} and Imbert and Silvestre \cite{IS16}). Counting at the centers using $\mathcal{M}$ retains information about both ends of a contact.

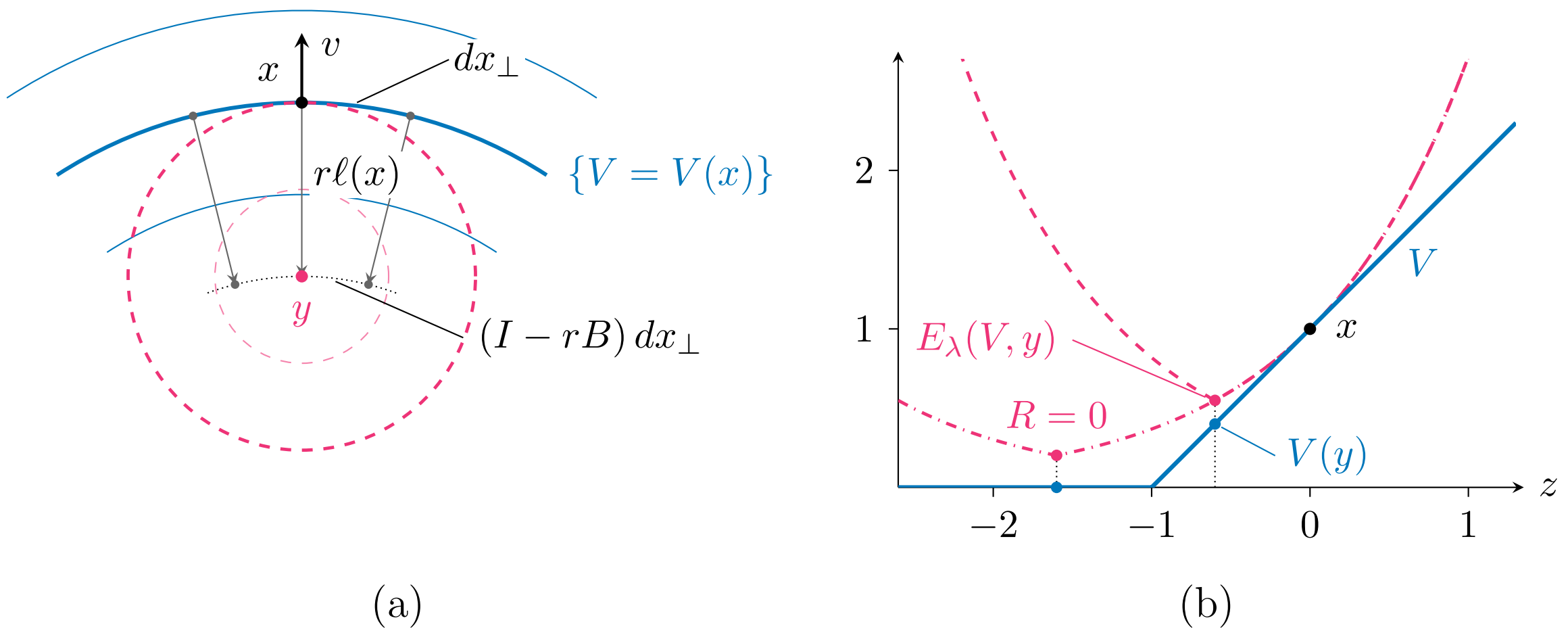
\begin{figure}[t]
\begin{center}
\begin{tabular}{@{}c@{\hspace{0.5cm}}c@{}}
\begin{tikzpicture}[>=stealth, every node/.style={font=\small}]
  \draw[PTblue, thin] (0,-4.40) ++(57:3.50) arc (57:123:3.50);
  \draw[PTblue, line width=1.1pt] (0,-4.40) ++(57:4.40) arc (57:123:4.40);
  \draw[PTblue, thin] (0,-4.40) ++(57:5.30) arc (57:123:5.30);
  \node[PTblue, right] at (2.45,-0.71) {$\{V=V(x)\}$};
  \draw[dashed, PTmagenta!60] (0,-1.70) circle (0.85);
  \draw[dashed, PTmagenta, line width=0.9pt] (0,-1.70) circle (1.70);
  \draw[densely dotted] (0,-4.40) ++(70:2.70) arc (70:110:2.70);
  \draw[->, black!60] (1.064,-0.131) -- (0.653,-1.780);
  \fill[black!60] (1.064,-0.131) circle (1.2pt) (0.653,-1.780) circle (1.2pt);
  \draw[->, black!60] (-1.064,-0.131) -- (-0.653,-1.780);
  \fill[black!60] (-1.064,-0.131) circle (1.2pt) (-0.653,-1.780) circle (1.2pt);
  \draw[->, black!60] (0,0) -- (0,-1.70);
  \draw[->, thick] (0,0) -- (0,0.68) node[right=1pt, pos=0.8] {$v$};
  \fill (0,0) circle (1.7pt) node[above left=2pt] {$x$};
  \fill[PTmagenta] (0,-1.70) circle (1.7pt) node[below=3pt] {$y$};
  \node[right=2pt, fill=white, inner sep=1pt] at (0,-0.71) {$r\ell(x)$};
  \draw[thin] (0.54,-0.00) -- ++(0.9,0.42) node[right=0pt, fill=white, inner sep=1pt] {$dx_\perp$};
  \draw[thin] (0.33,-1.75) -- ++(1.25,-0.55) node[right=0pt] {$(I-rB)\,dx_\perp$};
\end{tikzpicture}
&
\begin{tikzpicture}[>=stealth, every node/.style={font=\small}, x=1.55cm, y=1.55cm]
  \draw[->] (-2.6,0) -- (1.35,0) node[right] {$z$};
  \draw[->] (-2.6,0) -- (-2.6,2.75);
  \draw (-2,0) -- (-2,-0.06) node[below] {$-2$};
  \draw (-1,0) -- (-1,-0.06) node[below] {$-1$};
  \draw (0,0) -- (0,-0.06) node[below] {$0$};
  \draw (1,0) -- (1,-0.06) node[below] {$1$};
  \draw (-2.6,1) -- (-2.66,1) node[left] {$1$};
  \draw (-2.6,2) -- (-2.66,2) node[left] {$2$};
  \begin{scope}
    \clip (-2.6,0) rectangle (1.3,2.7);
    \draw[PTmagenta, dashed, line width=0.9pt, domain=-2.6:1.02, samples=90, smooth, variable=\t] plot ({\t},{exp(abs(\t+0.6)-0.6)});
    \draw[PTmagenta, dash dot, line width=0.9pt, domain=-2.6:1.02, samples=90, smooth, variable=\t] plot ({\t},{exp(abs(\t+1.6)-1.6)});
    \draw[PTblue, line width=1.2pt] (-2.6,0) -- (-1,0) -- (1.3,2.3);
  \end{scope}
  \draw[densely dotted] (-0.6,0) -- (-0.6,0.549) (-1.6,0) -- (-1.6,0.202);
  \fill[PTmagenta] (-0.6,0.549) circle (1.6pt) (-1.6,0.202) circle (1.6pt);
  \fill[PTblue] (-0.6,0.4) circle (1.6pt) (-1.6,0) circle (1.6pt);
  \fill (0,1) circle (1.7pt) node[right=3pt] {$x$};
  \draw[PTmagenta, thin] (-0.66,0.569) -- (-1.5,0.93) node[left=0pt, PTmagenta] {$E_\lambda(V,y)$};
  \draw[PTblue, thin] (-0.56,0.38) -- (-0.22,0.2) node[right=-1pt, PTblue] {$V(y)$};
  \node[PTmagenta, above] at (-1.6,0.282) {$R=0$};
  \node[PTblue, anchor=west] at (0.52,1.42) {$V$};
\end{tikzpicture}\\[2pt]
(a) & (b)
\end{tabular}
\end{center}
\caption{Contact geometry. (a) The sphere about $y=x-r\ell(x)v$ through $x$ lies in $\{V\leq V(x)\}$ near $x$. Transverse displacements in the contact map are multiplied by $I-rB$, where $B$ is the transverse normalized Hessian. (b) The half-space potential $(1+z)_+$ and supports $e^{|z+r|-r}$ with $r=0.6$ and $1.6$ touch at $z=0$. The ratio $R$ is positive for the first support and zero for the second.}
\label{fig:contact}
\end{figure}

Given an increasing radial profile $h$ with $h(0)=h'(0)=1$ and $\lambda>0$, define
\[
 E_\lambda(V,y)=\sup_x\frac{V(x)}{h(\lambda|x-y|)}.
\]
At a maximizer $x$ the radial support $E_\lambda(V,y)h(\lambda|\cdot-y|)$ touches $V$ from above. A contact is strict if $E_\lambda(V,y)>V(y)$. Then $y=x-r\ell(x)v$, where $v$ is the unit gradient direction at $x$ and $r>0$ is the normalized displacement (Figure \ref{fig:contact}). The profile is specified by its normalized radial second derivative $C(r)\geq1$ at the contact. The ray measure $\mathcal{R}_C$ counts strict contacts in source coordinates $(\phi_x,r)$ via the Jacobian of $(x,r)\mapsto(y,\lambda)$. In center coordinates it carries the weight $E_\lambda(V,y)$ (Theorem \ref{thm:signed-contact}). Multiplication by $R=V(y)/E_\lambda(V,y)$ changes the weight to the value of the potential. Centers of nonzero gradient with $\lambda\ell(y)<1$ are strict contacts of total weighted mass $1/2$, by the product structure of $\mathcal{M}$. Differentiation of the envelope in $\lambda$ gives
\begin{equation}\label{eq:intro-contact}
 \int(1-r/2)\,d\mathcal{R}_C=\int R\,d\mathcal{R}_C\geq\tfrac12.
\end{equation}

At a touching point, the Hessian of the upper support minus the Hessian of the normalized potential is positive semidefinite. The arithmetic--geometric mean inequality and trace-zero condition bound the Jacobian using only $\kappa$. Consequently,
\[
 \int J_{C,N}(\kappa)\,d\mathfrak{f}\geq\tfrac12,\qquad N=n-1,
\]
where the explicit kernel $J_{C,N}$ is given in \eqref{eq:signed-contact}. Replacing the transverse factor by $e^{r\kappa}$ yields a dimension-independent family of such scalar inequalities.

A single explicit weight gives $w_\infty\leq1/7$. Optimizing the scalar inequalities is a linear optimization problem over probability laws of $\kappa$. Truncating a singular cap and renormalizing the tests yields a kernel $\Psi$ with $\int\Psi(\kappa)\,d\mathfrak{f}\geq0$ and $\Psi(k)\leq p-k$, where $p=1/(1+e^2)$ (Lemmas \ref{lem:renorm} and \ref{lem:scalar-line}). Thus, the mean curvature is at most $p$ and $w_\infty\leq p/(1-p)=e^{-2}$. Crucially, the scalar law $(1-p)\delta_0+p\delta_1$ saturates every dimension-independent test (Figure \ref{fig:scalar}). No uniform improvement is possible from these scalar tests alone. We must recover geometric information discarded in the relaxation.

Suppose a sequence of dimensions and extremal distributions approached this bound. Near equality forces a two-point limiting curvature distribution and nearly straight gradient trajectories. Near equality also gives upper supports approaching $\exp(|z+2v|-2)$ on bounded observation balls. In the limit, comparison of the trajectories at the two ends of a contact shows that their separation at equal log potential grows at most like $e^{s/2}$ (Figure \ref{fig:rigidity}). On trajectories growing faster than this, a positive-value center must lie on the same trajectory at an earlier potential level. Integrating the potential along such trajectories and using stationarity yields a deficit in the mass required by \eqref{eq:intro-contact}. Only scalar descriptions of paths and their relative positions pass to the limit; no potential in infinite-dimensional space is required.

We now compare this argument with that of Colbrook and Sadeghi \cite{CS26}. They first reduce the problem to exact-dimensional equilibrium measures on self-similar sets \cite[Theorem 1.3]{CS26}, and then study maxima of regularized equilibrium potentials over expanding balls. We make no such reduction. The invariant distributions of \S\ref{sec:outline} are obtained from blow-ups of the Green function of an arbitrary domain, and Theorem \ref{thm:variational} identifies $d_n$ with an attained maximum over these distributions. The two approaches meet at the level of the scalar inequalities. Since the profile $h$ is increasing,
\[
 E_\lambda(V,y)=\sup_{s\geq0}\frac{1}{h(\lambda s)}\sup_{|x-y|\leq s}V(x),
\]
and our radial upper supports therefore record the maxima of a potential over the balls centered at $y$. Both arguments lead to inequalities for the distribution of a single normalized second derivative of a potential, and in the limit as $n\rightarrow\infty$ these inequalities have the same optimal bound $e^{-2}$ \cite[Theorem 6.3]{CS26}. For this reason, the uniform improvement in Theorem \ref{thm:main} cannot be obtained from the one-variable inequalities. It uses what the count of contacts retains about the geometry at both ends of a contact: the ratio $R$ at the center, and the transverse Hessian and the turning of the gradient direction at the touching point.

The potentials are not smooth. We obtain the Hessian by heat regularization, the trajectories by superposition, and the contact change of variables by the area formula on countably many Lipschitz pieces.

\subsection{Conventions and plan of the paper}\label{sec:notation}

We write $B(x,r)$ for the open ball in $\RR^n$ with center $x$ and radius $r$, $\mathcal{L}^n$ for Lebesgue measure, $\Haus^s$ for $s$-dimensional Hausdorff measure, and $\gamma_n$ for the standard Gaussian measure on $\RR^n$. Let
\[
 g_s(x)=(2\pi s)^{-n/2}e^{-|x|^2/(2s)},\qquad g=g_1,\qquad \mathsf{P}_sf=g_s*f\quad\text{for all }s>0,
\]
for functions and locally finite measures $f$ whenever the convolution converges. Thus, $\mathsf{P}_s$ is the heat semigroup parametrized by variance: $\partial_s\mathsf{P}_sf=\tfrac12\Delta\mathsf{P}_sf$ and $e^{t\Delta}=\mathsf{P}_{2t}$. Integrals written with $g$ are with respect to $g(z)\,dz$. We write $H^1(g)$ for the Gaussian Sobolev space with norm squared $\int(u^2+|\nabla u|^2)g$. The Newtonian kernel $\mathcal{N}$ on $\RR^n$, $n\geq3$, is normalized by $-\Delta\mathcal{N}=\delta_0$. Quasi-everywhere, abbreviated q.e., means outside a set of Newtonian capacity zero. Constants $C$, $c$, $C_n$ may change from line to line. For a probability measure $\Pi$ on normalized potentials, we use $\E_\Pi F=\int F(u)\,d\Pi(u)$ and $\E F=\iint F(u,z)\,d\gamma_n(z)\,d\Pi(u)$ as abbreviations for integrals. Equivalently, we may write $(U,Z)$ for the coordinate functions on the product measure space. Conditional expectations below denote disintegrations or orthogonal projections on this space. We use $H$ for the Hessian of a potential, defined in \S\ref{sec:stationary} as a limit along heat regularizations, and $\|H\|_{\mathrm{F}}$ for its Frobenius norm. The Gaussian point $z$ is an auxiliary variable of integration, not a Brownian exit point.

Section \ref{sec:modified} establishes boundary decay estimates for Green potentials. Sections \ref{sec:variational} and \ref{sec:extremal} pass to invariant distributions and establish the variational characterization, including the converse comparison with domains. Section \ref{sec:stationary} constructs the gradient-flux distribution and proves the average curvature identity. Section \ref{sec:contact} proves the contact identity \eqref{eq:intro-contact}. Section \ref{sec:singular} first proves the dimension-independent drop and then identifies the scalar optimum. Section \ref{sec:rigidity} excludes geometric equality uniformly, and \S\ref{sec:finite-dimensions} obtains the estimates in fixed dimensions. The appendices collect the measure-valued calculus, the compactness and recentering estimates, the justification of the weak contact area formula, and the numerical proof of the bounds in low dimensions in Theorem \ref{thm:dimensions}.

\section{Green potentials and boundary decay}\label{sec:modified}

We first smooth the pole of the Green function and obtain the Gaussian boundary decay estimate needed for the blow-up argument. We then give a stronger potential-theoretic construction, which also supplies a pointwise boundary decay estimate. Throughout, the Frostman bound concerns the full harmonic measure at centers in the distinguished set, not merely its restriction to that set.

\subsection{Smoothing the pole and Gaussian boundary decay}

\begin{proposition}[Pole-smoothed Green potential]\label{prop:green-base}
Suppose that $n\geq3$, $0<\rho<1$, and $\overline{\dim}_H\,\omega_\Omega>n-\rho$ for some domain $\Omega\subsetneq\RR^n$. After reduction to a bounded domain, there exist a compact subset $F$ of its boundary of positive harmonic measure, a compactly supported probability measure $\nu=(\omega\res F)/\omega(F)$ with $F=\spt\nu$, a finite nonnegative compactly supported measure $\tau\perp\nu$, and a smooth nonnegative compactly supported density $f_0$ such that the Newtonian potential $G_b=\mathcal{N}*(f_0-\nu-\tau)$ is bounded, nonnegative, and compactly supported. Moreover, $G_b=0$ $\nu$-almost everywhere, $\nu\perp\mathcal{L}^n$, and for some $C<\infty$,
\[
 (\nu+\tau)(B(x,r))\leq Cr^{n-\rho}\quad\text{for all }x\in F,\ r>0.
\]
\end{proposition}

\begin{proof}
We may take $\Omega$ bounded. Indeed, if $\Omega_R$ denotes the component of $\Omega\cap B(0,R)$ containing the pole, then $\omega_{\Omega_R}\res\partial\Omega\uparrow\omega_\Omega$ as $R\rightarrow\infty$ \cite[Lemma 4.48 and Remark 8.9]{PT26}. The reduction follows by taking a countable union of carrying sets for the bounded domains.

Write $\omega$ for harmonic measure with pole $x_0$. By the density characterization of upper Hausdorff dimension \cite{Mat95}, there is a compact set $F\subset\partial\Omega$ with $m=\omega(F)>0$ such that
\begin{equation}\label{eq:protected-frostman}
 \omega(B(x,r))\leq Cr^{n-\rho}\quad\text{for all }x\in F,\ r>0.
\end{equation}
Indeed, the lower local dimension of $\omega$ is strictly greater than $n-\rho$ on a set of positive $\omega$-measure. One may first select a positive-measure set on which the bound holds at all sufficiently small radii with a common constant, then take a compact subset by inner regularity. Set $\nu=(\omega\res F)/m$. Replacing $F$ by $\spt\nu$ leaves $m$ and $\nu$ unchanged and ensures that $F=\spt\nu$. Set $\tau=(\omega\res(\RR^n\setminus F))/m$. The bound for $\nu$ extends to arbitrary centers by enlarging balls that meet $F$.

Let $\varphi_0$ be a smooth radial probability density about $x_0$, positive in a ball whose closure lies in $\Omega$, and zero outside that ball. Put
\[
 G_b=(\mathcal{N}*\varphi_0-\mathcal{N}*\omega)/m,\qquad f_0=\varphi_0/m.
\]
By Green representation and the mean value property, $mG_b$ agrees almost everywhere with the average of the Green functions extended by zero, with poles distributed according to $\varphi_0$. In $\Omega$ it agrees pointwise with the original Green function away from the ball of poles. At boundary points we use the displayed Newtonian representative, which vanishes quasi-everywhere on $\RR^n\setminus\Omega$ by balayage \cite{AG01,Hel09}, rather than assuming pointwise vanishing on the boundary. The Newtonian potential comparison $\mathcal{N}*\omega\leq\mathcal{N}*\varphi_0$ extends everywhere by lower semicontinuity of the left side, so $G_b$ is bounded and nonnegative. It vanishes outside $\overline\Omega$ and is strictly positive in $\Omega$, by the maximum principle. Also $\Delta G_b=\nu+\tau-f_0$.

Since $n-\rho>n-2$, the Newtonian potential $\mathcal{N}*\nu$ is bounded and continuous, by the mass estimate. It is harmonic in $\Omega$. Its harmonic-measure representation at $x_0$, Tonelli's theorem, and symmetry of $\mathcal{N}$ give
\[
 \int\mathcal{N}(x-x_0)\,d\nu(x)=\int(\mathcal{N}*\omega)(x)\,d\nu(x).
\]
Since $\mathcal{N}*\varphi_0=\mathcal{N}(\cdot-x_0)$ on $F$, nonnegativity implies $G_b=0$ $\nu$-almost everywhere. This argument does not require boundary regularity of $\Omega$.

The level-set theorem of Ambrosio, Ponce, and Rodiac \cite[Theorem 1.1]{APR20} states that the absolutely continuous part of a measure-valued Laplacian vanishes on each level set of its potential. Applied to $G_b$ on its zero set, it gives $\nu\perp\mathcal{L}^n$, since $\nu\perp\tau$ and the negative density is supported inside $\Omega$.
\end{proof}

For the subsequent analysis we record the precise hypotheses needed on a modified potential. We allow a bounded, nonnegative, compactly supported potential $G$ satisfying $\Delta G=\nu+\lambda-f_0$, with $\nu$ a compactly supported probability measure, $\lambda$ a finite nonnegative compactly supported measure, and $0\leq f_0\in L^\infty_c(\RR^n)$. We use the representative of $G$ obtained by adding a smooth quadratic function to make it subharmonic. Suppose further that $G=0$ $\nu$-almost everywhere and $\nu\perp(\lambda+\mathcal{L}^n)$ (equivalently, $\nu$ is singular to both $\lambda$ and Lebesgue measure). All these properties hold for the potential $G_b$ of Proposition \ref{prop:green-base}, taking $G=G_b$ and $\lambda=\tau$.

\begin{lemma}[Gaussian boundary decay]\label{lem:gaussian-decay}
Suppose $G,\nu,\lambda,f_0$ are as above, $0<\rho<2$, and $(\nu+\lambda)(B(x,r))\leq Cr^{n-\rho}$ for $\nu$-almost every $x$ and all $r>0$. Then for $\nu$-almost every $x$ and $0<t\leq1$,
\begin{equation}\label{eq:growth}
 \mathsf{P}_{2t}(\nu+\lambda)(x)\leq C't^{-\rho/2},\qquad \mathsf{P}_{2t}G(x)\leq C't^{1-\rho/2}.
\end{equation}
\end{lemma}
\begin{proof}
Integration of the Gaussian against the mass bound (by a decomposition into dyadic annuli of inner radius $\sqrt t$) gives the first estimate. The Gaussian averages of a bounded potential with $\Delta G\geq-\|f_0\|_\infty$ converge to its representative as $t\downarrow0$, by the mean value inequality and upper semicontinuity after adding a smooth quadratic function. Integrate $\partial_t\mathsf{P}_{2t}G=\mathsf{P}_{2t}(\nu+\lambda-f_0)$ from zero, using $G(x)=0$ $\nu$-almost everywhere and $\rho<2$.
\end{proof}

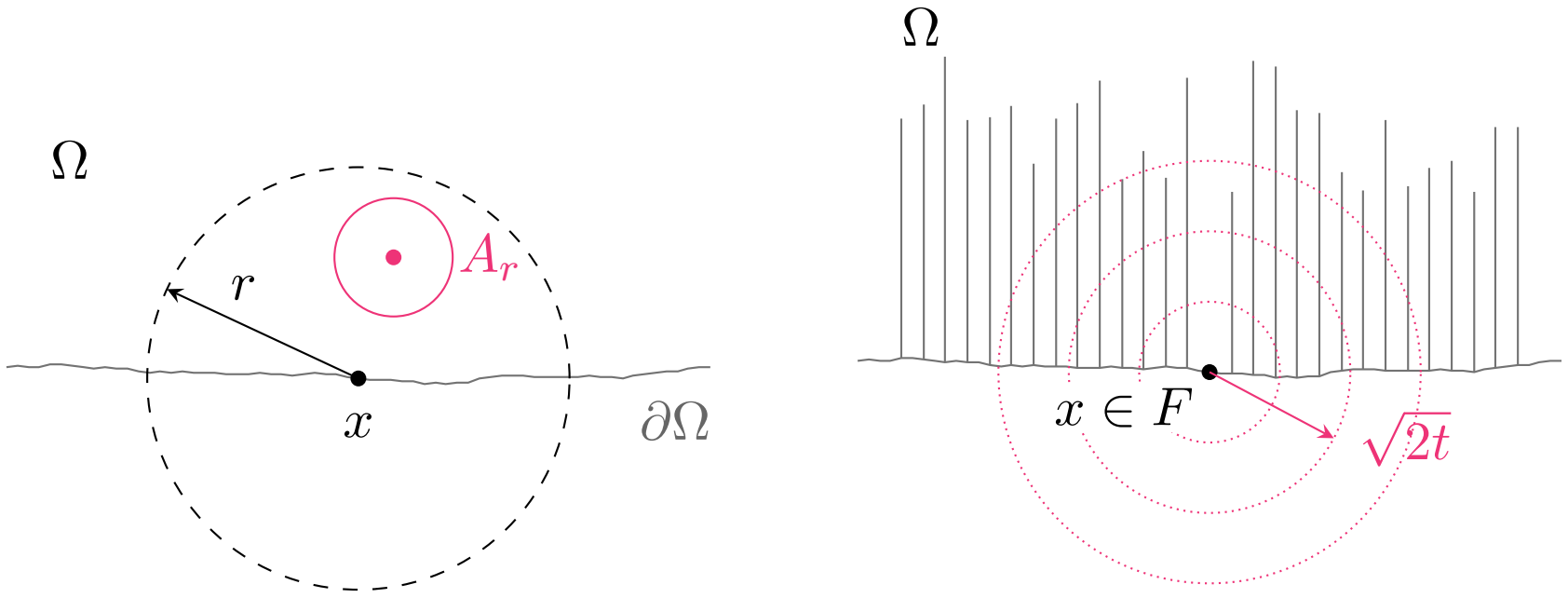
\begin{figure}[t]
\begin{center}
\begin{tabular}{@{}c@{\hspace{0.9cm}}c@{}}
\begin{tikzpicture}[>=stealth, every node/.style={font=\small}]
  \draw[black!55] (0.00,0.00) -- (0.08,0.01) -- (0.16,-0.00) -- (0.23,0.00) -- (0.31,0.02) -- (0.39,0.02) -- (0.47,0.01) -- (0.55,-0.00) --
    (0.62,-0.01) -- (0.70,-0.00) -- (0.78,-0.01) -- (0.86,-0.01) -- (0.94,-0.03) -- (1.02,-0.04) -- (1.09,-0.03) -- (1.17,-0.04) --
    (1.25,-0.03) -- (1.33,-0.04) -- (1.41,-0.04) -- (1.48,-0.04) -- (1.56,-0.05) -- (1.64,-0.05) -- (1.72,-0.05) -- (1.80,-0.04) --
    (1.88,-0.05) -- (1.95,-0.05) -- (2.03,-0.06) -- (2.11,-0.05) -- (2.19,-0.04) -- (2.27,-0.05) -- (2.34,-0.05) -- (2.42,-0.07) --
    (2.50,-0.08) -- (2.58,-0.09) -- (2.66,-0.09) -- (2.73,-0.09) -- (2.81,-0.10) -- (2.89,-0.10) -- (2.97,-0.12) -- (3.05,-0.11) --
    (3.12,-0.12) -- (3.20,-0.11) -- (3.28,-0.11) -- (3.36,-0.08) -- (3.44,-0.07) -- (3.52,-0.06) -- (3.59,-0.06) -- (3.67,-0.06) --
    (3.75,-0.07) -- (3.83,-0.07) -- (3.91,-0.07) -- (3.98,-0.07) -- (4.06,-0.07) -- (4.14,-0.06) -- (4.22,-0.07) -- (4.30,-0.07) --
    (4.38,-0.08) -- (4.45,-0.06) -- (4.53,-0.05) -- (4.61,-0.04) -- (4.69,-0.03) -- (4.77,-0.03) -- (4.84,-0.01) -- (4.92,0.00) --
    (5.00,0.00);
  \draw[dashed] (2.50,-0.08) circle (1.5);
  \fill (2.50,-0.08) circle (1.6pt) node[below=3pt] {$x$};
  \draw[PTmagenta] (2.75,0.78) circle (0.42);
  \fill[PTmagenta] (2.75,0.78) circle (1.6pt) node[right=9pt] {$A_r$};
  \draw[->] (2.50,-0.08) -- ++(155:1.5) node[pos=0.6, above=1pt] {$r$};
  \node at (0.45,1.47) {$\Omega$};
  \node[black!60] at (4.75,-0.38) {$\partial\Omega$};
  \node at (2.50,-2.23) {$\omega(B(x,r))\simeq r^{n-2}\,G(A_r)$};
\end{tikzpicture}
&
\begin{tikzpicture}[>=stealth, every node/.style={font=\small}]
  \draw[black!55] (0.00,0.00) -- (0.08,0.01) -- (0.16,-0.00) -- (0.23,0.00) -- (0.31,0.02) -- (0.39,0.02) -- (0.47,0.01) -- (0.55,-0.00) --
    (0.62,-0.01) -- (0.70,-0.00) -- (0.78,-0.01) -- (0.86,-0.01) -- (0.94,-0.03) -- (1.02,-0.04) -- (1.09,-0.03) -- (1.17,-0.04) --
    (1.25,-0.03) -- (1.33,-0.04) -- (1.41,-0.04) -- (1.48,-0.04) -- (1.56,-0.05) -- (1.64,-0.05) -- (1.72,-0.05) -- (1.80,-0.04) --
    (1.88,-0.05) -- (1.95,-0.05) -- (2.03,-0.06) -- (2.11,-0.05) -- (2.19,-0.04) -- (2.27,-0.05) -- (2.34,-0.05) -- (2.42,-0.07) --
    (2.50,-0.08) -- (2.58,-0.09) -- (2.66,-0.09) -- (2.73,-0.09) -- (2.81,-0.10) -- (2.89,-0.10) -- (2.97,-0.12) -- (3.05,-0.11) --
    (3.12,-0.12) -- (3.20,-0.11) -- (3.28,-0.11) -- (3.36,-0.08) -- (3.44,-0.07) -- (3.52,-0.06) -- (3.59,-0.06) -- (3.67,-0.06) --
    (3.75,-0.07) -- (3.83,-0.07) -- (3.91,-0.07) -- (3.98,-0.07) -- (4.06,-0.07) -- (4.14,-0.06) -- (4.22,-0.07) -- (4.30,-0.07) --
    (4.38,-0.08) -- (4.45,-0.06) -- (4.53,-0.05) -- (4.61,-0.04) -- (4.69,-0.03) -- (4.77,-0.03) -- (4.84,-0.01) -- (4.92,0.00) --
    (5.00,0.00);
  \draw[black!55] (0.31,0.02) -- ++(0,1.70);
  \draw[black!55] (0.47,0.01) -- ++(0,1.81);
  \draw[black!55] (0.62,-0.01) -- ++(0,2.17);
  \draw[black!55] (0.78,-0.01) -- ++(0,1.72);
  \draw[black!55] (0.94,-0.03) -- ++(0,1.76);
  \draw[black!55] (1.09,-0.03) -- ++(0,1.84);
  \draw[black!55] (1.25,-0.03) -- ++(0,1.43);
  \draw[black!55] (1.41,-0.04) -- ++(0,1.76);
  \draw[black!55] (1.56,-0.05) -- ++(0,1.88);
  \draw[black!55] (1.72,-0.05) -- ++(0,2.04);
  \draw[black!55] (1.88,-0.05) -- ++(0,1.34);
  \draw[black!55] (2.03,-0.06) -- ++(0,1.55);
  \draw[black!55] (2.19,-0.04) -- ++(0,1.34);
  \draw[black!55] (2.34,-0.05) -- ++(0,2.06);
  \draw[black!55] (2.66,-0.09) -- ++(0,1.29);
  \draw[black!55] (2.81,-0.10) -- ++(0,2.23);
  \draw[black!55] (2.97,-0.12) -- ++(0,2.21);
  \draw[black!55] (3.12,-0.12) -- ++(0,1.90);
  \draw[black!55] (3.28,-0.11) -- ++(0,1.87);
  \draw[black!55] (3.44,-0.07) -- ++(0,1.41);
  \draw[black!55] (3.59,-0.06) -- ++(0,1.27);
  \draw[black!55] (3.75,-0.07) -- ++(0,1.78);
  \draw[black!55] (3.91,-0.07) -- ++(0,1.31);
  \draw[black!55] (4.06,-0.07) -- ++(0,1.44);
  \draw[black!55] (4.22,-0.07) -- ++(0,1.49);
  \draw[black!55] (4.38,-0.08) -- ++(0,1.28);
  \draw[black!55] (4.53,-0.05) -- ++(0,1.71);
  \draw[black!55] (4.69,-0.03) -- ++(0,1.69);
  \draw[densely dotted, PTmagenta] (2.50,-0.08) circle (0.50);
  \draw[densely dotted, PTmagenta] (2.50,-0.08) circle (1.00);
  \draw[densely dotted, PTmagenta] (2.50,-0.08) circle (1.50);
  \fill (2.50,-0.08) circle (1.6pt) node[below left=2pt, fill=white, inner sep=1pt] {$x\in F$};
  \draw[->, PTmagenta] (2.50,-0.08) -- ++(-28:1.0) node[pos=1, right=1pt] {$\sqrt{2t}$};
  \node at (0.45,2.37) {$\Omega$};
  \node at (2.50,-2.23) {$\mathsf{P}_{2t}G(x)=\int_0^t\mathsf{P}_{2s}(\Delta G)(x)\,ds$};
\end{tikzpicture}\\[2pt]
(a) & (b)
\end{tabular}
\end{center}
\caption{Two ways to compare a Green function with harmonic measure near a boundary point $x$. (a) In an NTA domain, the value of the Green function at a corkscrew point $A_r$ determines $\omega(B(x,r))$ up to a constant factor. (b) A general domain need not contain a corkscrew point at any scale. Lemma \ref{lem:gaussian-decay} uses the Gaussian average $\mathsf{P}_{2t}G(x)$ at spatial scale $\sqrt{2t}$ in place of the value at a corkscrew point.}
\label{fig:gaussian-window}
\end{figure}

At spatial scale $r=\sqrt{2t}$, \eqref{eq:growth} converts the mass exponent $n-\rho$ to the vanishing exponent $2-\rho$. This is the role played here by the comparison of Caffarelli, Fabes, Mortola, and Salsa \cite{CFMS81} (Figure \ref{fig:gaussian-window}). More generally, if $u$ is nonnegative and subharmonic on $\RR^n$, with finite Gaussian averages at all variances and $u(x)=0$, the heat equation gives $(\mathsf{P}_{r^2}u)(x)=\tfrac12\int_0^{r^2}(\mathsf{P}_s\mu_u)(x)\,ds$. Integrating over the last half of this interval gives the lower bound $c_nr^{2-n}\mu_u(B(x,r))$. Conversely, integrating the Gaussian over dyadic annuli turns a local bound $\mu_u(B(x,r))\lesssim r^s$, $s>n-2$, into $(\mathsf{P}_{r^2}u)(x)\lesssim r^{s-n+2}$ for small $r$. Thus, at $x\in\spt\mu_u$ the lower logarithmic exponent of the Gaussian average is the lower local dimension of $\mu_u$ minus $n-2$, whenever the latter dimension is finite and exceeds $n-2$.

\subsection{Redistribution and pointwise boundary decay}

The pole-smoothed potential suffices for the rest of the paper. By spreading the Riesz measure off $F$ over small balls, we preserve the potential on $F$ and obtain global regularity. The construction is independent of the domain.

\begin{lemma}[Redistribution of the Riesz measure]\label{lem:redistribution}
Let $n\geq3$, $0<\rho<1$, and let $\eta$ be a finite nonnegative compactly supported measure. Suppose that $f\in L^\infty_c(\RR^n)$ is nonnegative and the Newtonian potential $G_b=\mathcal{N}*(f-\eta)$ is nonnegative and compactly supported. Let $F$ be a nonempty compact set and suppose that
\[
 \eta(B(x,r))\leq Cr^{n-\rho}\quad\text{for all }x\in F,\ r>0.
\]
Write $\nu=\eta\res F$ and $\tau=\eta\res(\RR^n\setminus F)$. There exists a nonnegative absolutely continuous measure $\lambda$ with $\lambda(F)=0$ and $\lambda(\RR^n)=\tau(\RR^n)$ such that the potential $G=\mathcal{N}*(f-\nu-\lambda)$ belongs to $C_c^{1,1-\rho}(\RR^n)$, $G\geq G_b$, $G=G_b$ on $F$, and $G>G_b$ $\lambda$-almost everywhere. Moreover, for some $C'<\infty$,
\[
 (\nu+\lambda)(B(y,r))\leq C'r^{n-\rho}\quad\text{for all }y\in\RR^n,\ r>0.
\]
In particular, if $G_b=0$ $\nu$-almost everywhere, then $G=0$ on $\spt\nu$.
\end{lemma}
\begin{proof}
For $z\notin F$, put $r_z=\dist(z,F)/4$ and let $\beta_z$ be normalized volume measure on $B(z,r_z)$. Define $\lambda=\int\beta_z\,d\tau(z)$. The balls avoid $F$, so $\lambda$ is absolutely continuous, compactly supported, and has mass $\tau(\RR^n)$. By superharmonicity and the mean value property, $\mathcal{N}*\beta_z\leq\mathcal{N}(\cdot-z)$, with equality outside $B(z,r_z)$ and strict inequality inside. Integrating shows that $G-G_b$ is nonnegative, vanishes on $F$ and outside the balls, and is positive wherever the density of $\lambda$ is positive. All potentials are finite since $\mathcal{N}*\eta\leq\mathcal{N}*f$.

The mass estimate for $\nu$ extends to arbitrary centers by enlarging balls meeting $F$. To obtain the estimate for $\lambda$, put $D=\dist(y,F)$ and choose $p\in F$ with $|p-y|=D$. If $B(z,r_z)$ meets $B(y,R)$, then $|y-z|<R+r_z$ and $4r_z\leq D+|y-z|$, so $r_z<(D+R)/3$. If $D\leq2R$, all such centers lie in $B(p,4R)$, and $\lambda(B(y,R))\leq\tau(B(p,4R))\leq C'R^{n-\rho}$. If $D>2R$, then $5r_z>D-R\geq D/2$. All such centers lie in $B(p,2D)$, and the densities of the corresponding $\beta_z$ are at most $C_nD^{-n}$. Therefore,
\[
 \lambda(B(y,R))\leq C_n R^n D^{-n}\tau(B(p,2D))\leq C'R^n D^{-\rho}\leq C'R^{n-\rho}.
\]

The same mass estimate holds for $f\,dx+\nu+\lambda$. For two points at distance $h$, dyadic decomposition gives gradient integrals over their $2h$-neighborhoods of size $O(h^{1-\rho})$, and the difference over the complement is $O(h\sum_{j\geq1}(2^jh)^{-\rho})=O(h^{1-\rho})$, since $|\nabla^2\mathcal{N}(x)|\lesssim|x|^{-n}$. Thus, $G\in C^{1,1-\rho}$ and is compactly supported by the support of $G_b$ and of the correction. The last assertion follows by continuity.
\end{proof}

\begin{proposition}[Modification of a Green potential]\label{lem:green}
Suppose that $n\geq3$, $0<\rho<1$, and $\overline{\dim}_H\,\omega_\Omega>n-\rho$ for some domain $\Omega\subsetneq\RR^n$. There exist a compactly supported probability measure $\nu$, a finite nonnegative absolutely continuous measure $\lambda$, a smooth nonnegative compactly supported density $f_0$, and $G\in C_c^{1,1-\rho}(\RR^n)$ such that $G\geq0$, $G=0$ on $\spt\nu$, and
\begin{equation}\label{eq:source}
 \Delta G=\nu+\lambda-f_0,\qquad (\lambda+f_0\,dx)(\{G=0\})=0.
\end{equation}
Moreover, $\nu$ is singular with respect to $\mathcal{L}^n$, and for some $C<\infty$,
\begin{equation}\label{eq:global-frostman}
 (\nu+\lambda)(B(y,r))\leq Cr^{n-\rho}\quad\text{for all }y\in\RR^n,\ r>0.
\end{equation}
In the construction for a bounded domain, $\nu$ is normalized harmonic measure restricted to a compact subset $F$ of the boundary, and $G$ agrees on $F$ with the Green potential normalized by $\omega_\Omega(F)^{-1}$.
\end{proposition}

\begin{proof}
Take $G_b,\nu,\tau,f_0$ and $F$ as in Proposition \ref{prop:green-base}. Apply Lemma \ref{lem:redistribution} with $\eta=\nu+\tau$ and $f=f_0$. We obtain $G=\mathcal{N}*(f_0-\nu-\lambda)$ with the asserted regularity, support, mass bound, and vanishing on $F$. The strict positivity on the redistributed measure and $G\geq G_b>0$ in the ball of poles give $(\lambda+f_0\,dx)(\{G=0\})=0$. Consequently, $(\Delta G)\res\{G=0\}=\nu$. Singularity of $\nu$ was already proved in Proposition \ref{prop:green-base}.
\end{proof}

There is also a pointwise boundary decay consequence of the stronger construction. Since $G\geq0$ and $G=0$ on $F=\spt\nu$, one has $\nabla G=0$ on $F$. The $C^{1,1-\rho}$ estimate gives
\[
 0\leq G_b(y)\leq G(y)\lesssim\dist(y,F)^{2-\rho}\quad\text{for all }y\in\RR^n.
\]
Near $F$, this is also a bound for the original normalized Green function in $\Omega$, since smoothing the pole leaves that function unchanged away from the ball of poles.

\section{Normalized blow-ups and Gaussian growth identities}\label{sec:variational}

We now pass from the potential of Proposition \ref{prop:green-base} (or the stronger potential of Proposition \ref{lem:green}) to its simultaneous rescalings with its Laplacian. We first reduce the dimension estimate to a bound on the mean vanishing order of normalized subharmonic potentials. In the next section we will establish the converse, giving a variational characterization of Bourgain's constant.

\subsection{Gaussian-normalized potentials and invariant distributions}

A \emph{normalized potential}, or \emph{profile}, is a nonconstant, nonnegative subharmonic function $u$ on $\RR^n$ with $u\in L^2(g)$ and $\int ug=1$. We always use its subharmonic representative, which is upper semicontinuous. For a profile $u$ put
\[
 \mu_u=\Delta u,\qquad D_u=\mathsf{P}_1\mu_u,\qquad d_u=D_u(0),\qquad M_u(r)=\int u(rz)g(z)\,dz,
\]
\[
 \mathcal{S}_ru=\frac{u(r\,\cdot)}{M_u(r)},\qquad \mathcal{R}(u)=\frac{\int|\nabla u|^2g}{\int u^2g},
\]
where $0<r\leq1$ and $\mathcal{R}(u)=+\infty$ if $\nabla u\notin L^2(g)$. We also use the same Rayleigh quotient for nonzero functions in $L^2(g)$ that are not necessarily subharmonic. For the Ornstein--Uhlenbeck operator $\mathcal{A}=\Delta_z-z\cdot\nabla_z$, Gaussian integration by parts gives $\langle -\mathcal{A} f,f\rangle_{L^2(g)}=\int|\nabla f|^2g$ on smooth compactly supported functions. Thus, $\mathcal{R}$ is the Rayleigh quotient of $-\mathcal{A}$ in the sense of its closed quadratic form on $H^1(g)$. Then $M_u(r)=(\mathsf{P}_{r^2}u)(0)$. By Liouville's theorem, $\mu_u\neq0$, so $D_u=\Delta\mathsf{P}_1u>0$ by Lemma \ref{lem:kernel}. For $b,z\in\RR^n$ define the \emph{recentering} $\mathcal{T}_b$ and the \emph{recentering kernel} $\pi_{u,z}$ by
\begin{equation}\label{eq:center}
 \mathcal{T}_bu=\frac{u(b+\cdot)}{(\mathsf{P}_1u)(b)},\qquad
 \pi_{u,z}(db)=\frac{g(z-b)}{D_u(z)}\,\mu_u(db).
\end{equation}
Thus, $\pi_{u,z}$ is a probability measure equivalent to $\mu_u$. The space of profiles carries the topology of $L^2(g)$. A function $u$ has \emph{subgaussian growth} if for every $\epsilon>0$ there is $C_\epsilon$ with $u(x)\leq C_\epsilon e^{\epsilon|x|^2}$ for all $x\in\RR^n$.

The choice of normalization is dictated by the boundary decay estimate. For $u$ of subgaussian growth, the heat equation gives
\begin{equation}\label{eq:instantaneous-growth}
 d_{\mathcal{S}_ru}=\frac{rM_u'(r)}{M_u(r)}.
\end{equation}
Thus, $d_u$ measures the instantaneous vanishing exponent at unit spatial scale. For example, a potential homogeneous of degree $\alpha$ has $d_u=\alpha$. Note that $d_u=\int g\,d\mu_u$ is a Gaussian average of the Riesz measure, not a density in the geometric sense.

The model for our distributions is the following family of normalized rescalings of a potential as in Lemma \ref{lem:gaussian-decay}. For $x\in\spt\nu$, let $m_x(t)=(\mathsf{P}_{2t}G)(x)+c_0t$ and put
\begin{equation}\label{eq:blowup-family}
 U_{x,t}(z)=\frac{G(x+\sqrt{2t}\,z)+c_0t}{m_x(t)},\qquad
 \Pi_T=\frac1T\int_0^T(x\mapsto U_{x,e^{-a}})_\sharp\nu\,da,
\end{equation}
where $c_0=1+\|f_0\|_\infty$. We use the notation $\sharp$ for pushforward of measures. The addition of $c_0t$ compensates for the negative part $-f_0$ of $\Delta G$ in the proof of tightness below, and is negligible in the limits at $\nu$-almost every center. The rescaled Laplacian is the sum of the rescaled $\nu$, $\lambda$, and negative pole density, with the common prefactor $(2t)^{1-n/2}/m_x(t)$. The last two terms disappear locally at typical centers (see the proof of Proposition \ref{prop:realization} below). Thus, the limiting objects are globally subharmonic.

The two invariances in the following definition are the limiting forms of a shift of the interval of logarithmic scales in \eqref{eq:blowup-family} and of the resampling of the center described in \S\ref{sec:outline} (Figure \ref{fig:blowups}).

\begin{definition}\label{def:admissible}
A Borel probability measure $\Pi$ on the space of profiles is \emph{invariant} if it satisfies the following two conditions:
\begin{enumerate}
\item \emph{Dilation invariance:} $(\mathcal{S}_r)_\sharp\Pi=\Pi$ for every $0<r<1$.
\item \emph{Recentering invariance:} $\mathcal{T}_bu\in L^2(g)$ for almost every $(u,z,b)$ with respect to $d\Pi(u)\,d\gamma_n(z)\,\pi_{u,z}(db)$, and for every bounded Borel test function $H$,
\begin{equation}\label{eq:recenter-integral}
 \iint\!\int H(\mathcal{T}_bu,z-b)\,\pi_{u,z}(db)\,d\gamma_n(z)\,d\Pi(u)
 =\iint H(u,z)\,d\gamma_n(z)\,d\Pi(u).
\end{equation}
\end{enumerate}
We denote the invariant distributions by $\mathcal{P}_n$. Their mean vanishing exponent and Fisher information are, respectively,
\[
 \mathcal{G}(\Pi)=\frac{\int -\log M_u(1/2)\,d\Pi(u)}{\log2},\qquad
 \mathcal{I}(\Pi)=\iint|\nabla\log D_u(z)|^2\,d\gamma_n(z)\,d\Pi(u).
\]
\end{definition}

We also use $\overline{\mathcal{P}}_n$, allowing the constant profile $1$, with $b=0$ as the recentering point on that profile. The same definition of $\mathcal{G}$ gives zero on its constant component. In the proofs, it is sometimes convenient to express \eqref{eq:recenter-integral} by saying that if $(U,Z)$ has distribution $\Pi\otimes\gamma_n$ and $B$ is integrated against the kernel $\pi_{U,Z}$, then $(\mathcal{T}_BU,Z-B)$ has distribution $\Pi\otimes\gamma_n$.

\begin{remark}[Half-space model]
The normalized potential $u(z)=\sqrt{2\pi}(z_n)_+$ has Riesz measure $\sqrt{2\pi}\,\Haus^{n-1}\res\{z_n=0\}$. Its Dirac distribution is invariant: dilations preserve $u$, translations in the support of its Riesz measure preserve $u$, and recentering integrates out the tangential Gaussian coordinates while leaving the normal coordinate unchanged. The Gaussian Rayleigh quotient is $1$, since $\int |\nabla u|^2g=\int u^2g=\pi$. Since $M_u(r)=r$ and $D_u(z)=e^{-z_n^2/2}$, both the mean vanishing exponent and the Fisher information equal $1$. This corresponds to the linear boundary decay of the Green function and dimension $n-1$ of harmonic measure.
\end{remark}

\subsection{Realization of blow-up distributions}

The compactness needed here follows from the Gaussian energy bound below. We defer the convergence of recentering kernels and an auxiliary estimate for Gaussian convolutions to Appendix \ref{sec:limits}.

For nonnegative $u$ with $\int ug=1$, Jensen's inequality for $1/u$ under the probability density $u^2/\int u^2g$ with respect to $g$, followed by the Gaussian logarithmic Sobolev inequality \cite{Gross75} for $u^2$, gives
\begin{equation}\label{eq:profileent}
 \log\int u^2g\leq2\mathcal{R}(u).
\end{equation}
Thus, the sublevel sets of $\mathcal{R}$ among such functions are bounded in $H^1(g)$, which embeds compactly in $L^2(g)$ by the Hermite expansion, and $\mathcal{R}$ is lower semicontinuous on $L^2(g)$.

\begin{proposition}[Realization of blow-up distributions]\label{prop:realization}
Let $n\geq3$, $0<\rho<2$, and let $G,\nu,\lambda,f_0$ satisfy the hypotheses of Lemma \ref{lem:gaussian-decay}. Then the family in \eqref{eq:blowup-family} has a subsequential limit $\Pi\in\overline{\mathcal{P}}_n$ with $\mathcal{G}(\Pi)\geq2-\rho$.
\end{proposition}
\begin{proof}
Let $G,\nu,\lambda,f_0$ be the data of the proposition and use \eqref{eq:blowup-family}. Thus, $\int U_{x,t}g=1$ and $\Delta U_{x,t}\geq-2t\|f_0\|_\infty/m_x(t)$. We write $X,a,Z$ for the coordinate functions on the product of $\nu$, normalized Lebesgue measure on $[0,T]$, and $\gamma_n$, and put $t=e^{-a}$. The distribution of $U_{X,t}$ is $\Pi_T$. We prove tightness, a ratio bound, disappearance of the parts of the Laplacian other than $\nu$, the two invariances, and finally the lower bound on the mean vanishing order coming from \eqref{eq:growth}.

We begin with tightness. Put $N_x(t)=\mathsf{P}_{2t}[(G+c_0t)^2](x)$. Since $G$ is locally bounded and becomes subharmonic after addition of a smooth quadratic function, it belongs to $H^1_\loc$ and agrees quasi-everywhere with its quasi-continuous representative (Appendix \ref{sec:regularize}). By the chain rule of Lemma \ref{lem:pairing} and the heat equation,
\[
 \partial_tN_x(t)=2\mathsf{P}_{2t}|\nabla G|^2(x)+2\mathsf{P}_{2t}\big[(G+c_0t)(\Delta G+c_0\,dx)\big](x).
\]
The second term is nonnegative. In applying the heat kernel to this identity one may first use spatial cutoffs and then pass to the limit; $G$ and its gradient are compactly supported and the remaining constant-density terms are Gaussian-integrable. Hence $\mathcal{R}(U_{x,t})\leq t\,\partial_t\log N_x(t)$. As $N_x(t)\geq c_0^2t^2$ and $N_x(1)$ is bounded, integration over logarithmic scales bounds the expected Rayleigh quotient under $\Pi_T$ by $2+O(T^{-1})$. By \eqref{eq:profileent} and Markov's inequality, $(\Pi_T)$ is tight.

Next comes the ratio bound. We will use $m_x(t)/t$ to eliminate the pole and $m_x(t)/m_x(t/4)$ to pass the mean vanishing order to the limit. For $\nu$-almost every $x$, $0<t\leq1$, and $R\geq1$, the heat representation of $m_x$ gives
\begin{equation}\label{eq:m-lower}
 m_x(t)\geq\int_{t/2}^t\mathsf{P}_{2s}\nu(x)\,ds+t\geq c_ne^{-R^2}t^{1-n/2}\nu\big(B(x,\sqrt{2t}R)\big)+t,
\end{equation}
using the assumed Laplacian identity, $\Delta G+c_0\,dx\geq\nu+\lambda+dx$, $\mathsf{P}_{2s}G(x)\rightarrow G(x)=0$, and $(4\pi s)^{-n/2}e^{-|y|^2/(4s)}\geq(4\pi t)^{-n/2}e^{-R^2}$ for $t/2\leq s\leq t$ and $|y|\leq\sqrt{2t}R$. Taking $R=2$ at time $t/4$, and using $\mathsf{P}_{2s}\leq4^{n/2}\mathsf{P}_{2t}$ as kernels for $t/4\leq s\leq t$, we obtain
\[
 m_x(t/4)\geq c_nt^{1-n/2}\nu\big(B(x,\sqrt{2t})\big),\qquad
 m_x(t)-m_x(t/4)\leq C_nt\,\mathsf{P}_{2t}(\nu+\lambda)(x)+c_0t.
\]
Since also $m_x(t/4)\geq c_0t/4$, the covering estimate \eqref{eq:cube1} with $r=\sqrt{2t}$ implies
\begin{equation}\label{eq:ratio-bound}
 \sup_{0<t\leq1}\E\big[m_X(t)/m_X(t/4)\big]<\infty.
\end{equation}

We now show that the other parts of the Laplacian disappear locally. Let $\Pi$ be a subsequential limit of $\Pi_T$ along $T_j\rightarrow\infty$. With $L_{X,t}(x')=(x'-X)/\sqrt{2t}$, define
\[
 \sigma_{X,t}=\frac{(2t)^{1-n/2}}{m_X(t)}(L_{X,t})_\sharp\nu,\qquad
 \varkappa_{X,t}=\frac{(2t)^{1-n/2}}{m_X(t)}(L_{X,t})_\sharp(\lambda+f_0\,dx).
\]
The first is the part of $\Delta U_{X,t}$ arising from $\nu$. The differentiation theorem for measures \cite[Theorem 2.12]{Mat95} and singularity of $\nu$ give $\nu(B(X,r))/r^n\rightarrow\infty$ for $\nu$-almost every $X$. By \eqref{eq:m-lower}, $m_X(t)/t\rightarrow\infty$, and thus $\delta_{X,t}=2t\|f_0\|_\infty/m_X(t)\rightarrow0$. Also \eqref{eq:m-lower} bounds $\sigma_{X,t}(B(0,R))\leq C_ne^{R^2}$ for $R\geq1$. The ratio of the mass of $\varkappa_{X,t}$ to that of $\sigma_{X,t}$ on this ball tends to zero, by the same differentiation theorem since $\lambda+f_0\,dx\perp\nu$. Hence $\varkappa_{X,t}(B(0,R))\rightarrow0$. All these limits hold in probability under logarithmic averaging as $T\rightarrow\infty$, by bounded convergence applied to the indicators of the exceptional events.

For dilation invariance, fix $0<r<1$ and put $c=-2\log r$. From the definitions, $\mathcal{S}_rU_{X,t}=(1-\epsilon_{X,t})U_{X,r^2t}+\epsilon_{X,t}$ with
\[
 \epsilon_{X,t}=\frac{c_0(1-r^2)t}{m_X(r^2t)+c_0(1-r^2)t}\leq\frac{c_0t}{m_X(r^2t)}.
\]
The law of $U_{X,r^2t}$ under logarithmic averaging differs from $\Pi_T$ in total variation by at most $2c/T$, by shifting the averaging interval. It is therefore tight. Since $\epsilon_{X,t}\rightarrow0$ in probability, the displayed convex combination differs from $U_{X,r^2t}$ by a quantity tending to zero in probability in $L^2(g)$. Continuity of $\mathcal{S}_r$ gives dilation invariance of the limit.

For recentering invariance, put $p_t=g_{2t}$, $f_t=p_t*\nu$ and $Y=X+\sqrt{2t}Z$, and integrate an additional center $X'$ against $p_t(Y-x')\,d\nu(x')/f_t(Y)$. Resampling from the conditional law given $Y$ preserves the distribution of the pair at each $t$. With $B=(X'-X)/\sqrt{2t}$, the conditional law of $B$ given $(X,t,Z)$ is $g(Z-b)\sigma_{X,t}(db)/(\mathsf{P}_1\sigma_{X,t})(Z)$, and directly from the definitions,
\[
 (\mathcal{T}_BU_{X,t},Z-B)=(U_{X',t},(Y-X')/\sqrt{2t}).
\]
This proves exact recentering invariance at each scale with $\sigma_{X,t}$ in place of the Riesz measure, hence also under logarithmic averaging. The negative part of $\Delta U_{X,t}$ is bounded by $\delta_{X,t}\,dx$, and $\sigma_{X,t}\leq\Delta U_{X,t}+\delta_{X,t}\,dx$. Moreover, $|\Delta U_{X,t}-\sigma_{X,t}|\leq\varkappa_{X,t}$. Thus, the local convergence above verifies the hypotheses of Lemma \ref{lem:postlimit} along the convergent subsequence, and $\Pi\in\overline{\mathcal{P}}_n$.

Finally, we bound the mean vanishing order. Put $f_{\mathcal{G}}(u)=-\log M_u(1/2)$, continuous on nonnegative nonzero elements of $L^2(g)$. From the definitions,
\[
 M_{U_{X,t}}(1/2)=\frac{m_X(t/4)+3c_0t/4}{m_X(t)},\qquad
 f_{\mathcal{G}}(U_{X,t})=\log\frac{m_X(t)}{m_X(t/4)}-\log\Big(1+\frac{3c_0t}{4m_X(t/4)}\Big).
\]
Since $m_X$ is increasing and $m_X(t)\geq c_0t$, we have $M_{U_{X,t}}(1/2)\leq 7/4$, whereas its reciprocal is bounded by $m_X(t)/m_X(t/4)$. By \eqref{eq:ratio-bound} and $\log y=o(y)$ as $y\rightarrow\infty$, $f_{\mathcal{G}}$ is bounded below and uniformly integrable under the averaged laws. Continuity therefore gives $\E_{\Pi_{T_j}}f_{\mathcal{G}}\rightarrow\E_\Pi f_{\mathcal{G}}=\mathcal{G}(\Pi)\log2$.

The second logarithm in the formula for $f_{\mathcal{G}}$ lies between zero and $\log4$ and tends to zero, since $m_X(t/4)/t\rightarrow\infty$. For the first logarithm, write $H(a)=\E\log m_X(e^{-a})$ and $\ell=\log4$. By \eqref{eq:growth}, $\log c_0-a\leq H(a)\leq C-(1-\rho/2)a$. Its averaged difference is
\[
 \frac1T\int_0^T[H(a)-H(a+\ell)]\,da=\frac1T\left(\int_0^\ell H(a)\,da-\int_T^{T+\ell}H(a)\,da\right).
\]
The lower limit is at least $(1-\rho/2)\ell=(2-\rho)\log2$. Therefore, $\mathcal{G}(\Pi)\geq2-\rho$.
\end{proof}

In particular, for every $b_n<\rho<1$ there exists such a distribution. Since $b_n<1$ for $n\geq3$ by the examples cited in the introduction, letting $\rho\downarrow b_n$ gives $\sup_{\overline{\mathcal{P}}_n}\mathcal{G}\geq a_n$.

\begin{theorem}[Mean vanishing order and Gaussian energy]\label{thm:growth}
Let $n\geq3$. For every $\Pi\in\mathcal{P}_n$, almost surely $U(0)=0$, $U\mu_U=0$, and $0\in\spt\mu_U$. The dilation action extends to all radii $r>0$ on a set of full measure of profiles of subgaussian growth, and
\begin{equation}\label{eq:growthlaw}
 \E\mathcal{R}(U)=\E d_U=2-\mathcal{I}(\Pi),\qquad
 \E\log M_U(r)=(2-\mathcal{I}(\Pi))\log r\quad\text{for all }r>0.
\end{equation}
In particular, $\mathcal{G}(\Pi)=2-\mathcal{I}(\Pi)$.
\end{theorem}

Combining Theorem \ref{thm:growth} with Proposition \ref{prop:realization} gives the direct reduction to the Gaussian estimate: discarding the constant profile and renormalizing preserves the invariances and does not decrease the mean vanishing order, so some $\Pi\in\mathcal{P}_n$ satisfies $\mathcal{I}(\Pi)\leq\rho$ under the hypotheses of Proposition \ref{prop:realization}.

\subsection{Proof of the growth and energy identities}

We first record how to average a derivative under an invariant law when its primitive need not be integrable.

\begin{lemma}\label{lem:stationary-derivative}
Let $(F_t,X_t,Y_t)_{t\in\RR}$ be a jointly stationary process such that $t\mapsto F_t$ is locally absolutely continuous with $\dot F_t=X_t-Y_t$, $\E|X_0|<\infty$ and $Y_t\geq0$. Then $\E Y_0=\E X_0$. In particular, $\E Y_0<\infty$.
\end{lemma}
\begin{proof}
Put $\Upsilon_L(x)=L\arctan(x/L)$. By the chain rule and boundedness of $\Upsilon_L$, stationarity gives $\E\int_0^1\Upsilon_L'(F_t)(X_t-Y_t)\,dt=\E[\Upsilon_L(F_1)-\Upsilon_L(F_0)]=0$. As $0<\Upsilon_L'\leq1$, Fubini's theorem applies to the $X$ term and Tonelli's theorem to the $Y$ term, and stationarity gives $\E[\Upsilon_L'(F_0)Y_0]=\E[\Upsilon_L'(F_0)X_0]$. Since $\Upsilon_L'(x)=(1+x^2/L^2)^{-1}$ increases to $1$ as $L\rightarrow\infty$, monotone and dominated convergence give the claim.
\end{proof}

\begin{proof}[Proof of Theorem \ref{thm:growth}]
We first prove the vanishing statements. For each integer $R>1$, dilation invariance under $\mathcal{S}_{1/R}$ implies that $U$ is almost surely in the image of $\mathcal{S}_{1/R}$, hence $U(R\,\cdot)\in L^2(g)$. Taking the intersection over integer $R$ gives Gaussian integrability of $U^2$ at every variance; the local mean value inequality then gives subgaussian growth. On this class of profiles the dilation is invertible, with inverse $\mathcal{S}_{1/r}$, and its invariance extends to all $r>0$. For $r<1$, the heat equation and $\mu_U\neq0$ give $M_U(r)<M_U(1)=1$, so $(\mathcal{S}_rU)(0)\geq U(0)$, with strict inequality if $U(0)>0$. Equality in law forces $U(0)=0$ almost surely. Since $\pi_{U,Z}$ is equivalent to $\mu_U$, recentering invariance then gives $U\mu_U=0$ and $0\in\spt\mu_U$ almost surely.

We turn to the growth and energy identities. Write $U_t=\mathcal{S}_{e^t}U$ and $d_t=d_{U_t}$. Let $Z$ be independent of $U$ with law $\gamma_n$, and set
\[
 S_t=\nabla\log D_{U_t}(Z),\qquad W_t=\frac{\Delta D_{U_t}(Z)}{2D_{U_t}(Z)}.
\]
Differentiating the Gaussian kernel shows that $-S_t$ and $2W_t$ are the conditional means of $Z-B$ and $|Z-B|^2-n$ given $(U_t,Z)$, where $B$ has law $\pi_{U_t,Z}$. These quantities are unchanged by recentering, and the new Gaussian point $Z-B$ has law $\gamma_n$. Hence their moments are bounded by Gaussian moments, $\E W_t=0$, and $\E[Z\cdot S_t]=-\E|S_t|^2=-\mathcal{I}(\Pi)$. The heat equation and the scaling of the Laplacian give
\[
 \frac{d}{dt}\log M_U(e^t)=d_t,\qquad
 \frac{d}{dt}\log D_{U_t}(Z)=2+2W_t+Z\cdot S_t-d_t.
\]
Lemma \ref{lem:stationary-derivative} applied to the second equation, with $X_t=2+2W_t+Z\cdot S_t$ and $Y_t=d_t$, gives $\E d_t=2-\mathcal{I}(\Pi)$, and integrating the first equation gives the growth identity in \eqref{eq:growthlaw}.

It remains to identify the mean Gaussian Rayleigh quotient. Put $M_t=M_U(e^t)$ and $N_t=\int U_t^2g$. The vanishing relation $U\mu_U=0$ and the weak chain rule of Lemma \ref{lem:pairing} give $\Delta(U^2)=2|\nabla U|^2$. The subgaussian growth bound and the Caccioppoli inequality \eqref{eq:caccioppoli} justify differentiation and Gaussian integration by parts. Differentiating $N_t=M_t^{-2}(\mathsf{P}_{e^{2t}}U^2)(0)$, using $\partial_t\log M_t=d_t$, yields
\[
 \tfrac12\partial_t\log N_t=\mathcal{R}(U_t)-d_t.
\]
Applying Lemma \ref{lem:stationary-derivative} to the negative of this identity gives $\E\mathcal{R}(U)=\E d_U$, since $\E d_U<\infty$ and $\mathcal{R}(U_t)\geq0$.
\end{proof}

\subsection{Gaussian convolution and recentering}

Fix $\Pi\in\mathcal{P}_n$. For the remaining arguments, it is useful to express the recentering identity in coordinates based at the Gaussian point $z$, which we call the observation point. Put
\begin{equation}\label{eq:hatU}
 \widehat u(x)=\frac{u(z+x)}{D_u(z)},\qquad (\mathsf{P}_1\Delta\widehat u)(0)=1.
\end{equation}
Thus, $g(x)\,\Delta\widehat u(dx)$ is a probability measure. In the product notation of \S\ref{sec:notation}, write $\hU$ for this potential when $(u,z)=(U,Z)$. The potential $\widehat u$ retains the view from the observation point but forgets which Riesz point was chosen as origin. Recentering leaves it unchanged: the origin relative to the observation point moves from $-z$ to $b-z$, but the normalized potential in those coordinates is the same. For a function $F$ on the product space define
\[
 \mathscr{E} F(u,z)=\int F(\mathcal{T}_bu,z-b)\,\pi_{u,z}(db).
\]
In coordinates relative to the observation point this integral is against $g(x)\,\Delta\widehat u(dx)$, with $F$ evaluated at the profile $\widehat u(x+\cdot)/(\mathsf{P}_1\widehat u)(x)$ and Gaussian coordinate $-x$. In particular, $\mathscr{E}F$ depends only on $\widehat u$. The recentering identity \eqref{eq:recenter-integral}, applied after multiplication by a bounded function $H$ of $\hU$, gives $\E(HF)=\E(H\mathscr{E}F)$. Thus, on $L^2(\Pi\otimes\gamma_n)$, $\mathscr{E}$ is the orthogonal projection onto functions of $\hU$. We also use the notation $\E[F\mid\hU]$ for this projection. For a bounded Borel function $\varphi$,
\begin{equation}\label{eq:conditional-origin}
 \mathscr{E}[\varphi(-Z)]=\int\varphi(x)g(x)\,\Delta\hU(dx).
\end{equation}
The pair $(\hU,Z)$ determines $U$, since $U(w)=\hU(w-Z)/(\mathsf{P}_1\hU)(-Z)$.

For $s>0$, write $D_s=\mathsf{P}_s\mu_U$ and $S=\nabla\log D_1$. Gaussian differentiation gives
\begin{equation}\label{eq:conditional-moments}
 S=-\mathscr{E} Z,\qquad \frac{\nabla^2D_1}{D_1}=\mathscr{E}[ZZ^\top-I_n],\qquad
 \frac{\Delta D_1}{D_1}=\mathscr{E}[|Z|^2-n].
\end{equation}
Here the functions are evaluated at $Z$. More generally, the normalized derivatives of $D_1$ are recentering averages of signed Hermite polynomials of $Z$. In particular, Jensen's inequality gives the second-derivative bound
\begin{equation}\label{eq:second-moment}
 B_n:=\E\left\|\frac{\nabla^2D_1}{D_1}\right\|_{\mathrm{F}}^2\leq\E\|ZZ^\top-I_n\|_{\mathrm{F}}^2=n(n+1).
\end{equation}
Only its finiteness for fixed $n$ will be needed. Let $\E_s$ denote integration against $\Pi\otimes\gamma_{n,s}$, where $\gamma_{n,s}$ has density $g_s$. For any nonnegative or integrable function $F$ of $\widehat U$, the recentering identity gives
\begin{equation}\label{eq:variancechange}
 \E_sF=\E\left[\frac{g_s(Z)}{g(Z)}F\right]=\E\left[\frac{D_s(Z)}{D_1(Z)}F\right].
\end{equation}
Indeed, the recentering average of $g_s(Z)/g(Z)$ is $D_s/D_1$. The observation point is held fixed in the spatial coordinates while the origin is averaged.

\subsection{Transfer to the Riesz measure}

We need the following consequence of recentering, which converts an integral against the Riesz measure into an expectation under $\Pi$:
\begin{equation}\label{eq:mass-transport}
 \E\int\frac{g(y)}{D_U(y)}f(\mathcal{T}_yU)\,\mu_U(dy)=\E_\Pi f(U),\qquad f\geq0.
\end{equation}
For the proof, the triple $(U,Z,B)$ of Definition \ref{def:admissible} has the same law as $(\mathcal{T}_BU,Z-B,-B)$, because, given $\hU$, the positions of the old and new origins relative to the observation point are independent draws from \eqref{eq:conditional-origin}. Apply this exchange to the expectation of $f(\mathcal{T}_BU)g(B)D_U(Z)/(g(Z-B)D_U(B))$. Integrating over $B$ before the exchange gives the left side of \eqref{eq:mass-transport}. After the exchange the integrand is $f(U)g(B)D_U(Z)/(g(Z)d_U)$, and integrating over $B$ gives the right side.

For later use put $F_s=\mathsf{P}_sU$. The heat equation and \eqref{eq:variancechange} give
\begin{equation}\label{eq:heat-increment-mean}
 \E\frac{2(F_1-U)}{D_1}=\int_0^1\E\frac{D_t}{D_1}\,dt=1.
\end{equation}
The functions in these expectations are evaluated at the observation point.

\section{The extremal vanishing order}\label{sec:extremal}

The invariant distributions constructed in Section \ref{sec:variational} relax the extremal problem for harmonic measure. We now prove that this relaxation is exact and that its extremum is attained. This allows us to work with a distribution of extremal potentials, whose growth exponents at zero and at infinity agree. There are two ingredients: a local comparison of Riesz measures on zero sets with harmonic measures, and a relation between the vanishing order of a normalized potential and the local dimensions of its Riesz measure.

\subsection{Comparison with harmonic measure}

The following observation is local. It does not require that the entire Riesz measure of a subharmonic function be carried by its zero set.
\begin{proposition}[Riesz measures on zero sets]\label{prop:dimension-comparison}
Let $n\geq3$ and let $u$ be a nonnegative subharmonic function on an open set $O\subset\RR^n$, with Riesz measure $\mu=\Delta u$. If $K\subset\{u=0\}$ is compact and is contained in a ball $B\Subset O$, there exist a bounded domain $D\subset O$, a harmonic measure $\omega$ for $D$, and $C<\infty$ such that $\mu\res K\leq C\omega$. In particular, $\mu\res\{u=0\}$ is carried by a Borel set of Hausdorff dimension at most $d_n$.
\end{proposition}
\begin{proof}
We may assume $\mu(K)>0$. Let $\hat K$ be the union of $K$ and the bounded components of $\RR^n\setminus K$. By the maximum principle and upper semicontinuity, $u=0$ on $\hat K\subset B$. Choose a concentric ball $B'\Subset O$ strictly containing $\overline B$. The set $D=B'\setminus\hat K$ is a bounded domain: every point of $D$ can be joined in $D$ to the annulus $B'\setminus\overline B$ by following a path in the unbounded component of $\RR^n\setminus K$ up to its first entry into the annulus.

Choose a pole $p\in B'\setminus\overline B$, let $\omega=\omega_D^p$, and let $G_D$ be the Green function with pole $p$, extended using its Newtonian representative $\mathcal{N}(\cdot-p)-\mathcal{N}*\omega$. Standard Green representation and balayage \cite{AG01,Hel09,PT26} give $G_D\geq0$, $G_D=0$ quasi-everywhere on $\hat K$, and $\Delta G_D=\omega$ on a neighborhood of $\overline B$. Moreover, $G_D$ is bounded there, and is continuous and strictly positive on $\partial B$.

Choose $C$ such that $CG_D\geq u$ on $\partial B$. The function $w=CG_D-u$ is superharmonic on $B\setminus\hat K$. Its lower boundary limits are nonnegative, since $u$ is upper semicontinuous, $u=0$ on $\hat K$, and $G_D\geq0$. The minimum principle gives $w\geq0$ on $B\setminus\hat K$, and the same inequality holds on $\hat K$. On $B$, both $u$ and $G_D$ are locally bounded subharmonic functions. Thus, they belong to $H^1_\loc(B)$, their Riesz measures do not charge polar sets, and their subharmonic and quasi-continuous representatives agree quasi-everywhere. Since $w=0$ quasi-everywhere on $K$ and $\Delta w=C\omega-\mu$, the Kato-type inequality in Lemma \ref{lem:kato} gives $\mu\res K\leq C\omega$.

By the definition of $d_n$, $\omega$ is carried by a Borel set of dimension at most $d_n$. (The infimum defining upper Hausdorff dimension is attained by intersecting a sequence of full-measure sets.) Thus, the same is true for $\mu\res K$. Cover $O$ by countably many relatively compact balls and use inner regularity of $\mu$ on their intersections with the Borel set $\{u=0\}$ to choose countably many such compact sets $K$ carrying $\mu\res\{u=0\}$. Countable stability of Hausdorff dimension proves the last assertion.
\end{proof}

\subsection{Local dimension and vanishing order}

The Gaussian boundary decay estimate of \S\ref{sec:modified} relates the lower local dimension of the Riesz measure at a zero of a potential to the lower logarithmic exponent of its Gaussian averages. The invariances of Definition \ref{def:admissible} give more: the logarithmic exponents exist, and for almost every individual potential the local dimension is constant on a set of full Riesz measure. For fractal distributions, exact-dimensionality of almost every sampled measure follows from Hochman's ergodic decomposition and exact-dimensionality theorem \cite[Theorem 1.3 and Lemma 1.18]{Hoc10}, as stated in \cite[Proposition 3.17]{KSS15}. We give a direct proof that also identifies the dimension with the growth exponent of the potential at infinity. The key point is that translation does not change that exponent.

\begin{proposition}[Local dimension of invariant potentials]\label{prop:local-dimension}
Let $\Pi\in\mathcal{P}_n$. For $\Pi$-almost every $u$ there exists an exponent $\alpha(u)\in(0,a_n]$ such that
\begin{equation}\label{eq:two-sided-growth}
 \lim_{r\downarrow0}\frac{\log M_u(r)}{\log r}=\lim_{r\rightarrow\infty}\frac{\log M_u(r)}{\log r}=\alpha(u),\qquad
 \int\alpha(u)\,d\Pi(u)=\mathcal{G}(\Pi).
\end{equation}
Moreover, $\mu_u$ is exact-dimensional of dimension $n-2+\alpha(u)$. More precisely, for every $u$ outside a set of $\Pi$-measure zero,
\begin{equation}\label{eq:ldimb}
 \lim_{r\downarrow0}\frac{\log\mu_u(B(x,r))}{\log r}=n-2+\alpha(u)
 \quad\text{for $\mu_u$-almost every $x$, and for $x=0$}.
\end{equation}
For these same centers $x$, the Gaussian averages $(\mathsf{P}_{r^2}u)(x)$ have logarithmic exponent $\alpha(u)$ as $r\downarrow0$. Also, $u$ and $\mu_u$ have polynomial growth at infinity.
\end{proposition}
\begin{proof}
Let $T=\mathcal{S}_{1/2}$ and $f(u)=-\log M_u(1/2)$. By Theorem \ref{thm:growth}, on a set of full measure the dilation action is invertible, preserves $\Pi$, and $f$ is positive and integrable. Write $\mathscr{F}$ for the $T$-invariant $\sigma$-field. The multiplicative identity $M_u(rr')=M_u(r)M_{\mathcal{S}_ru}(r')$ gives
\[
 -\log M_u(2^{-k})=\sum_{j=0}^{k-1}f(T^ju),\qquad
 \log M_u(2^k)=\sum_{j=1}^kf(T^{-j}u).
\]
The forward and backward ergodic theorems \cite[Theorem 10.6]{Kal02} show that both sums divided by $k\log2$ converge almost everywhere to $\alpha=\E_\Pi[f\mid\mathscr{F}]/\log2$. In particular, $\alpha>0$ almost everywhere and $\int\alpha\,d\Pi=\mathcal{G}(\Pi)$. Monotonicity of $M_u$ extends both limits from dyadic radii to all radii, proving \eqref{eq:two-sided-growth} except for the upper bound on $\alpha$.

To pass from the origin to a typical Riesz point, we use that growth at infinity is unchanged by a fixed translation. First we compute the dimension at the origin. Rescaling the Riesz measure gives
\begin{equation}\label{eq:mass-rescaling}
 \mu_u(B(0,r))=r^{n-2}M_u(r)\,\mu_{\mathcal{S}_ru}(B(0,1)).
\end{equation}
To control the last factor, put $A_L=\{u:L^{-1}\leq\mu_u(B(0,1))\leq L\}$ for integers $L\geq1$. By Theorem \ref{thm:growth}, these sets increase to a set of full measure. Their conditional probabilities given $\mathscr{F}$ therefore increase to one almost everywhere. By the ergodic theorem, almost every orbit visits some $A_L$ with positive limiting frequency $p$. Its successive return indices $j_k$ satisfy $k/j_k\rightarrow p$, so $j_{k+1}/j_k\rightarrow1$. Along $r=2^{-j_k}$ the final factor in \eqref{eq:mass-rescaling} is bounded above and below. Thus, the logarithmic exponent of the ball masses along these radii is $n-2+\alpha(u)$. Monotonicity of ball masses and $j_{k+1}/j_k\rightarrow1$ give the same exponent at all intermediate radii. Hence
\begin{equation}\label{eq:ldim0}
 \lim_{r\downarrow0}\frac{\log\mu_u(B(0,r))}{\log r}=n-2+\alpha(u)\quad\text{for $\Pi$-almost every $u$}.
\end{equation}

By recentering invariance and equivalence of $\pi_{u,z}$ and $\mu_u$, for almost every $u$ the recentered potential $\mathcal{T}_xu$ satisfies \eqref{eq:two-sided-growth} and \eqref{eq:ldim0} for $\mu_u$-almost every $x$. Its growth exponent equals $\alpha(u)$: for every fixed $x$ and $r\geq1$, comparison of the Gaussian kernels gives
\[
 c_{n,x}M_u(r/\sqrt2)\leq(\mathsf{P}_{r^2}u)(x)\leq C_{n,x}M_u(\sqrt2r).
\]
For example, the upper bound follows from $|y-x|^2\geq |y|^2/2-|x|^2$; the lower bound follows by interchanging the two centers and using variance $r^2/2$. Since $M_{\mathcal{T}_xu}(r)=(\mathsf{P}_{r^2}u)(x)/(\mathsf{P}_1u)(x)$, taking the exponent at infinity gives $\alpha(\mathcal{T}_xu)=\alpha(u)$. Now the exponent at zero of $M_{\mathcal{T}_xu}$ is $\alpha(u)$ as well. Also, $\mu_{\mathcal{T}_xu}(B(0,r))=\mu_u(B(x,r))/(\mathsf{P}_1u)(x)$, so \eqref{eq:ldim0} for $\mathcal{T}_xu$ proves \eqref{eq:ldimb}. In particular, $\mu_u$ is exact-dimensional, although its dimension may depend on $u$.

Since $u\mu_u=0$, Proposition \ref{prop:dimension-comparison} and the density characterization of upper Hausdorff dimension \cite[Theorem 6.9(1)]{Mat95} show that $n-2+\alpha(u)\leq d_n=n-2+a_n$. Finally, the mean value inequality gives $\sup_{B(0,R)}u\leq C_n M_u(2R)$ for $R\geq1$, and testing $\Delta u$ against a cutoff supported in $B(0,2R)$ and equal to one on $B(0,R)$ gives $\mu_u(B(0,R))\leq C_nR^{n-2}\sup_{B(0,2R)}u$. The exponent at infinity in \eqref{eq:two-sided-growth} thus implies, for each $\epsilon>0$,
\[
 \sup_{B(0,R)}u=O_{u,\epsilon}(R^{\alpha(u)+\epsilon}),\qquad
 \mu_u(B(0,R))=O_{u,\epsilon}(R^{n-2+\alpha(u)+\epsilon})\quad\text{for all }R\geq1.
\]
This proves the proposition.
\end{proof}

The Gaussian recentering identity also gives Hochman's quasi-Palm property. Let $Q=[-1,1]^n$ and let $P$ be the image of $\Pi$ under $u\mapsto\mu_u^*=\mu_u/\mu_u(Q)$, a measure on all of $\RR^n$. Normalization on $Q$ intertwines dilations and translations, since $(\mu_{\mathcal{S}_ru})^*(A)=\mu_u(rA)/\mu_u(rQ)$ and $(\mu_{\mathcal{T}_bu})^*(A)=\mu_u(b+A)/\mu_u(b+Q)$. In particular, $P$ is scale invariant.

For the quasi-Palm property, fix a bounded open neighborhood $N$ of zero and a Borel set $E$ of normalized measures. Since $\pi_{u,z}$ and $\mu_u^*$ are equivalent, $\int\!\int_N\mathbf{1}_E((\mu_{\mathcal{T}_bu})^*)\,\mu_u^*(db)\,d\Pi(u)$ vanishes precisely when the corresponding integral against the recentering kernel vanishes. Exchanging the two origins as in \eqref{eq:mass-transport} gives $\E[\mathbf{1}_E(\mu_U^*)\pi_{U,Z}(-N)]$ for the latter integral. Its weight is positive almost surely since $0\in\spt\mu_U$. Thus, moving the origin to a typical mass point in $N$ preserves the null sets of $P$. This makes $P$ a fractal distribution \cite[Definitions 1.1--1.2]{Hoc10}. The direct proof above also gives
\begin{equation}\label{eq:mean-exact-dimension}
 \int\overline{\dim}_H\,\mu_u\,d\Pi(u)=n-2+\mathcal{G}(\Pi)=n-\mathcal{I}(\Pi),
\end{equation}
by Proposition \ref{prop:local-dimension} and Theorem \ref{thm:growth}.

\subsection{Proof of the variational characterization}

\begin{proof}[Proof of Theorem \ref{thm:variational}]
By Proposition \ref{prop:realization} and the remarks after its proof, $\sup_{\overline{\mathcal{P}}_n}\mathcal{G}\geq a_n$. Conversely, Proposition \ref{prop:local-dimension} gives $\mathcal{G}(\Pi)=\int\alpha\,d\Pi\leq a_n$ for every $\Pi\in\mathcal{P}_n$. The same upper bound holds on $\overline{\mathcal{P}}_n$: the constant profile contributes zero, and restriction to the nonconstant profiles, followed by normalization, preserves both invariances.

By Proposition \ref{prop:compact}, $\overline{\mathcal{P}}_n$ is compact in the weak topology of probability measures on $L^2(g)$ and $\mathcal{G}$ is continuous there. Thus, its maximum is attained. Since $a_n\geq1$, a maximizer cannot charge the constant profile: otherwise restriction to the nonconstant profiles and normalization would increase its mean vanishing order. Therefore, the maximum is attained in $\mathcal{P}_n$. The remaining variational identities follow from Theorem \ref{thm:growth}.

For a maximizing distribution, $\alpha(u)\leq a_n$ almost everywhere, while $\int\alpha\,d\Pi=a_n$. Hence $\alpha(u)=a_n$ almost everywhere. Apply Proposition \ref{prop:local-dimension}.
\end{proof}

Theorem \ref{thm:variational} also gives a proof of Bourgain's theorem. Indeed, if $b_n=0$, then a minimizing distribution satisfies $\mathcal{I}(\Pi)=0$. By Definition \ref{def:admissible}, for $\Pi$-almost every $u$, $\nabla\log D_u=0$ almost everywhere with respect to $\gamma_n$. Since $D_u=\mathsf{P}_1\mu_u$ is positive and smooth, it is constant, say $c_u>0$. By Proposition \ref{prop:local-dimension}, $\mu_u$ has polynomial growth. Gaussian convolution is injective on tempered distributions: its Fourier multiplier is smooth and nowhere zero, so vanishing of the product implies vanishing of the distribution by testing locally in frequency. Applying this to $\mu_u-c_u\mathcal{L}^n$ gives $\mu_u=c_u\mathcal{L}^n$. The vanishing relation $u\mu_u=0$ contradicts $\int ug=1$. Thus, $b_n>0$, or equivalently $a_n<2$. No use of Bourgain's theorem is needed in the proof of the variational characterization.

\section{Gradient flux and the average curvature identity}\label{sec:stationary}\label{sec:flux-proof}

\begin{figure}[t]
\begin{center}
\begin{tabular}{@{}c@{\hspace{0.6cm}}c@{}}
\begin{tikzpicture}[>=stealth, every node/.style={font=\small}]
  \draw[PTblue, line width=1.1pt] (0.00,0.00) -- (0.05,-0.07) -- (0.09,-0.06) -- (0.14,-0.04) -- (0.18,-0.03) -- (0.23,-0.03) -- (0.27,-0.01) -- (0.32,-0.03) --
    (0.36,-0.11) -- (0.41,-0.14) -- (0.45,-0.08) -- (0.50,-0.06) -- (0.54,-0.12) -- (0.59,-0.18) -- (0.63,-0.13) -- (0.68,-0.08) --
    (0.72,-0.04) -- (0.77,-0.05) -- (0.82,-0.06) -- (0.86,-0.06) -- (0.91,-0.02) -- (0.95,0.03) -- (1.00,-0.01) -- (1.04,0.06) --
    (1.09,0.08) -- (1.13,0.03) -- (1.18,0.05) -- (1.22,0.07) -- (1.27,0.09) -- (1.31,0.07) -- (1.36,0.03) -- (1.40,0.02) --
    (1.45,0.11) -- (1.50,0.05) -- (1.54,0.08) -- (1.59,0.07) -- (1.63,0.04) -- (1.68,0.08) -- (1.72,0.07) -- (1.77,0.11) --
    (1.81,0.16) -- (1.86,0.15) -- (1.90,0.15) -- (1.95,0.17) -- (1.99,0.18) -- (2.04,0.12) -- (2.08,0.12) -- (2.13,0.17) --
    (2.17,0.15) -- (2.22,0.17) -- (2.27,0.10) -- (2.31,0.14) -- (2.36,0.18) -- (2.40,0.07) -- (2.45,0.07) -- (2.49,0.08) --
    (2.54,0.10) -- (2.58,0.15) -- (2.63,0.14) -- (2.67,0.08) -- (2.72,0.07) -- (2.76,0.04) -- (2.81,0.10) -- (2.85,0.05) --
    (2.90,0.06) -- (2.95,0.14) -- (2.99,0.17) -- (3.04,0.23) -- (3.08,0.26) -- (3.13,0.23) -- (3.17,0.23) -- (3.22,0.29) --
    (3.26,0.32) -- (3.31,0.34) -- (3.35,0.31) -- (3.40,0.40) -- (3.44,0.40) -- (3.49,0.38) -- (3.53,0.30) -- (3.58,0.29) --
    (3.62,0.30) -- (3.67,0.32) -- (3.72,0.27) -- (3.76,0.33) -- (3.81,0.30) -- (3.85,0.30) -- (3.90,0.22) -- (3.94,0.27) --
    (3.99,0.27) -- (4.03,0.26) -- (4.08,0.24) -- (4.12,0.26) -- (4.17,0.28) -- (4.21,0.28) -- (4.26,0.21) -- (4.30,0.22) --
    (4.35,0.22) -- (4.40,0.20) -- (4.44,0.14) -- (4.49,0.11) -- (4.53,0.15) -- (4.58,0.14) -- (4.62,0.21) -- (4.67,0.20) --
    (4.71,0.23) -- (4.76,0.22) -- (4.80,0.19) -- (4.85,0.19) -- (4.89,0.16) -- (4.94,0.16) -- (4.98,0.22) -- (5.03,0.22) --
    (5.08,0.28) -- (5.12,0.34) -- (5.17,0.31) -- (5.21,0.30) -- (5.26,0.38) -- (5.30,0.40) -- (5.35,0.33) -- (5.39,0.33) --
    (5.44,0.27) -- (5.48,0.26) -- (5.53,0.22) -- (5.57,0.21) -- (5.62,0.09) -- (5.66,0.07) -- (5.71,0.02) -- (5.75,-0.04) --
    (5.80,0.00);
  \node[PTblue] at (5.25,-0.17) {$\spt\mu_U$};
  \draw[densely dotted] (1.99,0.18) circle (1.9);
  \draw[dashed, PTmagenta] (4.74,1.53) circle (0.9);
  \draw[->, PTmagenta, thick] (4.74,1.53) -- ++(74:0.9) node[pos=1, above=0pt] {$v$};
  \draw[->, PTmagenta] (4.74,1.53) -- ++(-15:0.9) node[pos=0.55, above=-1pt] {$\ell$};
  \fill[PTmagenta] (4.74,1.53) circle (1.7pt) node[below left=1pt] {$x$};
  \draw[->] (1.99,0.18) -- (2.70,1.47);
  \fill (1.99,0.18) circle (1.7pt) node[below left=1pt] {$0$};
  \fill (2.74,1.53) circle (1.7pt) node[above=3pt] {$Z$};
  \node at (0.49,1.78) {$\gamma_n$};
\end{tikzpicture}
&
\begin{tikzpicture}[>=stealth, every node/.style={font=\small}, box/.style={draw, inner sep=5pt}]
  \node[box] (n0) at (0,-0.00) {\makebox[6.3cm]{$U$, with $0\in\spt\mu_U$\hfill law $\Pi$}};
  \node[box] (n1) at (0,-1.45) {\makebox[6.3cm]{$\widehat U=U(Z+\cdot)/D_U(Z)$\hfill law $\mathfrak{m}$}};
  \node[box] (n2) at (0,-2.90) {\makebox[6.3cm]{$V=a\,\widehat U$\hfill intensity $\mathcal{M}$}};
  \node[box] (n3) at (0,-4.35) {\makebox[6.3cm]{$\phi=V(x+\ell\,\cdot)/V(x)$\hfill law $\mathfrak{f}$}};
  \draw[->] (n0) -- (n1) node[pos=0.5, right=2pt] {observe at $Z\sim\gamma_n$};
  \draw[->] (n1) -- (n2) node[pos=0.5, right=2pt] {restore the amplitude, $da/a^2$};
  \draw[->] (n2) -- (n3) node[pos=0.5, right=2pt] {weight by $|\nabla V|^2/V$};
\end{tikzpicture}\\[2pt]
(a) & (b)
\end{tabular}
\end{center}
\caption{Three ways to observe a potential. (a) The origin $0\in\spt\mu_U$, a Gaussian observation point $Z$, and a point $x$ of positive gradient with its gradient length $\ell$ and gradient direction $v$. (b) The corresponding laws: the invariant distribution $\Pi$, the sample-centered law $\mathfrak{m}$, the translation-invariant $\sigma$-finite intensity $\mathcal{M}$, and the flux law $\mathfrak{f}$. The other three laws are probability distributions.}
\label{fig:observations}
\end{figure}
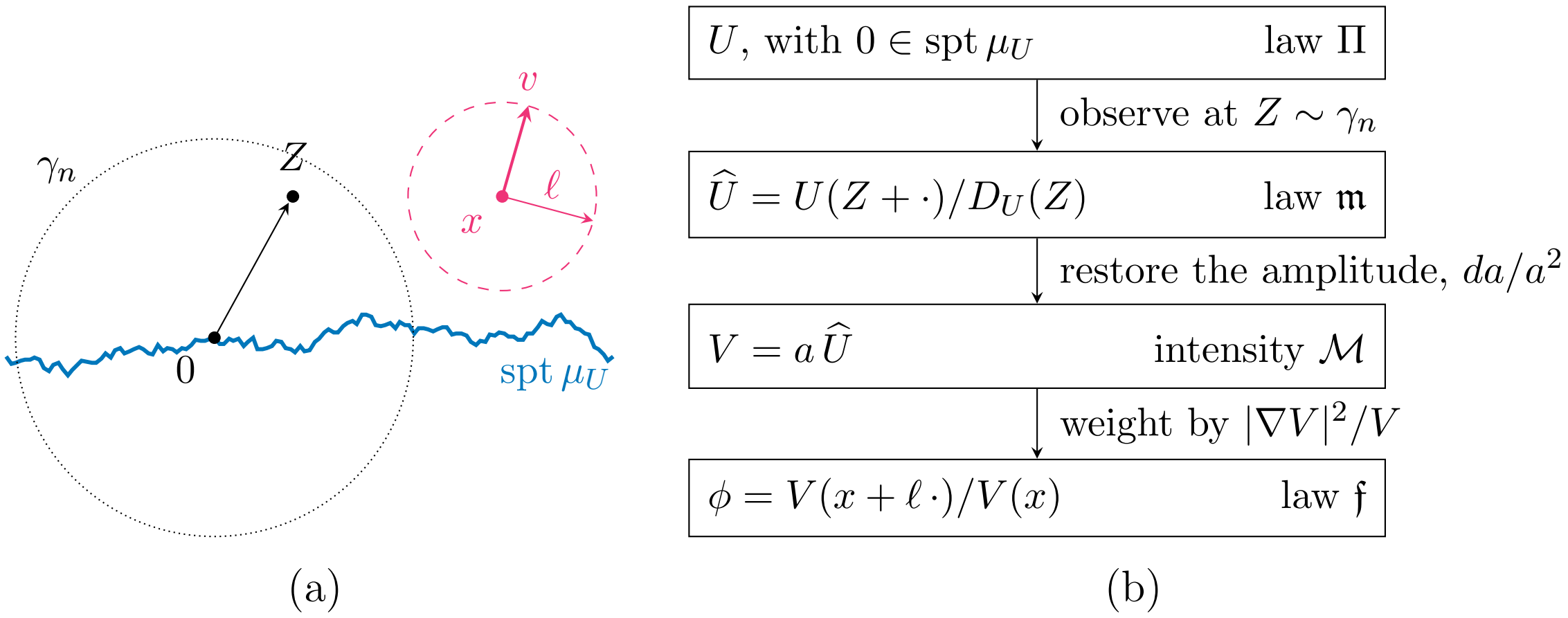

Fix a maximizing distribution $\Pi$ in Theorem \ref{thm:variational} and write $b=b_n$. Our goal is to identify $w_n/(1+w_n)$ as the mean normalized second derivative in the gradient direction. For this we must pass from a typical Riesz point, where the potential vanishes, to a typical point of gradient flux, where we can follow its increase. The passage is made in three steps (Figure \ref{fig:observations}): we move the origin to a Gaussian observation point, restore the amplitude of the potential to obtain a translation-invariant measure, and weight by the gradient flux.

For a smooth positive potential $V$ at a point of nonzero gradient, write $\ell=V/|\nabla V|$ and $v=\nabla V/|\nabla V|$. Moving with velocity $\ell v$ makes $s=\log V$ a time coordinate. By coarea, integrating the flux $|\nabla V|\,d\Haus^{n-1}$ on equipotentials over $s$ gives the volume density $Q=|\nabla V|^2/V$. The identity $Q\ell v=\nabla V$ explains the choice of density. This flux has divergence $\Delta V$, which for our potentials is carried by the zero set. We use the weak form of this identity to construct stationary trajectories.

\subsection{Observation points and the heat-scale decomposition}\label{sec:scales}

Under $\Pi\otimes\gamma_n$, move the origin to the observation point $Z$ and normalize the potential by its smoothed Riesz density there. For a fixed observation point, resampling the origin as in \eqref{eq:recenter-integral} leaves the potential $\widehat U$ of \eqref{eq:hatU} unchanged. Denote its law by $\mathfrak{m}$. We call a potential distributed according to $\mathfrak{m}$ a sample-centered profile and denote it by $u$. Write $F_t^u=\mathsf{P}_tu$ and $D_t^u=\mathsf{P}_t\Delta u$, so that $D_1^u(0)=1$, and omit the superscript for a fixed potential. By the consequence of Theorem \ref{thm:variational} just proved, $a_n<2$. Proposition \ref{prop:local-dimension} and Theorem \ref{thm:variational} give, for $0<\epsilon<2-a_n$,
\begin{equation}\label{eq:subquadratic}
 u(x)=O_u((1+|x|)^{a_n+\epsilon}),\qquad
 \Delta u(B(0,R))=O_u(R^{n-2+a_n+\epsilon})\quad\text{for all }R\geq1.
\end{equation}
These estimates persist under translations and positive dilations and multiplications.

For a potential $V$ put $E_*(V)=\{V>0,\ |\nabla V|>0\}$. The law $\mathfrak{m}$ is not dilation invariant, but it transforms in a simple way under the variance-scale action
\[
 \mathscr{T}_tu(x)=\frac{u(\sqrt t\,x)}{tD_t^u(0)},\qquad t>0,
\]
which satisfies $\mathscr{T}_t\mathscr{T}_s=\mathscr{T}_{ts}$. The variance change \eqref{eq:variancechange} and dilation invariance imply
\begin{equation}\label{eq:tilt}
 \int D_t^u(0)f(\mathscr{T}_tu)\,d\mathfrak{m}(u)=\int f(u)\,d\mathfrak{m}(u)
 \quad\text{for all }f\geq0.
\end{equation}
Indeed, changing the variance of the observation point to $t$ and then scaling both the profile and the observation point by $\sqrt t$ recovers the original law of the sample-centered profile.

The factor $D_t^u(0)$ disappears if we weight by the potential itself. Put $d\sigma(u)=2u(0)\,d\mathfrak{m}(u)$. Then \eqref{eq:tilt} gives
\begin{equation}\label{eq:scale-measure}
 (\mathscr{T}_t)_\sharp\sigma=t\sigma.
\end{equation}
On each orbit of this action through a profile of positive value at zero we choose the representative $w$ whose heat average at variance one is twice its value at zero, and call it the \emph{shape} of the orbit. The factor two fixes the relative heat increment to be one, giving a convenient scale coordinate.

\begin{lemma}[Heat-scale decomposition]\label{lem:scale}
There exist a constant $c>0$ and a probability measure $\eta$ on sample-centered potentials $w$ satisfying $w(0)>0$ and $F_1^w(0)=2w(0)$, such that, with
\[
 h(t)=\frac{F_t^w(0)-w(0)}{w(0)},\qquad
 p(t)=h'(t)=\frac{D_t^w(0)}{2w(0)},
\]
one has $h(1)=1$ and
\begin{equation}\label{eq:scale-disintegration}
 \int_{\{u(0)>0\}} f(u)\,d\mathfrak{m}(u)
  =c\int\int_0^\infty f(\mathscr{T}_tw)p(t)\,\frac{dt}{t}\,d\eta(w)
  \quad\text{for all }f\geq0.
\end{equation}
For $\eta$-almost every $w$, $h$ is a strictly increasing bijection of $(0,\infty)$ onto $(0,\infty)$.
\end{lemma}
\begin{proof}
For $u(0)>0$, let $\tau(u)$ be the unique time for which $F_{\tau(u)}^u(0)=2u(0)$. The heat mean tends to $u(0)$ at zero, is strictly increasing because $D_t^u>0$, and tends to infinity at infinity. The last assertion follows from the positive growth exponent in Theorem \ref{thm:variational}: for any fixed shift $a$, $g_t(a-y)\geq 2^{-n/2}e^{-|a|^2/t}g_{t/2}(y)$, so a fixed translation preserves divergence of the heat mean. These properties hold throughout the scale orbit of almost every $u$. The unique time $\tau$ is measurable, and
\[
 \tau(\mathscr{T}_tu)=\tau(u)/t,\qquad w=\mathscr{T}_{\tau(u)}u
\]
is invariant along the orbit.

Set $c=\sigma\{\tau\leq1\}$. On this set, $2u(0)\leq J(u)$, where $J(u)=2(F_1^u(0)-u(0))$, so $c\leq1$ by \eqref{eq:heat-increment-mean}. By \eqref{eq:scale-measure}, $\sigma\{\tau\leq r\}=rc$ for every $r>0$; hence $c>0$, since the positive-potential set has positive $\sigma$-measure. Define $\eta$ as the law of $w$ under $c^{-1}\sigma\res\{\tau\leq1\}$. The same scaling identity gives $\sigma\{w\in E,\tau\leq r\}=rc\eta(E)$ for each measurable $E$. Thus, $(w,\tau)$ has measure $c\,d\eta\,d\tau$ under $\sigma$. Since $u=\mathscr{T}_{1/\tau}w$, changing variables to $t=1/\tau$ and dividing by $2u(0)=1/(tp(t))$ proves \eqref{eq:scale-disintegration}.
\end{proof}

At a fixed shape write $s_t=\nabla\log D_t^w(0)$ and $M_t=\nabla^2D_t^w(0)/D_t^w(0)$. By \eqref{eq:scale-disintegration}, $\E|S|^2=b$, and \eqref{eq:second-moment},
\begin{equation}\label{eq:budgets}
\begin{aligned}
 c\int\int_0^\infty p(t)\frac{dt}{t}\,d\eta&=P,\\
 c\int\int_0^\infty p(t)|s_t|^2\,dt\,d\eta&\leq b,\\
 c\int\int_0^\infty tp(t)\|M_t\|_{\mathrm{F}}^2\,dt\,d\eta&\leq B_n,
\end{aligned}
\end{equation}
where $P=\mathfrak{m}\{u(0)>0\}\leq1$. Indeed the two derivative ratios under $\mathscr{T}_t$ acquire factors $\sqrt t$ and $t$, respectively. In particular all three shape integrals are finite a.e.

\subsection{The flux distribution and its regularity}

Use the heat increment $x=h(t)$ as parameter, so $dx=p(t)\,dt$, and put
\[
 A(x)=\frac{\nabla F_t^w(0)}{w(0)},\qquad A'(x)=s_t.
\]
The derivative identity follows from the heat equation. By \eqref{eq:budgets}, $A'\in L^2(0,\infty)$ for almost every shape. In particular $A$ has a limit $A_0$ at zero and $A(x)/(1+x)\rightarrow0$ at infinity. At Lebesgue points of the weak gradient, heat smoothing gives $A_0=\nabla w(0)/w(0)$; this is an almost sure property of the sample-centered profiles and is preserved along their scale orbits. The Gaussian tails are harmless by local Sobolev regularity and polynomial growth.

\begin{lemma}[Flux mass]\label{lem:boundary}
The weight $|A_0|^2$ on shapes has total mass given by the extremal vanishing order, allowing us to normalize the flux law below:
\begin{equation}\label{eq:boundary-energy}
 c\int |A_0|^2\,d\eta=\E_\Pi d_U=a_n.
\end{equation}
\end{lemma}
\begin{proof}
We first justify a single integration by parts. Write $F=F_1$, $D=D_1$, and let $M=\E[|Z|^2\mid\widehat U]$. By \eqref{eq:conditional-origin} and Jensen's inequality, for $1/2\leq t\leq1$,
\[
 \frac{D_t}{D}=\E\left[\frac{g_t(Z)}{g(Z)}\,\middle|\,\widehat U\right]
 \geq e^{-(1-t)M}.
\]
Since $F\geq\tfrac12\int_0^1 D_t\,dt$, this gives $D/F\leq 4e^{1/2}(1+M)$ by integrating over $1-1/(2(1+M))\leq t\leq1$. Thus, $\E(D/F)<\infty$.

We need $\nabla\log F$ and $\nabla U/F$ in $L^2$ of the joint law. Let $0\leq\zeta_R\leq1$ be smooth radial cutoffs increasing to one, with $|\nabla\zeta_R|\leq C/R$. Test $\Delta\log F=D/F-|\nabla\log F|^2$ against $\zeta_R^2g$. Young's inequality bounds $\int\zeta_R^2g|\nabla\log F|^2$ by $2\int gD/F+\int g|2\nabla\zeta_R-z\zeta_R|^2$, whose expectation is bounded uniformly in $R$. Next test $\Delta U=\mu_U$ against $\zeta_R^2gU/F^2$ using Lemma \ref{lem:pairing}. The measure term vanishes because $U\mu_U=0$. Since $0\leq U/F\leq1$, the same estimate bounds $\int\zeta_R^2g|\nabla U/F|^2$ by $\int g|2\nabla\zeta_R-z\zeta_R-2\zeta_R\nabla\log F|^2$. The first estimate controls the additional term. Taking expectations and letting $R\rightarrow\infty$ gives both integrability claims.

Now apply \eqref{eq:mass-transport} to $f(u)=d_u$. Pairing the measure with $\zeta_R g/F$, letting $R\rightarrow\infty$, and conditioning the Gaussian term by \eqref{eq:conditional-moments}, we obtain
\begin{equation}\label{eq:direct-flux}
 \E_\Pi d_U=\E\int\frac{g}{F}\,d\mu_U
 =\E\left[\frac{\nabla U}{F}\cdot(\nabla\log F-S)\right].
\end{equation}
All products in the pairing are integrable by the preceding estimates, and the differentiated cutoff tends to zero in mean. The gradient of $U$ vanishes almost everywhere on $\{U=0\}$, so only positive-potential scales contribute.

On the scale orbit of $w$ the two factors on the right of \eqref{eq:direct-flux} are $\sqrt t A_0/(1+x)$ and $\sqrt t(A/(1+x)-A')$. Disintegrating by \eqref{eq:scale-disintegration} and using $dx=p(t)\,dt$ gives
\[
 \E_\Pi d_U=-c\int\int_0^\infty A_0\cdot\left(\frac{A(x)}{1+x}\right)'dx\,d\eta
 =c\int|A_0|^2\,d\eta.
\]
Fubini is justified by the absolute integrability of the product in \eqref{eq:direct-flux}; the boundary at infinity vanishes because $A'\in L^2$. Finally $\E_\Pi d_U=a_n$ by \eqref{eq:growthlaw}.
\end{proof}

We now define the Hessian of a shape at the origin and normalize the shape by its gradient. By subquadratic growth ($a_n<2$), $\nabla^2F_t^w(0)\rightarrow0$ as $t\rightarrow\infty$. Integrating the differentiated heat equation gives, for $T>0$,
\[
 \frac{\nabla^2 F_T^w(0)}{w(0)}=-\int_T^\infty p(t)M_t\,dt.
\]
The integral converges absolutely down to $T=0$, since Cauchy--Schwarz and \eqref{eq:budgets} give
\begin{equation}\label{eq:hessian-budget}
 c\int\int_0^\infty p(t)\|M_t\|_{\mathrm{F}}\,dt\,d\eta\leq\sqrt{B_n P}.
\end{equation}
Write $H_w(0)=\lim_{T\downarrow0}\nabla^2F_T^w(0)$ for the resulting heat-limit Hessian. At shapes where $A_0\neq0$, set
\[
 \ell=|A_0|^{-1},\qquad \phi(y)=\frac{w(\ell y)}{w(0)},\qquad
 v=\nabla\phi(0),\qquad \kappa=v^\top H_\phi(0)v.
\]
The normalization $\phi(0)=|\nabla\phi(0)|=1$ fixes amplitude and length at a regular observation point. At $x\in E_*(V)$ we first translate $x$ to zero. Derivatives at the observation point are taken at Lebesgue points, with $H_\phi$ given by the heat limit above.

\begin{definition}[Flux law]\label{def:flux-law}
The \emph{flux law} $\mathfrak{f}$ is the law of $\phi$ under the weight $a_n^{-1}c|A_0|^2d\eta$ on $\{A_0\neq0\}$. It is a probability measure by Lemma \ref{lem:boundary}.
\end{definition}

Changing the variance by a factor $\ell^2$ in \eqref{eq:scale-disintegration} gives
\begin{equation}\label{eq:flux-disintegration}
 \int_{\{0\in E_*(u)\}}f(u)\,d\mathfrak{m}(u)
 =\frac{a_n}2\int\int_0^\infty f(\mathscr{T}_t\phi)D_t^\phi(0)\,\frac{dt}{t}\,d\mathfrak{f}(\phi).
\end{equation}
In these coordinates the Hessian bound \eqref{eq:hessian-budget} becomes
\begin{equation}\label{eq:curvature-transfer}
 a_n\int\|H\|_{\mathrm{F}}\,d\mathfrak{f}\leq\sqrt{B_nP}.
\end{equation}
The Riesz measures are singular by exact dimensionality, so differentiation of measures gives $D_\epsilon^U\rightarrow0$ at Lebesgue-a.e.~point (the Gaussian tails are controlled by polynomial growth). Disintegration then gives $\tr H=0$ almost surely under $\mathfrak{f}$.

Multiplying \eqref{eq:flux-disintegration} by $(\mathscr{T}_t\phi)(0)=1/(tD_t^\phi(0))$ and changing variables to $\ell=t^{-1/2}$ gives
\begin{equation}\label{eq:value-length}
 u(0)\,d\mathfrak{m}(u)=a_n\ell\,d\ell\,d\mathfrak{f}(\phi)\quad\text{on }0\in E_*(u).
\end{equation}
This is the pushforward under $u\mapsto(\ell,\phi)$. The factor $\ell\,d\ell$ is the origin of the mass $1/2$ in \S\ref{sec:contact}.

\subsection{Weighted Hessian regularity}

Put
\[
 \mathcal{H}_V(x)=\tfrac12\int_0^\infty\|\nabla^2D_t^V(x)\|_{\mathrm{F}}\,dt.
\]
This quantity may be infinite at a zero of $V$; products of the form $V\mathcal{H}_V$ are defined there to be zero. We claim that $V\mathcal{H}_V\in L^1_\loc$ almost surely. To see this, recall that for $u=\mathscr{T}_tw$,
\[
 \mathcal{H}_u(0)=\frac{\mathcal{H}_w(0)}{D_t^w(0)},\qquad
 \frac{u(0)\mathcal{H}_u(0)}{(F_1^u(0))^2}
 =\frac{t\mathcal{H}_w(0)}{w(0)(1+h(t))^2}.
\]
The scale decomposition \eqref{eq:scale-disintegration}, the substitution $x=h(t)$, and \eqref{eq:hessian-budget} give
\[
 \E\left[\frac{U(Z)\mathcal{H}_U(Z)}{(F_1^U(Z))^2}\right]
 =c\int\frac{\mathcal{H}_w(0)}{w(0)}\,d\eta(w)
     \int_0^\infty\frac{dx}{(1+x)^2}\leq\sqrt{B_nP}.
\]
For each profile the weight $g/(F_1^U)^2$ is positive and bounded below on compact sets. The claimed local integrability follows and is preserved under translations, dilations and positive multiples. By the formula for $\nabla^2F_T^w(0)$ above, $\nabla^2F_\epsilon^V(x)$ converges at almost every positive point to a matrix $H_V(x)$, with norm bounded by $\mathcal{H}_V(x)$. Define $H_V=0$ at the remaining points. Dominated convergence yields $V\nabla^2F_\epsilon^V\rightarrow VH_V$ in $L^1_\loc$.

In fact
\begin{equation}\label{eq:weighted-hessian}
 F_\epsilon^V\nabla^2 F_\epsilon^V\longrightarrow VH_V\quad\text{in }L^1_\loc.
\end{equation}
By the Caccioppoli inequality \eqref{eq:caccioppoli}, $V\in H^1_\loc$. On a compact set, $\|F_\epsilon^V-V\|_2=o(\sqrt\epsilon)$ and $\|\nabla^2F_\epsilon^V\|_2=O(\epsilon^{-1/2})$. These follow by localizing $V$ with a smooth cutoff and using Plancherel: the multipliers $(e^{-\epsilon|\xi|^2/2}-1)/\sqrt\epsilon$ tend to zero and are bounded by $C|\xi|$, while $\sqrt\epsilon|\xi|^2e^{-\epsilon|\xi|^2/2}\leq C|\xi|$. The remainder after localization is exponentially small on the compact by polynomial growth. Cauchy--Schwarz proves \eqref{eq:weighted-hessian}. We will also use $\nabla F_\epsilon^V\rightarrow\nabla V$ in $L^2_\loc$ and at Lebesgue points of the gradient, and $F_\epsilon^V\rightarrow V$ pointwise for the subharmonic representative.

The vanishing relation gives, for every compact $K$ and $\delta>0$,
\begin{equation}\label{eq:smoothed-contact}
 \int_K D_\epsilon^V(x)\mathbf{1}_{\{F_\epsilon^V(x)\geq\delta\}}\,dx\longrightarrow0.
\end{equation}
Indeed, expand the convolution as a $\mu_V$-integral with $x=a+\sqrt\epsilon z$. At $\mu_V$-almost every $a$, $V(a)=0$. Nonnegativity, upper semicontinuity and polynomial growth imply $F_\epsilon^V(a+\sqrt\epsilon z)\rightarrow0$ for every fixed $z$. Dominated convergence on a fixed enlarged compact of $a$, and the Gaussian tail bound outside it, prove \eqref{eq:smoothed-contact}.

\begin{remark}[Level-surface geometry]\label{rem:level-geometry}
The compression of $H$ to $v^\perp$, which enters the Jacobian in \S\ref{sec:contact}, has a classical geometric interpretation. For $\mathfrak{f}$-almost every normalized potential $\phi$, put $F_\epsilon=\mathsf{P}_\epsilon\phi$. At the origin, $\nabla F_\epsilon(0)\rightarrow v$ and $\nabla^2 F_\epsilon(0)\rightarrow H$. The implicit function theorem gives a smooth local hypersurface $\Sigma_\epsilon=\{F_\epsilon=F_\epsilon(0)\}$ through the origin for every sufficiently small $\epsilon$. With the normal $v_\epsilon=\nabla F_\epsilon/|\nabla F_\epsilon|$ pointing toward increasing potential, write $P_\epsilon=I-v_\epsilon(0)v_\epsilon(0)^\top$ and $P=I-vv^\top$. The tangent planes converge to $v^\perp$, and the second fundamental forms, extended by zero in the normal direction, converge at the observation point:
\[
 \frac{P_\epsilon\nabla^2F_\epsilon(0)P_\epsilon}{|\nabla F_\epsilon(0)|}\longrightarrow PHP.
\]
Here our convention for the second fundamental form is $\langle D_ev_\epsilon,e'\rangle$. In particular, the eigenvalues of $B=(PHP)|_{v^\perp}$ are the limiting transverse principal curvatures, and their sum is $-\kappa$, since $\operatorname{tr}H=0$. These are limits at a common point of smooth level sets, not an assertion of a smooth limiting hypersurface.
\end{remark}

\subsection{The translation-invariant intensity}

For a sample-centered profile $u$ define $\theta_xu(y)=u(x+y)/D_1^u(x)$. By the conditional law \eqref{eq:conditional-origin}, the density ratio $g(Z-x)/g(Z)$ of the Gaussian centered at $x$ has conditional mean $D_1^u(-x)$. Thus, $\int f(\theta_xu)d\mathfrak{m}=\int D_1^u(-x)f(u)d\mathfrak{m}$. Using $D_1^{\theta_xu}(-x)=1/D_1^u(x)$ gives the equivalent identity
\[
 \int D_1^u(x) f(\theta_xu)\,d\mathfrak{m}(u)=\int f(u)\,d\mathfrak{m}(u).
\]
A translation changes the smoothed Riesz density used to normalize the profile. To absorb that change, restore the amplitude $a$ and define the $\sigma$-finite measure $\mathcal{M}$, which we call the intensity, by
\[
 \int f(V)\,d\mathcal{M}(V)=\int\int_0^\infty f(au)\,\frac{da}{a^2}\,d\mathfrak{m}(u).
\]
Since $a=D_1^V(0)$, the representation is unique. Translation by $x$ sends $(u,a)$ to $(\theta_xu,aD_1^u(x))$; the last identity and change of amplitude show that $\mathcal{M}$ is translation invariant.

At positive-gradient points of $V$ put
\[
 Q(V,x)=\frac{|\nabla V(x)|^2}{V(x)},\quad
 \ell(V,x)=\frac{V(x)}{|\nabla V(x)|},\quad
 \phi(V,x)(y)=\frac{V(x+\ell(V,x)y)}{V(x)}.
\]
Set $Q=0$ on the complement. Write $A=\log V(0)$ and $\lambda=\log\ell(V,0)$. In the coordinates $(\phi,A,\lambda)$ the intensity satisfies the product identity
\begin{equation}\label{eq:flux-intensity}
 Q(V,0)\,d\mathcal{M}(V)=a_n\,d\mathfrak{f}(\phi)\,dA\,d\lambda.
\end{equation}
Indeed, for $u=\mathscr{T}_t\phi$, where $\phi(0)=|\nabla\phi(0)|=1$, one has $Q(u,0)=1/D_t^\phi(0)$ and $\ell(u,0)=t^{-1/2}$. Multiplying \eqref{eq:flux-disintegration} by $Q(u,0)$ gives $(a_n/2)d\mathfrak{f}\,dt/t$. The amplitude factor converts $da/a^2$ to $da/a$, and the absolute Jacobian from $(A,\lambda)$ to $(\log a,\log t)$ is $2$. Equivalently, $d\mathcal{M}=a_n e^{-A+2\lambda}\,dA\,d\lambda\,d\mathfrak{f}$ with $V(y)=e^A\phi(e^{-\lambda}y)$. The flux intensity in \eqref{eq:flux-intensity} is Lebesgue in log amplitude and log length.

\subsection{Stationary gradient trajectories}\label{sec:flux}

We construct stationary trajectories of the flux law and show that a finite backward endpoint is a typical Riesz point. Growth at infinity and vanishing at that endpoint will give opposite bounds for the average curvature.

\begin{proposition}[Gradient flux]\label{prop:flux}
There is a two-sided process $(\phi_s)_{s\in\RR}$ with all marginals $\mathfrak{f}$, stationary under real time shifts, such that, with $v_s=\nabla\phi_s(0)$ and $\kappa_s=v_s^\top H_{\phi_s}(0)v_s$,
\begin{equation}\label{eq:flux-trajectories}
 L_s=\exp\left(\int_0^s(1-\kappa_r)\,dr\right),\qquad
 X_s=\int_0^s L_rv_r\,dr,\qquad
 \phi_s(y)=e^{-s}\phi_0(X_s+L_sy).
\end{equation}
Moreover $v_s$ is locally absolutely continuous and $\dot v_s=(I-v_sv_s^\top)H_{\phi_s}(0)v_s$ a.e. The first two relations hold for all times, and the profile relation holds almost surely at each fixed time and for almost every time along almost every trajectory. In particular $\phi_0(X_j)=e^j$ at all integer times $j$. If $X_{-j}$ converges to a finite point $a$ as $j\rightarrow\infty$, then for every $\epsilon>0$,
\begin{equation}\label{eq:endpoint-growth}
 \phi_0(x)\leq C_{\phi_0,a,\epsilon}|x-a|^{a_n-\epsilon}
 \quad\text{for all }x\text{ sufficiently close to }a
\end{equation}
almost surely on that event.
\end{proposition}

\begin{proof}
\textit{Stationarity of the flux law.} We first derive a stationary continuity equation for $\mathfrak{f}$. The formal normalized dynamics is
\begin{equation}\label{eq:normalized-transport}
 \partial_s\phi=v\cdot\nabla\phi+(1-\kappa)y\cdot\nabla\phi-\phi,
 \qquad v=\nabla\phi(0),\quad\kappa=v^\top H_\phi(0)v.
\end{equation}
To express the continuity equation on profiles, choose $\psi_0(y)=(1+|y|^2)^{-m}$ with $2m>n+2$ and a countable family $\xi_j\in C_c^\infty$ dense in $C_c^1$ on an exhaustion by compact sets. Take $d_j>0$ small enough that $\psi_j=\psi_0+d_j\xi_j\geq\psi_0/2$. The coordinates $z_j(\phi)=\log\int\phi\psi_j$, including $z_0$, are finite by subquadratic growth. They separate profiles since they recover $\int\phi\xi_j$ and the subharmonic representative is determined by its almost everywhere class. Adjoin $v=\nabla\phi(0)$ to track the gradient direction. We regard the profiles as a Borel subset of the Polish space $L^1_\loc(\RR^n)$, using their unique subharmonic representatives. Subharmonicity is tested distributionally, and convolution and countable tests make the normalization, growth and heat-limit conditions Borel. Thus, Lusin--Souslin gives a Borel image and inverse for the coordinate embedding. Its velocities are
\[
 \mathcal{B}z_j=-1-\frac{\int\phi\{v\cdot\nabla\psi_j+(1-\kappa)\operatorname{div}(y\psi_j)\}}{\int\phi\psi_j},
 \qquad \mathcal{B}v=(I-vv^\top)Hv.
\]
The kernel bound $|\nabla\psi_j|+|\operatorname{div}(y\psi_j)|\leq C_j\psi_j$ gives $|\mathcal{B}z_j|\leq C'_j(1+|\kappa|)$. Since $|\mathcal{B}v|\leq\|H\|_{\mathrm{F}}$, \eqref{eq:curvature-transfer} gives integrability of all coordinate velocities. For bounded smooth cylindrical $f$ with bounded first derivatives, define $\mathcal{B}f$ by the chain rule. We claim that
\begin{equation}\label{eq:flux-stationarity}
 \int\mathcal{B}f\,d\mathfrak{f}=0.
\end{equation}

Fix $V$ for which \eqref{eq:subquadratic}, \eqref{eq:weighted-hessian} and \eqref{eq:smoothed-contact} hold. Choose $\chi,\zeta\in C_c^\infty(\RR)$ and $\rho\in C_c^\infty(\RR^n)$. Smooth the local normalization data using $F_\epsilon=\mathsf{P}_\epsilon V$, and write
\[
 \ell_\epsilon=\frac{F_\epsilon}{|\nabla F_\epsilon|},\quad
 v_\epsilon=\frac{\nabla F_\epsilon}{|\nabla F_\epsilon|},\quad
 \phi_\epsilon(x)(y)=\frac{V(x+\ell_\epsilon(x)y)}{F_\epsilon(x)}.
\]
The coordinate integrals of $\phi_\epsilon$ are differentiable by changing variables and differentiating the kernels. Put $G_\epsilon(x)=f(z(\phi_\epsilon(x)),v_\epsilon(x))\chi(\log F_\epsilon(x))\zeta(\log\ell_\epsilon(x))$, extended as zero at critical points; the cutoffs make this extension smooth enough for integration by parts. On their supports, including the differentiated cutoff products, $F_\epsilon$ and $\ell_\epsilon$ are bounded above and below by positive constants. Integration by parts gives
\[
 \int\rho\nabla F_\epsilon\cdot\nabla G_\epsilon
 =-\int\rho G_\epsilon D_\epsilon-\int G_\epsilon\nabla F_\epsilon\cdot\nabla\rho.
\]
The first term on the right tends to zero by \eqref{eq:smoothed-contact}. Define $Q_\epsilon=|\nabla F_\epsilon|^2/F_\epsilon$ and $\kappa_\epsilon=F_\epsilon v_\epsilon^\top\nabla^2F_\epsilon v_\epsilon/|\nabla F_\epsilon|^2$. In direction $\ell_\epsilon v_\epsilon$ the derivatives of $\log F_\epsilon$ and $\log\ell_\epsilon$ are $1$ and $1-\kappa_\epsilon$, respectively; differentiation of the kernels gives the stated coordinate velocities with $v_\epsilon,\kappa_\epsilon$. The direction derivative is $\ell_\epsilon(v_\epsilon\cdot\nabla)v_\epsilon=F_\epsilon(I-v_\epsilon v_\epsilon^\top)\nabla^2F_\epsilon v_\epsilon/|\nabla F_\epsilon|^2$, so its contribution is controlled by the same weighted Hessian estimate. Consequently
\[
 \nabla F_\epsilon\cdot\nabla G_\epsilon
 =Q_\epsilon\{\mathcal{B}_\epsilon f\,\chi\zeta+f\chi'\zeta+f\chi\zeta'(1-\kappa_\epsilon)\}.
\]
On the cutoff supports $Q_\epsilon$ is bounded, and $Q_\epsilon\kappa_\epsilon=v_\epsilon^\top\nabla^2F_\epsilon v_\epsilon$. All Hessian terms in the differentiated test are bounded in absolute value by $C F_\epsilon\|\nabla^2F_\epsilon\|_{\mathrm{F}}$, since $F_\epsilon$ is bounded below there. Hence \eqref{eq:weighted-hessian} gives local uniform integrability of the entire expression. At zero-value or zero-gradient points the cutoffs eventually vanish, outside a null set. Elsewhere the local normalization data converge, and the kernel integrals converge by polynomial growth and continuity of the translation and scale variables. Thus, the differentiated test converges almost everywhere and in $L^1_\loc$. Passing to the limit yields
\begin{equation}\label{eq:weak-flux}
 \int\rho Q\{\mathcal{B} f\,\chi\zeta+f\chi'\zeta+f\chi\zeta'(1-\kappa)\}
 =-\int G\nabla V\cdot\nabla\rho,
\end{equation}
where all quantities are computed from $V$ at the point $x$, in the coordinates of $V$ (which we call physical, as opposed to normalized), and
\[
 G(x)=f(z(\phi(V,x)),v(V,x))\chi(\log V(x))\zeta(\log\ell(V,x)).
\]
The right side converges using $H^1_\loc$ and boundedness of $G_\epsilon$.

Integrate \eqref{eq:weak-flux} against $\mathcal{M}$. Absolute integrability follows from translation invariance, \eqref{eq:flux-intensity}, compact log cutoffs, $\int\|H\|_{\mathrm{F}}d\mathfrak{f}<\infty$, and $|\nabla V|=Q\ell$ where the cutoffs are nonzero. The expectation of $G\nabla V$ is constant in $x$, so the right side vanishes. Choose $\int\rho=1$. The product formula \eqref{eq:flux-intensity} makes the two terms with differentiated log cutoffs vanish; choosing $\chi,\zeta$ with nonzero integrals proves \eqref{eq:flux-stationarity}.

\textit{Construction of trajectories.} We apply the superposition principle and reconstruct the trajectories. Extend the velocities by zero off the coordinate image and regard the coordinate law of $\mathfrak{f}$ as a constant family of probability measures on $\RR^{\mathbb{N}}$, including the $n$ coordinates of $v$. The velocities are Borel and each coordinate velocity is integrable by the estimates above. Equation \eqref{eq:flux-stationarity} is the continuity equation against regular cylindrical tests (bounded $C^1$ tests with bounded derivatives, by smooth approximation). These are precisely the hypotheses of the superposition principle \cite[Theorem 7.5]{AT17}, which represents this solution by a law on paths on $[0,1]$. Each time marginal is the coordinate law of $\mathfrak{f}$, and almost every path is coordinatewise absolutely continuous and solves the coordinate ODE almost everywhere. We now recover the moving potential and the affine formula in \eqref{eq:flux-trajectories} from these paths.

At each fixed time the coordinates lie in the Borel image almost surely, and by Fubini they lie there almost everywhere along almost every path. Continuity of $z_0$ gives a common bound on $\int\phi\psi_0$ at the times in the coordinate image, and thus on local masses. The compact test integrals $(e^{z_j}-e^{z_0})/d_j$ are continuous. At any other time, approach it by times in the coordinate image. The local mass bounds give a vaguely convergent subsequence of the positive measures $\phi_s(y)\,dy$; its limit is uniquely determined by the countable compact tests. This defines a weakly continuous positive measure at all times, with the given density whenever the coordinates are in the image. We use this representative in the weak transport equation. Differentiating these integrals gives \eqref{eq:normalized-transport} for the countable compact tests; density in $C_c^1$, local mass bounds and integrability of $1+|\kappa|$ extend it to all smooth compact tests. To check the affine formula, fix a smooth compactly supported test $\psi$, put $a_s=1-\kappa_s$, and use the time-dependent test $\zeta_s(y)=L_s^n\psi(X_s+L_sy)$. On each compact time interval its support stays in a compact set, and
\[
 \partial_s\zeta_s=na_s\zeta_s+(v_s+a_sy)\cdot\nabla\zeta_s.
\]
The weak transport equation applied to this test gives $\frac{d}{ds}(e^s\int\phi_s\zeta_s)=0$. The use of a time-dependent test follows by approximation by finite sums of fixed spatial tests times absolutely continuous scalar functions, in the integrated equation, using the local mass bound and integrable coefficients. Changing variables identifies $\phi_s$ with the affine transform of $\phi_0$ in \eqref{eq:flux-trajectories}. The affine formula identifies the reconstructed measure with the density $e^{-s}\phi_0(X_s+L_sy)$ at every time. Whenever the coordinates are in the Borel image this equality also holds for the subharmonic representatives, since two subharmonic functions equal almost everywhere are equal everywhere. In particular it holds simultaneously at every time in any prescribed countable set, and at almost every time along almost every path.

Disintegrate the unit-interval path law over its initial point and concatenate segments using the conditional kernel. The initial and terminal laws coincide, so the usual extension of stationary finite-dimensional distributions gives a two-sided stationary chain of unit segments. Every real time has law $\mathfrak{f}$ and the process is stationary under integer shifts. The paths satisfy \eqref{eq:normalized-transport} locally, hence \eqref{eq:flux-trajectories} on both sides of zero. Randomizing the origin uniformly in a unit interval makes the process stationary under every real shift, with the same affine relations. The added coordinates give the asserted absolutely continuous direction. Disintegration gives a Borel conditional trajectory kernel given the initial normalized state.

\textit{Distribution of backward endpoints.} It remains to show that finite backward endpoints are typical for the Riesz measure. The vanishing estimate holds at $\mu_V$-almost every point. To apply it at a finite backward endpoint, we show by flux conservation that the law of these endpoints is absolutely continuous with respect to $\mu_V$.

Combine the trajectory law with the product measure \eqref{eq:flux-intensity}: start with $V(y)=e^A\phi_0(e^{-\lambda}y)$ and physical displacement $Y_s=e^\lambda X_s$. The translated potential $V(Y_s+\cdot)$ has normalized shape $\phi_s$, log amplitude $A+s$ and log gradient length $\lambda+\log L_s$. The two Lebesgue variables in \eqref{eq:flux-intensity} absorb these additive shifts; since $\phi_s$ has law $\mathfrak{f}$, the distribution of the translated potential under $Q(V,0)d\mathcal{M}(V)$ is invariant at each fixed time.

Let $K_s(V,x,dy)$ be the physical endpoint kernel obtained by sampling the trajectory conditional on $\phi(V,x)$ and transforming its displacement back to the original coordinates at $x$. The kernel is translation covariant and, on the initial flux, $V(y)=e^sV(x)$ at every fixed time. Stationarity of the translated potentials and translation invariance imply that for $\mathcal{M}$-almost every $V$,
\begin{equation}\label{eq:flux-conservation}
 \int Q(V,x)K_s(V,x,dy)\,dx=Q(V,y)\,dy.
\end{equation}
To verify this, integrate both sides against $d\mathcal{M}(V)$ and an arbitrary nonnegative Borel test $\Psi(V,y)$. On the left translate the initial location $x$ to zero, writing $W=V(x+\cdot)$ and $z=y-x$. The test becomes $\Psi(W(\cdot-x),x+z)$. Changing the integration variable $x$ to $y=x+z$ makes it $\Psi(W(\cdot+z-y),y)$. The invariance of the displaced potential $W(z+\cdot)$ now gives the right side. For clarity, both sides of \eqref{eq:flux-conservation}, regarded as kernels in $V$, are sigma-finite after integration against $\mathcal{M}$. On the right this follows from compact spatial sets and bounded log-value and log-length bands, using \eqref{eq:flux-intensity} and translation invariance. The same restrictions on $(V,y)$ give the same finite integrals on the left, by the identity just proved for arbitrary nonnegative tests. Uniqueness of disintegration (or testing on a countable determining class after these restrictions) therefore gives equality for almost every $V$. Exhausting the positive-gradient set removes the restrictions; the complement has zero integrated measure on both sides. We use the identity simultaneously at negative integer times only.

Fix such a $V$, a compact starting set and a log-potential band $a_0<\log V(x)<a_1$. The starting flux restricted to this set is finite by local $H^1$ regularity. By \eqref{eq:flux-conservation} and the exact shift of log potential, its endpoint law at time $-j$ is dominated by
\[
 Q(V,y)\mathbf{1}_{\{e^{a_0-j}<V(y)<e^{a_1-j}\}}\,dy.
\]
These measures converge vaguely to $(a_1-a_0)\mu_V$. Indeed, for $r\geq0$ put
\[
 \chi_j(r)=\int_r^\infty \frac{\mathbf{1}_{\{e^{a_0-j}<q<e^{a_1-j}\}}}{q}\,dq.
\]
Test $\Delta V=\mu_V$ against $\rho\chi_j(V)$, using Lemma \ref{lem:pairing}(a), the Lipschitz Sobolev chain rule, and the vanishing relation. For $\rho\in C_c^\infty$ this gives
\[
 \int\rho Q(V,y)\mathbf{1}_{\{e^{a_0-j}<V<e^{a_1-j}\}}\,dy
 =(a_1-a_0)\int\rho\,d\mu_V+\int\chi_j(V)\nabla V\cdot\nabla\rho.
\]
The final term tends to zero because $0\leq\chi_j\leq a_1-a_0$, $\chi_j(r)\rightarrow0$ for $r>0$ and $\nabla V=0$ almost everywhere on $\{V=0\}$. This proves the vague convergence (nonnegative smooth tests also bound the local masses).

By Fatou's lemma against nonnegative compactly supported continuous tests, the law of finite backward limits of the restricted starting flux is dominated by $(a_1-a_0)\mu_V$. Exhausting by compact sets and rational bands gives absolute continuity of the finite-endpoint law with respect to $\mu_V$ for almost every $V$. Translation covariance and invariance of $\mathcal{M}$ transfer this statement to the initial intensity $Q(V,0)d\mathcal{M}(V)$: integrate the bad-endpoint event over a unit cube of initial locations and translate each to zero. The product formula \eqref{eq:flux-intensity} then gives endpoint typicality for $\mathfrak{f}$-almost every normalized trajectory, since the property is invariant under the amplitude and scale transformations.

Finally, Proposition \ref{prop:local-dimension} and Theorem \ref{thm:variational}, applied after recentering at a typical Riesz point, give $F_{r^2}^V(a)=r^{a_n+o(1)}$ as $r\downarrow0$ at $\mu_V$-almost every $a$ (fixed positive normalizing factors do not affect the exponent). The local subharmonic mean-value bound controls $\sup_{B(a,r)} V$ by $C_n F_{4r^2}^V(a)$, giving \eqref{eq:endpoint-growth}.
\end{proof}

\subsection{The average curvature identity}

\begin{theorem}[Average curvature along gradient trajectories]\label{thm:curvature}
For a distribution attaining $a_n$ in Theorem \ref{thm:variational}, $a_n\int\kappa\,d\mathfrak{f}=a_n-1=w_n$.
\end{theorem}

\begin{proof}
By stationarity and integrability, the forward and backward averages of $1-\kappa_s$ have a common almost sure limit $\gamma$, with $\E\gamma=1-\E_{\mathfrak{f}}\kappa$. (Apply Birkhoff to unit intervals; integrability and Borel--Cantelli control the fractional intervals.) Thus, $L_s=e^{\gamma s+o(|s|)}$. The trajectory reaches potential $e^j$ at distance at most $\int_0^j L_s\,ds$ from the origin. The global growth exponent $a_n$ implies $1\leq a_n\max(\gamma,0)$, so $\gamma\geq1/a_n>0$.

In the other direction the trajectory has finite backward length and converges to $a$, with $|X_{-j}-a|\leq e^{-\gamma j+o(j)}$. The endpoint estimate \eqref{eq:endpoint-growth} and $\phi_0(X_{-j})=e^{-j}$ imply $1\geq a_n\gamma$. Hence $\gamma=1/a_n$ pathwise, and taking expectations gives
\begin{equation}\label{eq:curvature-ergodic}
 \lim_{T\rightarrow\pm\infty}\frac1T\int_0^T\kappa_s\,ds=1-\frac1{a_n},
 \qquad a_n\E_{\mathfrak{f}}\kappa=a_n-1.\qedhere
\end{equation}
\end{proof}

Along a normalized trajectory $|\nabla\phi_0(X_s)|=e^s/L_s$ whenever the normalization holds. Its log gradient magnitude therefore has an absolutely continuous representative with derivative $\kappa_s$, whose long-time mean is $w_n/(1+w_n)$ by \eqref{eq:curvature-ergodic}.

\section{Contact transport}\label{sec:contact}

Write $m=\E_{\mathfrak{f}}\kappa$. By Theorem \ref{thm:curvature},
\begin{equation}\label{eq:m-to-b}
 a_n=\frac1{1-m},\qquad w_n=a_n-1=\frac{m}{1-m},\qquad b_n=2-a_n=\frac{1-2m}{1-m}.
\end{equation}
We bound $m$ by counting the contacts between a potential and a family of radial upper supports in two ways, as outlined in \S\ref{sec:contact-story}. In this section we call the touching point of a contact its \emph{source}, the center of the support its \emph{target}, and the parameter $\lambda$ its \emph{cost}. All derivative calculations take place at sources, where the potential is positive with nonzero gradient. The product identity \eqref{eq:flux-intensity} counts contacts at sources via the area formula, while \eqref{eq:value-length} gives the mass at targets.

\subsection{A family of upper supports}

To tailor the supports to the scalar estimates, we prescribe the normalized second derivative $C(r)$ in the radial direction at a source with normalized displacement $r$, rather than the radial profile itself. We call $C$ the \emph{cap}, because a contact forces $\kappa\leq C(r)$. Let $C:[0,\infty)\rightarrow[1,\infty)$ be bounded, piecewise smooth with finitely many pieces, and equal to $1$ on $(2,\infty)$. Write
\[
 d(r)=1+r(C(r)-1),\qquad
 \frac{q'(r)}{q(r)}=\frac1{rd(r)},\qquad \lim_{r\downarrow0}\frac{q(r)}r=1.
\]
This defines an increasing bijection of $[0,\infty)$ onto itself. Define $h$ by $h(0)=1$ and $(\log h(q(r)))'=1/d(r)$. Then $h$ is increasing, $C^1$, piecewise $C^2$, with $h'(0)=1$. If $a=h'/h$, direct differentiation gives
\begin{equation}\label{eq:support-param}
 \begin{gathered}
 q(r)a(q(r))=r,\qquad \frac{hh''}{(h')^2}(q(r))=C(r),\\
 F(r)=\frac1{a(q(r))^2 h(q(r))},\qquad \frac{F'}F=\frac{1-2C}{d},\qquad F(0)=1.
 \end{gathered}
\end{equation}
Here $q(r)=\lambda|x-y|$ is the argument of $h$ at a source with normalized displacement $r$, and the second identity says that the support has normalized radial second derivative $C(r)$ there. For $r>2$ the function $q$ is linear in $r$ and $h$ has an exponential tail. In particular $a$ is bounded above and below by positive constants. Consider
\[
 E_\lambda(V,y)=\sup_x\frac{V(x)}{h(\lambda|x-y|)},\qquad \lambda>0.
\]
The envelope is positive, finite and attained by upper semicontinuity and polynomial growth. Its logarithm is locally Lipschitz in $(y,\lambda)$: on compact parameter and target sets all maximizing displacements are bounded, and the denominator is locally Lipschitz. We call a maximizing pair $(x,y)$ a strict contact if $E_\lambda(V,y)>V(y)$ and a direct contact otherwise. The target of a strict contact may have $V(y)=0$. Figure \ref{fig:contact}(b) illustrates both possibilities for the simplest exponential support.

\subsection{The ray measure and the contact identity}

For $\mathfrak{f}$-almost every normalized potential $\phi$, write $\zeta=(I-vv^\top)Hv$ for the rate of turning of the gradient direction (Proposition \ref{prop:flux}) and $B=H|_{v^\perp}$ for the compression of $H$ to $v^\perp$. Thus, $\tr B=-\kappa$. Set
\[
 K=\det\begin{pmatrix} C-\kappa&-\sqrt r\,\zeta^\top\\-\sqrt r\,\zeta&I-rB\end{pmatrix}
   =(C-\kappa)\det(I-rB)-r \zeta^\top\operatorname{adj}(I-rB)\zeta.
\]
In normalized coordinates let $\mathcal{C}(\phi)$ consist of $r>0$ such that
\[
 \phi(z)\leq \frac{h((q(r)/r)|z+rv|)}{h(q(r))}\quad\text{for all }z\in\RR^n,\qquad
 R:=h(q(r))\phi(-rv)<1.
\]
On this set $R$ is the target value divided by its envelope value. A pair $(\phi,r)$ determines the ray from the source $0$ to the target $-rv$. Define the ray measure (its nonnegativity is proved below)
\begin{equation}\label{eq:ray-measure}
 d\mathcal{R}_C=\mathbf{1}_{\mathcal{C}(\phi)}(r)K\frac{F(r)}{d(r)}\,dr\,d\mathfrak{f}(\phi).
\end{equation}
Weighting a ray by $R$ replaces the envelope value at its center by the potential there.
\begin{theorem}[Contact transport]\label{thm:signed-contact}
For every cap $C$ above, the ray measure is finite. At almost every cost $\lambda$ it is the image of the measure $\lambda^2 E_\lambda(u,0)\mathbf{1}_{\{E_\lambda>u(0)\}}d\mathfrak{m}(u)/a_n$ under the map that sends a sample-centered profile $u$ to the ray of its contact with target $0$ and cost $\lambda$. Thus, it counts all strict contacts, including those whose target has zero value or zero gradient. At every cost the same holds for the joint law of the displacement $r$, the ratio $R$ and, at targets of positive gradient, $L=\lambda\ell(y)$ and the normalized potential $\phi_y$ at the target.

In particular, the finite measure $\mathcal{R}_C$ satisfies
\begin{equation}\label{eq:signed-moment}
 \frac12\leq \mathcal{Z}_C:=\int R\,d\mathcal{R}_C=\int(1-r/2)\,d\mathcal{R}_C.
\end{equation}
For $N=n-1$, the scalar consequence is
\begin{equation}\label{eq:signed-contact}
 \frac12\leq \E_{\mathfrak{f}} J_{C,N}(\kappa),\quad
 J_{C,N}(k)=\int_0^2 (1-r/2)\frac{F(r)}{d(r)}(C(r)-k)_+(1+rk/N)_+^N\,dr.
\end{equation}
In particular the inequality holds with $J_C=J_{C,\infty}$, where the last factor is $e^{kr}$.
\end{theorem}

\begin{proof}
At a differentiability point of $\log E_\lambda(V,y)$, any nonzero-displacement maximizer $x$ satisfies, with $q=\lambda|x-y|$,
\[
 \nabla_y\log E_\lambda=\lambda a(q)\frac{x-y}{|x-y|},\qquad
 \lambda\partial_\lambda\log E_\lambda=-qa(q).
\]
These determine the displacement and direction uniquely, since $q\mapsto qa(q)$ is strictly increasing. A zero-displacement maximizer cannot coexist with a nonzero-displacement maximizer at such a point. At a strict contact the upper support is
\[
 V(z)\leq V(x)\frac{h(\lambda|z-y|)}{h(\lambda|x-y|)}.
\]
Thus, at regular sources $v=(x-y)/|x-y|$ and $\ell=V(x)/|\nabla V(x)|=1/(\lambda a(q))$. The normalized displacement is $r=|x-y|/\ell=qa(q)$. The augmented contact map is
\begin{equation}\label{eq:augmented-ray}
 (x,r)\longmapsto\left(x-r\ell(x)v(x),\,\frac1{\ell(x)a(q(r))}\right).
\end{equation}
In the splitting $v\oplus v^\perp\oplus\RR_r$, the derivative matrix is
\[
 \begin{pmatrix}
  1-r(1-\kappa)&r\zeta^\top&-\ell\\
  -r\zeta&I-rB&0\\
  (\lambda/\ell)(\kappa-1)&(\lambda/\ell)\zeta^\top&-\lambda(C-1)/d
 \end{pmatrix}.
\]
Subtract $r\ell/\lambda$ times the last row from the first. The new first row is $(1,0,-\ell/d)$. Eliminating the first column and expanding gives the absolute Jacobian $\lambda K/d$, where $K$ is the determinant defined above. The transverse factor $I-rB$ is the one depicted in Figure \ref{fig:contact}(a); the mixed terms account for turning of the gradient direction.
On the contact set the symmetric matrix defining $K$ is positive semidefinite. It is the Hessian of the upper support minus the Hessian of $\phi$, conjugated by $\operatorname{diag}(1,\sqrt r I)$. If $C>\kappa$, the Schur complement and $\log(1-t)\leq -t$ give
\begin{equation}\label{eq:ray-domination}
 0\leq K\leq (C-\kappa)\exp\left(r\kappa-\frac{r|\zeta|^2}{C-\kappa}\right)\leq(C-\kappa)e^{r\kappa}.
\end{equation}
When $C=\kappa$, positivity forces $\zeta=0$ and $K=0$; $C<\kappa$ is impossible.

Appendix \ref{sec:contact-regularity} proves the weak area formula, including the fact that exceptional sources contribute zero target-cost measure.

To identify the measure in target coordinates, apply the augmented area formula with target in a unit cube, compact nonnegative cost test $\chi_0(\lambda)$, and weight $E_\lambda\chi(\log E_\lambda)$ for compact nonnegative $\chi$. Integrate over the translation-invariant intensity $\mathcal{M}$ of \S\ref{sec:stationary}. Translation invariance removes the cube. In the source coordinates $A=\log V(0)$, $l=\log\ell$, \eqref{eq:flux-intensity} reads $d\mathcal{M}=a_n e^{-A+2l}dA\,dl\,d\mathfrak{f}$. At fixed $r$ one has
\[
 \lambda=e^{-l}/a(q(r)),\quad |dl|=d\lambda/\lambda,\quad E_\lambda=e^A/h(q(r)).
\]
Multiplying the intensity, the weight, and the augmented Jacobian $\lambda K/d$ leaves $a_n\lambda^{-2}KF/d$. The integral in $A$ removes the shifted cutoff $\chi$, leaving $\int\chi$. The same factor appears on the target side by writing $V=au$ and integrating in amplitude against $da/a^2$. Cancel it. This proves the transport for nonnegative functions of the contact variables at almost every cost. The heat-scale covariance \eqref{eq:tilt} (for the action $\mathscr{T}_tu=u(\sqrt t\,\cdot)/(tD_t^u(0))$) extends the formula for scale-covariant contact variables to each cost: under $\mathscr{T}_t$, the envelope transforms to $E_{\lambda/\sqrt t}(u,0)/(tD_t^u(0))$ and the target coordinates scale accordingly. In particular the formula holds for the ratio $R$, displacement $r$ (defined through the cost derivative at differentiability costs), and positive-gradient target lengths $\lambda\ell_y$.

We now compute the signed moment of the displacement. Write $\mathcal{A}_C=\int d\mathcal{R}_C$ and use $\mathcal{Z}_C$ from \eqref{eq:signed-moment}. These are finite. On $[0,2]$ this follows from \eqref{eq:ray-domination}, bounded $C$, $F\leq1$, $d\geq1$, and integrability in $r$ of $(\sup C+|\kappa|)e^{-r|\kappa|}$ when $\kappa<0$. On $r>2$, $C=1$ and $F(r)=F(2)e^{-(r-2)}$, so the conditional tail mass is at most $F(2)e^{2\kappa}\leq e^2$ if $\kappa<1$ and zero otherwise.

To count the same rays at their targets, multiply the source measure by $R$. The resulting weight on the target side is the value of the potential, so on positive-gradient targets we can use \eqref{eq:value-length}. Direct contact would imply $u(y)\leq u(0)h(\lambda|y|)$ and hence $|\nabla u(0)|\leq\lambda u(0)$, by approximate first-order differentiability and $h'(0)=1$. Thus, targets with $0<\lambda\ell<1$ are strict contacts. Write $L=\lambda\ell_y$ and $\phi_y$ for the normalized potential at the target. The \emph{restricted target identity} is therefore
\begin{equation}\label{eq:restricted-target}
 (L,\phi_y)_\sharp\bigl(\mathbf{1}_{\{0<L<1\}} R\,d\mathcal{R}_C\bigr)
 =\mathbf{1}_{(0,1)}(L)\,L\,dL\,d\mathfrak{f}(\phi_y).
\end{equation}
The positive-gradient targets with $0<L<1$ therefore receive exactly $\int_0^1L\,dL=1/2$. Counting all targets gives $\mathcal{Z}_C\geq1/2$.

Put $J(\lambda)=\E_{\mathfrak{m}}(E_\lambda-u(0))$. Applying the ray formula to $1-R$ gives $J(\lambda)=a_n\lambda^{-2}(\mathcal{A}_C-\mathcal{Z}_C)$. The envelope is decreasing and locally absolutely continuous in cost. Its derivative is $-rE_\lambda/\lambda$ on strict contacts and zero at almost every direct-contact cost. Integrating its negative derivative on any compact cost interval and applying Tonelli and the ray formula gives $-J'(\lambda)=a_n\lambda^{-3}\int r\,d\mathcal{R}_C$ almost everywhere. Differentiating the first formula for $J$ now yields $\int r\,d\mathcal{R}_C=2(\mathcal{A}_C-\mathcal{Z}_C)$, which proves \eqref{eq:signed-moment}.
Discard the negative part on $r>2$. On contact the transverse matrix $I-rB$ is positive semidefinite and has trace $n-1+r\kappa$. Arithmetic--geometric mean and the nonnegative Schur term therefore give $K\leq (C-\kappa)_+(1+r\kappa/(n-1))_+^{n-1}$. This proves \eqref{eq:signed-contact}; the exponential relaxation follows from $(1+x/N)_+^N\leq e^x$.
\end{proof}

\section{The scalar obstruction}\label{sec:singular}

This section proves $w_\infty\leq e^{-2}$ and shows that the scalar inequalities of Theorem \ref{thm:signed-contact} cannot give more by themselves. Write $m=\E_{\mathfrak{f}}\kappa=w_n/(1+w_n)$. We allow a transverse dimension parameter $N\in[2,\infty]$, not necessarily an integer, and write
\[
 \begin{gathered}
 \beta_N=1-1/N,\qquad P_N(r,k)=(1+rk/N)_+^N,\\
 P_N^-(r,k)=(1+rk/N)_+^{N-1},\qquad Q_N(r,k)=(1+rk/N)_+^{N+1}.
 \end{gathered}
\]
At infinity $\beta_\infty=1$ and all three powers mean $e^{rk}$. We say that a probability law $\pi$ on $\RR$ satisfies the \emph{dimension-$N$ scalar tests} if $\int J_{C,N}\,d\pi\geq1/2$ for every cap $C$. By Theorem \ref{thm:signed-contact}, the law of $\kappa$ under the dimension-$n$ flux law satisfies them at $N=n-1$. Direct differentiation gives the product identity
\begin{equation}\label{eq:product-identity}
 \begin{split}
 (2-r)\frac{(C-k)F}{d}P_N
 &=\frac{d}{dr}\big[((1-k)r-1)FP_N\big]\\
 &\quad-k(1-\beta_N k)rFP_N^- .
 \end{split}
\end{equation}
The last term vanishes at $k=0$ and $k=1/\beta_N$, giving the two distinguished curvatures in each dimension. For $N=\infty$ and every cap $C\geq1$ they give
\begin{equation}\label{eq:two-atoms}
 2J_C(0)-1=F(2),\qquad 2J_C(1)-1=-e^2F(2).
\end{equation}
The law assigning mass $1/(1+e^2)$ to $1$ and the remaining mass to $0$ makes every test in \eqref{eq:two-atoms} an equality. To bound the mean of every competing law, we seek a test bounded above by a line of slope $-1$. For this we use caps with a singularity $1/r$ at zero, truncated near zero. After subtraction of $1/2$ and division by a normalizing constant, their tests converge to a limiting kernel as the truncation is removed.

\begin{lemma}[Singular renormalization]\label{lem:renorm}
Let $f$ be a positive continuously differentiable, piecewise smooth function on $[0,2]$, smooth near zero, with $f+rf'>0$ on $[0,2)$ and $f'(2)=-f(2)/2$. Assume that
\begin{equation}\label{eq:singular-cap}
 C(r)=\frac1r-\frac{(2-r)f'(r)}{f(r)+rf'(r)}\geq1
\end{equation}
on $(0,2)$ and that $C(r)-1/r$ extends continuously and piecewise smoothly to $[0,2]$, smoothly near zero. We call such an $f$ an \emph{admissible weight} and $C$ its cap. Define
\begin{align*}
 T_{f,N}(k)&=\frac{1-2k}{2}f(2)P_N(2,k)-k(1-\beta_N k)\int_0^2 f(r)P_N^-(r,k)\,dr,\\
 \Psi_{f,N}(k)&=T_{f,N}(k)+\int_0^2\frac{f+rf'}{r}(k-C)_+P_N(r,k)\,dr.
\end{align*}
We refer to the positive part $(k-C)_+$ as clipping and to the positive part in $P_N$ as the transverse cutoff. \textup{(i)} The kernels $\Psi_{f,N}$ have at most linear absolute growth. Every probability law $\pi$ of finite first moment satisfying the dimension-$N$ scalar tests satisfies
\begin{equation}\label{eq:renorm}
 \int\Psi_{f,N}(k)\,d\pi(k)\geq0.
\end{equation}
\textup{(ii)} The kernel $\Psi_{f,N}(k)$ is nondecreasing in $N$ at each $k$, and strictly increasing for $k\neq0$. \textup{(iii)} Define the second-order operator
\[
 \mathcal{L}_N f=\frac{(N-1+r)f''+(N+2)f'}{N+1},\qquad \mathcal{L}_\infty f=f''+f'.
\]
Then
\begin{equation}\label{eq:dimension-operator}
 T_{f,N}(k)=f(0)(1-\beta_N k)+\frac{N-1}{N+1}f'(0)+\int_0^2(\mathcal{L}_N f)(r)Q_N(r,k)\,dr.
\end{equation}
The quotient $(N-1)/(N+1)$ is interpreted as $1$ at infinity. \textup{(iv)} The kernel $\Psi_{f,N}$ is locally absolutely continuous, with, for almost every $k$,
\begin{equation}\label{eq:dimension-derivative}
 \Psi_{f,N}'(k)=-2f(0)+\int_{C>k}(f+rf')\big[C-1/r-(1+1/N)k\big]P_N^-(r,k)\,dr.
\end{equation}
We abbreviate $T_f=T_{f,\infty}$ and $\Psi_f=\Psi_{f,\infty}$.
\end{lemma}

\begin{proof}[Proof of Lemma \ref{lem:renorm}]
\textit{(i)} Use $C_\epsilon(r)=C(\max(r,\epsilon))$ on $[0,2]$, extended by $1$ thereafter. Equation \eqref{eq:singular-cap} makes $f/r$ a solution of $F'/F=(1-2C)/d$. Consequently, if $F_\epsilon$ is the function $F$ of \eqref{eq:support-param} for the cap $C_\epsilon$, then
\[
 F_\epsilon(r)=A_\epsilon\frac{f(r)}r\quad\text{for all }\epsilon\leq r\leq2,\qquad A_\epsilon=\frac{\epsilon F_\epsilon(\epsilon)}{f(\epsilon)}>0.
\]
On the initial constant-cap interval, $F_\epsilon(r)=[1+(C(\epsilon)-1)r]^{-2-1/(C(\epsilon)-1)}$. Since $\epsilon C(\epsilon)\rightarrow1$, $F_\epsilon(\epsilon)$ stays bounded below. Hence $A_\epsilon\rightarrow0$ and $rF_\epsilon/A_\epsilon$ is uniformly bounded. Integrate \eqref{eq:product-identity} first without clipping. The boundary at zero is $-1$, and $\partial_r P_N=kP_N^-$ also at the transverse cutoff, in the almost-everywhere sense. Thus, after subtracting $1$ and dividing by $A_\epsilon$, the untruncated expression tends to $T_{f,N}$. Restoring the positive part adds exactly the integral in $\Psi_{f,N}$, since for fixed $k$ its support is bounded away from zero and $(2-r)f/(rd)=(f+rf')/r$. In particular
\[
 \Psi_{\epsilon,N}(k):=\frac{2J_{C_\epsilon,N}(k)-1}{A_\epsilon}\longrightarrow\Psi_{f,N}(k).
\]

Only first-moment curvature integrability is assumed. Since $P_N\leq e^{rk}$, we need bound the positive parts only for $N=\infty$. For $k<0$ there is no clipping, and the positive integral in \eqref{eq:product-identity} after normalization is bounded by a constant times $|k|(1+|k|)\int_0^2e^{kr}dr=O(1+|k|)$; the boundary term has the same bound. Bounded $k\geq0$ cause no difficulty since clipping occurs away from zero. For large $k>0$, use $C(r)=1/r+O(1)$ with bounded derivative of the correction: $C$ is strictly decreasing on a fixed initial interval and bounded on its complement. Choose $\epsilon$ so small that $C(\epsilon)$ exceeds the cap on that complement. If $k>C(\epsilon)$ then $\Psi_{\epsilon,\infty}=-1/A_\epsilon$. Otherwise the positive integrand is supported on an initial interval $[0,R]$ with $C(R)=k$, $R\geq\epsilon$, and $kR$ bounded. Integrate \eqref{eq:product-identity} only up to $R$: the boundary term is nonpositive for $k\geq1$, and the positive integral is $O(k^2R)=O(k)$. This proves the uniform linear majorant, so reverse Fatou proves \eqref{eq:renorm}. The same endpoint formula after passage to the limit bounds the absolute value at the positive infinity for fixed $N$ (there $1/R=O(k)$). At the negative infinity either the exponential decay or the transverse cutoff at $R=N/|k|$ gives the absolute linear bound. Thus, every limiting kernel is integrable under a first moment.

\textit{(ii)} Monotonicity follows by comparison of the regularizations. More explicitly, for $2\leq N<N'\leq\infty$,
\begin{equation}\label{eq:dimension-difference}
 \Psi_{f,N'}(k)-\Psi_{f,N}(k)=\int_0^2\frac{f+rf'}r(C-k)_+\big[P_{N'}(r,k)-P_N(r,k)\big]dr.
\end{equation}
For fixed $k$ the difference of the powers is $O(r^2)$ at zero, so the integral converges; the initial regularization interval contributes $O(\epsilon)$ after division by $A_\epsilon$. The elementary function $(1+x/N)_+^N$ increases with $N$ and converges to $e^x$. It is strictly increasing wherever its base is positive and $x\neq0$. Hence the difference above is strictly positive for $k\neq0$, by considering small $r$.

\textit{(iii)} For \eqref{eq:dimension-operator}, use $\partial_rP_N=kP_N^-$, $Q_N''=(N+1)k^2P_N^-/N$, and $P_N=Q_N-rQ_N'/(N+1)$. Integrate the first derivative once and the second derivative twice. The terms at $2$ cancel because $f'(2)=-f(2)/2$; the remaining terms at zero are precisely the two terms outside the integral. The powers have the needed weak derivatives for $N\geq2$, and $Q_N=Q_N'=0$ at the transverse cutoff, so the proof includes negative curvatures beyond the cutoff. The exponential case follows by the same calculation or by the limit for fixed $k$.

\textit{(iv)} For the derivative, the singular product identity gives equivalently
\[
 \Psi_{f,N}(k)=(1-2k)f(0)-f'(0)+\lim_{\delta\downarrow0}\left[\int_\delta^2\frac{f+rf'}r(C-k)_+P_N\,dr-\frac{f(0)}\delta\right].
\]
The initial primitive $((1-k)r-1)(f/r)P_N$ has expansion $-f(0)/r+(1-2k)f(0)-f'(0)+O(r)$, independent of $N$. Differentiating the integrand on the active set gives \eqref{eq:dimension-derivative}, since $\partial_kP_N=rP_N^-$. On compact $k$ intervals this derivative is bounded near zero by cancellation of the apparent $1/r$ terms, and away from zero ordinary differentiation of the positive part applies almost everywhere. Dominated integration gives local absolute continuity, including cap plateaux.
\end{proof}

\subsection{A first dimension-independent bound}\label{sec:uniform}

One explicit weight already gives a dimension-independent drop.

\begin{proposition}\label{prop:six-sevenths}
For all $n\geq3$, $w_n\leq1/7$.
\end{proposition}
\begin{proof}
Use Lemma \ref{lem:renorm} with $N=\infty$ and $f(r)=4/(2+r)^2$. Then $f(0)=1$, $f'(0)=-1$, $C(r)=2+1/r$, and $f+rf'>0$ for $0\leq r<2$, with $f'(2)=-f(2)/2$. In particular, the weight is admissible. For $k\leq5/2$ there is no clipping, and \eqref{eq:dimension-operator} gives
\[
 \Psi_f(k)=-k+I(k),\qquad I(k)=\int_0^2 \frac{8(1-r)}{(2+r)^4}e^{kr}\,dr.
\]
Put $w(r)=8(1-r)/(2+r)^4$. Direct integration gives $\int_0^2w=1/8$ and $\int_0^2rw=0$. Consequently,
\[
 I'(k)=\int_0^2rw(r)(e^{kr}-e^k)\,dr.
\]
The factor $w$ changes sign at $1$, so $I'(k)\geq0$ for $k<0$ and $I'(k)\leq0$ for $k>0$. Thus, $I(k)\leq I(0)=1/8$. For $k>5/2$, the derivative formula \eqref{eq:dimension-derivative}, together with $C(r)-1/r=2<k$, gives $\Psi_f'(k)\leq-2$. The bound $\Psi_f(k)\leq1/8-k$ therefore extends to all $k$. Averaging and applying \eqref{eq:renorm} gives $m\leq1/8$. Equation \eqref{eq:m-to-b} gives $w_n\leq1/7$.
\end{proof}

In particular, $b_\infty\geq6/7$.

\subsection{The sharp dimension-free bound}\label{sec:quantitative}

Put $p=(1+e^2)^{-1}$. The affine function $p-k$ interpolates the two values in \eqref{eq:two-atoms}, after singular renormalization. By \eqref{eq:dimension-operator} we can eliminate the integral term by solving $f_*''+f_*'=0$. Matching the affine function $p-k$ fixes $f_*(0)=1$ and $f_*'(0)=p-1$, giving $f_*(r)=p(1+e^{2-r})$. This weight gives $T_{f_*}(k)=p-k$ for every $k$. Its associated cap is unbounded at the right endpoint. We construct an admissible cap whose weight has the same moments against $1$ and $e^r$ as $f_*$.

\begin{lemma}[A matching support]\label{lem:matching-support}
There is an admissible singular weight $f$, with $f(2)=2p$, and a number $2<M<5$ such that its cap $C$ satisfies
\begin{equation}\label{eq:matching-cap}
 M\leq C(r),\qquad 0<C(r)-1/r\leq M\quad\text{for all }0<r\leq2,
\end{equation}
and
\begin{equation}\label{eq:matching-moments}
 \int_0^2(f-f_*)\,dr=\int_0^2(f-f_*)e^r\,dr=0.
\end{equation}
Moreover $f-f_*$ has two interior sign changes, with signs $-,+,-$, and $1/2<f(0)<1$.
\end{lemma}
\begin{proof}
Write $t=2-r$. We call $C-1/r$ the offset of a cap $C$. For the cap $C_*$ of $f_*$ it is
\[
 A_*(r)=C_*(r)-1/r=\frac{t}{t-1+e^{-t}}=\left[\int_0^1(1-e^{-tu})\,du\right]^{-1}.
\]
Thus, $A_*$ is strictly increasing and convex in $r$ (the reciprocal of a positive concave function is convex), and $C_*=A_*+1/r$ is strictly convex. To approximate the ideal cap, put
\[
 A_{\theta,M}(r)=\max\{M-1/r,\ \theta\min(M,A_*(r))\},\quad 0\leq\theta\leq1,
 \qquad C_{\theta,M}=1/r+A_{\theta,M}.
\]
The bounds $C\geq M$ and $A\leq M$ will control clipping. Define $f=f_{\theta,M}$ by $f(2)=2p$ and
\begin{equation}\label{eq:matching-ode}
 -\frac{f'}f=\frac{A_{\theta,M}}{2+(A_{\theta,M}-1)r}.
\end{equation}
The offset is continuous and piecewise smooth, smooth at both endpoints, and $f+rf'=(2-r)f/[2+(A-1)r]$. Thus, $f$ is admissible. Integration from $r=2$ in \eqref{eq:matching-ode} shows that $f$ is nondecreasing in each parameter. For fixed $\theta$, its mass increases continuously and strictly with $M\geq2$, since the offset increases strictly near $2$. At $M=2$, comparison with $A=2$ gives $\int f\leq8p<1$. As $M\rightarrow\infty$, $f(r)\uparrow4p/r$ for $r>0$, so the mass tends to infinity. Hence there is a unique continuous choice $M=M(\theta)>2$ with $\int f=1$.

The calculation following the proof gives
\begin{equation}\label{eq:matching-endpoint}
 \int_0^2 f_{0,9/2}<1<\int_0^2 f_{0,5},
 \qquad \int_0^2 (f_{0,9/2}-f_*)e^r\,dr>0.
\end{equation}
By monotonicity, $9/2<M(0)<5$ and $M(\theta)\leq M(0)$. It follows that $\int(f_{0,M(0)}-f_*)e^r>0$.

For $\theta=1$ the cap exceeds $C_*$ on the single interval $M>C_*$, agrees with $C_*$ elsewhere until $A_*>M$, and is strictly below $C_*$ on that terminal interval. By \eqref{eq:matching-ode}, $f/f_*$ first decreases (allowing constant pieces) and then increases to one at $2$. Since $f<f_*$ immediately to the left of $2$ and the masses agree, $f-f_*$ changes sign exactly once, from positive to negative. Weighting by the strictly increasing function $e^r$ gives $\int(f-f_*)e^r<0$. By continuity along $M(\theta)$, some $0<\theta<1$ gives both equalities in \eqref{eq:matching-moments}.

For this $\theta$ the cap exceeds $C_*$ precisely on the interval $M>C_*$ and lies strictly below it on either side. Thus, $f/f_*$ increases, decreases, and increases to one at $2$. It crosses one at most twice. The two matching moments force two sign changes, since a nonzero function with at most one sign change cannot be orthogonal to both $1$ and $e^r$. This gives the signs $-,+,-$ and $f(0)<1$. Strict decrease of $f$ and $\int f=1$ give $f(0)>1/2$.
\end{proof}

We now carry out the calculation for \eqref{eq:matching-endpoint}. When $\theta=0$, the offset is $(M-1/r)_+$. With $R=\max\{r,1/M\}$, integration of \eqref{eq:matching-ode} gives
\[
 \frac{f_{0,M}(r)}p=R\left(\frac{2M-1}{1+(M-1)R}\right)^{(2M-1)/(M-1)}.
\]
At $M=5$ the mass is $p[(19/25)5^{9/4}-99/5]>1$, since $5^{9/4}>37.3$ and $e^2<7.4$.
At $M=9/2$ write $F=f_{0,9/2}/p$, $q=(9/2)^{16/7}$, and $P_5(x)=\sum_{j=0}^5x^j/j!$.
Integrate separately on $[0,2/9]$ and $[2/9,2]$, substituting $x=1+7r/2$ on the second interval, to obtain
\[
 \int_0^2 F=\frac{68q}{81}-\frac{160}{9}<8.350,\qquad
 \int_0^2 FP_5(r-1)=\frac{8037734917q}{77971960638}+\frac{186632}{40755}>7.7874.
\]
For the decimal bounds, use $31.121<q<31.122$, as verified by taking seventh powers. The first gives $\int f_{0,9/2}<1$ because $8.350<1+e^2$. For the second, $e^r\geq eP_5(r-1)$ and $7.7874>3e-e^{-1}$ give $\int Fe^r>3e^2-1=\int f_*e^r/p$, as required.

\begin{lemma}[Scalar comparison]\label{lem:scalar-line}
For the weight in Lemma \ref{lem:matching-support},
\begin{equation}\label{eq:line}
 \Psi_f(k)\leq p-k\quad\text{for all }k\in\RR,
\end{equation}
with equality exactly at $k=0,1$. The continuous defect $\mathscr{D}(k)=p-k-\Psi_f(k)$ grows at least linearly at both infinities.
\end{lemma}

The defect is plotted in Figure \ref{fig:scalar}(a).

\begin{figure}[t]
\begin{center}
\begin{tabular}{@{}c@{\hspace{0.5cm}}c@{}}
\begin{tikzpicture}[>=stealth, every node/.style={font=\small}, x=3.1cm, y=1.45cm]
  \draw[->] (-0.5,0) -- (1.45,0) node[right] {$k$};
  \draw[->] (-0.5,0) -- (-0.5,2.75);
  \draw (0,0) -- (0,-0.07) node[below] {$0$};
  \draw (0.5,0) -- (0.5,-0.07) node[below] {$0.5$};
  \draw (1,0) -- (1,-0.07) node[below] {$1$};
  \draw (-0.5,1) -- (-0.52,1) node[left] {$10^{-4}$};
  \draw (-0.5,2) -- (-0.52,2) node[left] {$2\cdot10^{-4}$};
  \draw[PTblue, line width=1.1pt] plot coordinates {
    (-0.4,2.6100) (-0.375,2.2463) (-0.35,1.9149) (-0.325,1.6148) (-0.3,1.3448) (-0.275,1.1037)
    (-0.25,0.8902) (-0.225,0.7032) (-0.2,0.5415) (-0.175,0.4037) (-0.15,0.2885) (-0.125,0.1947)
    (-0.1,0.1210) (-0.075,0.0660) (-0.05,0.0284) (-0.025,0.0069) (0,0.0000) (0.025,0.0064)
    (0.05,0.0248) (0.075,0.0538) (0.1,0.0920) (0.125,0.1380) (0.15,0.1906) (0.175,0.2484)
    (0.2,0.3101) (0.225,0.3744) (0.25,0.4400) (0.275,0.5057) (0.3,0.5703) (0.325,0.6328)
    (0.35,0.6919) (0.375,0.7466) (0.4,0.7961) (0.425,0.8393) (0.45,0.8755) (0.475,0.9039)
    (0.5,0.9239) (0.525,0.9351) (0.55,0.9369) (0.575,0.9291) (0.6,0.9116) (0.625,0.8845)
    (0.65,0.8478) (0.675,0.8021) (0.7,0.7479) (0.725,0.6860) (0.75,0.6174) (0.775,0.5435)
    (0.8,0.4657) (0.825,0.3859) (0.85,0.3064) (0.875,0.2295) (0.9,0.1582) (0.925,0.0957)
    (0.95,0.0457) (0.975,0.0122) (1,0.0000) (1.025,0.0140) (1.05,0.0600) (1.075,0.1441)
    (1.1,0.2732) (1.125,0.4547) (1.15,0.6969) (1.175,1.0088) (1.2,1.4001) (1.225,1.8813)
    (1.25,2.4640)
  };
  \fill[PTmagenta] (0,0) circle (2pt) (1,0) circle (2pt);
  \node[PTblue] at (0.5,1.3) {$\mathscr{D}(k)$};
\end{tikzpicture}
&
\begin{tikzpicture}[>=stealth, every node/.style={font=\small}, x=1.3cm, y=1.05cm]
  \draw[->] (0,0) -- (4.5,0) node[right] {$s$};
  \draw[->] (0,0) -- (0,4.1) node[above] {$\log\ell_s$};
  \draw[dashed] (0,0) -- (4.3,3.7874) node[above=1pt] {slope $1-p$};
  \draw[PTblue, line width=1.1pt] (0.0000,0.0000) -- (1.7616,1.7616) -- (2.0000,1.7616) -- (3.7616,3.5232) -- (4.0000,3.5232);
  \draw[PTblue, thin] (0.851,0.921) -- ++(-0.3,0.55) node[above=-1pt] {$\kappa=0$};
  \draw[PTmagenta, line width=1.6pt] (1.7616,1.7616) -- (2.0000,1.7616) (3.7616,3.5232) -- (4.0000,3.5232);
  \draw[PTmagenta, thin] (1.882,1.702) -- ++(0.45,-0.7) node[below=-1pt] {$\kappa=1$};
\end{tikzpicture}\\[2pt]
(a) & (b)
\end{tabular}
\end{center}
\caption{The scalar optimum. (a) The defect $\mathscr{D}(k)=p-k-\Psi_f(k)$ of Lemma \ref{lem:scalar-line} for the weight of Lemma \ref{lem:matching-support}, computed numerically. It vanishes only at $k=0$ and $k=1$, the atoms of the optimal scalar distribution $(1-p)\delta_0+p\delta_1$. (b) Schematic hypothetical switching between $\kappa=0$ and $\kappa=1$, for which $\log\ell_s$ has slopes $1$ and $0$. The scalar law alone does not assert such a geometric realization.}
\label{fig:scalar}
\end{figure}
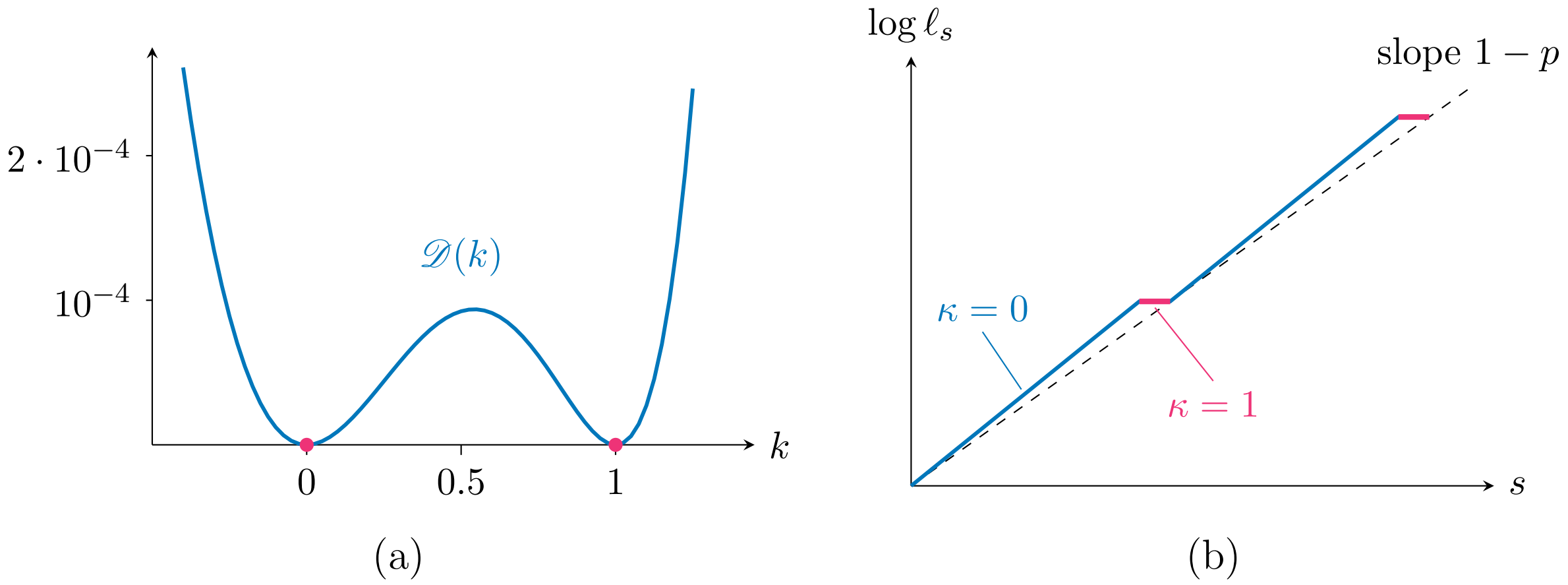
\begin{proof}
The matching cap satisfies the hypotheses of Lemma \ref{lem:renorm}, with the permitted piecewise smoothness. By the sign changes and the two moments, strict convexity of $x^k$ as a function of $x=e^r$ gives $\int(f-f_*)e^{kr}<0$ for $k<0$ or $k>1$: subtract its affine interpolant at the sign-change points. Strict concavity gives the reverse inequality for $0<k<1$. Thus,
\[
 T_f(k)=p-k-k(1-k)\int_0^2(f-f_*)e^{kr}\,dr\leq p-k,
\]
with equality exactly at zero and one. There is no clipping when $k\leq M$. When $k>M$, the offset $A(r)=C(r)-1/r$ is at most $M$. The derivative formula \eqref{eq:dimension-derivative} therefore gives
\[
 \Psi_f'(k)=-2f(0)+\int_{\{C>k\}}(f+rf')(A-k)e^{kr}\,dr\leq-2f(0)<-1.
\]
This proves the global comparison, including all clipped curvatures. At $k=-s\rightarrow-\infty$, the untruncated formula and $\int_0^2 f(r)e^{-sr}\,dr=f(0)/s+O(s^{-2})$ give $D(-s)=(1-f(0))s+O(1)$. The derivative bound gives linear coercivity at the positive infinity.
\end{proof}

\begin{theorem}[Sharp scalar relaxation]\label{thm:scalar-optimum}
Among all probability laws $\pi$ on $\RR$ with finite first moment satisfying $\int J_C(k)\,d\pi(k)\geq1/2$ for every cap in Theorem \ref{thm:signed-contact}, the largest possible mean is $p=(1+e^2)^{-1}$. The unique maximizing law is $(1-p)\delta_0+p\delta_1$.
\end{theorem}
\begin{proof}
The proof of the scalar inequality in Lemma \ref{lem:renorm} uses only the stated tests and a first moment, so applies to $\pi$. Lemma \ref{lem:scalar-line} then gives $\int k\,d\pi\leq p$. Equality requires $\mathscr{D}(k)=0$ almost surely, whence the law is supported at zero and one with the prescribed mean. Conversely \eqref{eq:two-atoms} proves that this law satisfies every test with equality.
\end{proof}

For the gradient-flux law this gives $m\leq p$ and $w_n=m/(1-m)\leq e^{-2}$.

\section{The geometric deficit and rigidity}\label{sec:rigidity}

Near scalar equality forces the curvature law toward the two atoms $0$ and $1$. It also forces the geometric information lost in replacing the transverse Hessian by its trace to become negligible. We quantify these two defects together.

Write $\rho=|\zeta|+\|B\|_{\mathrm{F}}$, with $\zeta$ and $B$ as in \S\ref{sec:contact}. Use the matching support $C$ and its weight $f$ from Lemma \ref{lem:matching-support}, and put $d=1+r(C-1)$. Define the algebraic contact loss by
\begin{equation}\label{eq:matrix-defect}
 \mathcal{H}(\phi)=\int_0^2\frac{(2-r)f}{rd}\left[(C-\kappa)_+e^{r\kappa}-\det{}_+\begin{pmatrix}
 C-\kappa&-\sqrt r\,\zeta^\top\\
 -\sqrt r\,\zeta&I-rB
 \end{pmatrix}\right]dr,
\end{equation}
where $\det{}_+$ is the determinant on positive semidefinite matrices and zero otherwise. The integrand is nonnegative by \eqref{eq:ray-domination}. Unlike the contact measure, $\mathcal{H}$ uses only the Hessian at the source.
\begin{theorem}[Coercivity]\label{thm:coercivity}
For the defect $\mathscr{D}$ of Lemma \ref{lem:scalar-line},
\begin{equation}\label{eq:full-coercivity}
 p-m\geq\E_{\mathfrak{f}}[\mathscr{D}(\kappa)+\mathcal{H}(\phi)].
\end{equation}
In particular,
\begin{equation}\label{eq:coercivity}
 p-m\geq\E_{\mathfrak{f}} \mathscr{D}(\kappa)+\frac1{200}\E_{\mathfrak{f}}\frac{\rho^2}{1+|\kappa|+\rho}.
\end{equation}
\end{theorem}
\begin{proof}
For the regularized cap, the exact signed moment \eqref{eq:signed-moment} gives
\begin{align*}
 \E_{\mathfrak{f}}\Psi_\epsilon(\kappa)&\geq \E_{\mathfrak{f}}\int_0^2\frac{(2-r)F_\epsilon}{A_\epsilon d_\epsilon}
 \big[(C_\epsilon-\kappa)_+e^{r\kappa}-\mathbf{1}_{\mathcal{C}_\epsilon}K_\epsilon\big]dr.
\end{align*}
Replace the actual contact determinant by the algebraic determinant with cap $C_\epsilon$ from \eqref{eq:matrix-defect}. This only decreases the nonnegative deficit. At each fixed $r>0$ the regularized cap eventually equals $C$ and $F_\epsilon/A_\epsilon=f/r$. Fatou on the right and reverse Fatou on the left, as in Lemma \ref{lem:renorm}, give $\E_{\mathfrak{f}}\Psi_f(\kappa)\geq\E_{\mathfrak{f}}\mathcal{H}(\phi)$, proving \eqref{eq:full-coercivity}.

To estimate $\mathcal{H}$, put $N_0=1+|\kappa|+\rho$ and restrict to $0<r<1/(2N_0)$. The matching cap satisfies $1/r\leq C\leq\max(M,1/r+A_*)$, and $A_*(1/2)<3$, $M<5$. Since $r(1+|\kappa|)\leq1/2$, we have $r(C-\kappa)\geq1-r|\kappa|\geq1/2$. For the upper bound, $r(M+|\kappa|)\leq M/2<5/2$ and $1+r(A_*(r)+|\kappa|)\leq1+3/2=5/2$. Thus, $1/2\leq r(C-\kappa)\leq5/2$. Conjugating the matrix in \eqref{eq:matrix-defect} by $\operatorname{diag}((C-\kappa)^{-1/2},I)$ reduces it to $I+T$, where
\[
 T=\begin{pmatrix}0&-\sqrt{r/(C-\kappa)}\,\zeta^\top\\ -\sqrt{r/(C-\kappa)}\,\zeta&-rB\end{pmatrix}.
\]
Write $K_+$ for the original matrix's positive-semidefinite determinant. The trace of $T$ is $r\kappa$, and its Frobenius norm satisfies
\[
 \frac49 r^2\rho^2\leq\|T\|_{\mathrm{F}}^2
 =r^2\|B\|_{\mathrm{F}}^2+\frac{2r|\zeta|^2}{C-\kappa}\leq4r^2\rho^2\leq1.
\]
The first inequality is weighted Cauchy--Schwarz. The elementary inequality $\log(1+t)\leq t-t^2/4$ for $-1<t\leq1$, applied to the eigenvalues of $T$, therefore gives
\[
 K_+\leq(C-\kappa)\exp(r\kappa-r^2\rho^2/9).
\]
The same inequality is automatic when the matrix is not positive definite, since then $K_+=0$. Thus, the relative determinant loss is at least $r^2\rho^2/10$ (use $r^2\rho^2\leq1/4$).

By monotonicity, $\int_0^2 f=1$ and $f(0)<1$ give $(2-r)f(r)\geq1-r$. Writing $C=1/r+A$, with $A>0$, yields
\[
 \frac{r(C-\kappa)}{d}\geq\frac{1/2+r+rA}{2+rA}\geq\frac14+\frac r2,
\]
where we used $r|\kappa|\leq1/2-r$. Consequently $(2-r)f\,r(C-\kappa)/d\geq1/4$ for $r\leq1/2$. Since $e^{r\kappa}\geq e^{-1/2}>3/5$, the integrand in \eqref{eq:matrix-defect} is at least $3\rho^2/200$, in particular at least $\rho^2/100$. Integrating over the chosen interval proves \eqref{eq:coercivity}.
\end{proof}

\begin{corollary}[Rigidity of near equality]\label{cor:rigidity}
For any sequence of dimensions and minimizing laws with $b_{n_j}\rightarrow1-e^{-2}$,
\begin{gather*}
 \kappa_j\ \Rightarrow\ (1-p)\delta_0+p\delta_1,\qquad
 \E_{\mathfrak{f}_j}\dist(\kappa_j,\{0,1\})\rightarrow0,\\
 \E_{\mathfrak{f}_j}\big(|\zeta_j|+\|B_j\|_{\mathrm{F}}\big)\rightarrow0.
\end{gather*}
In particular $\E_{\mathfrak{f}_j}\|H_j-\kappa_jv_jv_j^\top\|_{\mathrm{F}}\rightarrow0$.
\end{corollary}
\begin{proof}
By \eqref{eq:m-to-b}, $m_j\rightarrow p$. The defect $\mathscr{D}$ vanishes only at zero and one and has linear coercivity at infinity. Therefore, \eqref{eq:coercivity} implies uniform integrability of the curvatures, concentration in $L^1$ on $\{0,1\}$, and the asserted limiting masses by the mean. On $\rho\geq1+|\kappa|$ the quotient in \eqref{eq:coercivity} is at least $\rho/2$; on the complement Cauchy--Schwarz against $2(1+|\kappa|)$ shows $\E\rho\rightarrow0$. This proves the last assertion as well.
\end{proof}

In growing dimension a transverse matrix can have trace $-1$ but Frobenius norm tending to zero, as for $-I/(n-1)$. Thus, this algebraic rigidity alone does not give a uniform gap.

For any fixed cap the scalar tests saturate in the limit of Corollary \ref{cor:rigidity}: $\E J_C(\kappa_j)\rightarrow1/2$ by continuity and first-moment domination. Subtracting the exact signed moment gives the stronger conclusion that each of the following nonnegative terms tends to zero:
\begin{equation}\label{eq:three-slacks}
 \begin{gathered}
 \mathcal{Z}_C-1/2,\qquad \int_{r>2}(r/2-1)\,d\mathcal{R}_C,\\
 \E_{\mathfrak{f}}\int_0^2(1-r/2)\frac Fd\big[(C-\kappa)_+e^{r\kappa}-\mathbf{1}_{\mathcal{C}}K\big]dr.
 \end{gathered}
\end{equation}
Fix a radius $R_0<\infty$ and an error $\epsilon>0$. Choose a cap $C>1$ constant on $[0,2]$ sufficiently close to one and a closed nondegenerate interval $I\subset(0,2)$ sufficiently close to two that all normalized radial supports for these choices are bounded by $\exp(|z+2v|-2+\epsilon)$ on $|z|\leq R_0$. This follows from \eqref{eq:support-param}: $q(r)/r\rightarrow1$ and $h(q)\rightarrow e^q$ locally uniformly as $C\downarrow1$, and the dependence on $r$ and on the unit direction is uniform on bounded observation balls.

For this fixed cap and interval, choose small fixed neighborhoods of $0$ and $1$ in the curvature variable such that $C-k$ is positive there. On their product with $I$, the scalar integrand $(1-r/2)(F/d)(C-k)_+e^{rk}$ has a strictly positive minimum $c_I$. At a potential with curvature in these neighborhoods and no contact in $I$, the last integrand of \eqref{eq:three-slacks} coincides with this scalar integrand throughout $I$. Its integral is at least $c_I|I|$. Thus, the probability of this event tends to zero by Markov's inequality and \eqref{eq:three-slacks}. The probability of curvature outside the chosen neighborhoods also tends to zero by Corollary \ref{cor:rigidity}. At every remaining potential there is a contact in $I$, which gives the asserted bound on $B(0,R_0)$. Choosing successively $R_0\rightarrow\infty$ and $\epsilon\downarrow0$, then increasing the index thresholds so that the corresponding exceptional probabilities tend to zero, gives numbers $R_j^{\mathrm{ball}}\uparrow\infty$, $\epsilon_j\downarrow0$ and sets of $\mathfrak{f}_j$-probability tending to one on which
\begin{equation}\label{eq:near-log-support}
 \phi(z)\leq\exp(|z+2v|-2+\epsilon_j)\quad\text{for all }|z|\leq R_j^{\mathrm{ball}}.
\end{equation}

\subsection{The uniform strict gap}

\begin{figure}[t]
\begin{center}
\begin{tabular}{@{}c@{\hspace{0.5cm}}c@{}}
\begin{tikzpicture}[>=stealth, every node/.style={font=\small}]
  \draw[PTblue, line width=1.1pt, ->] (0,0) -- (4.945,2.629) node[above left=-1pt] {$v$};
  \draw[PTblue, line width=1.1pt, ->] (0.900,-0.800) -- (6.446,-0.021) node[below=1pt] {$u$};
  \draw[densely dotted] (1.324,0.704) -- (2.385,-0.591);
  \fill (1.324,0.704) circle (1.6pt) (2.385,-0.591) circle (1.6pt);
  \node[above left=1pt, fill=white, inner sep=1pt] at (1.324,0.704) {$x_t$};
  \node[below right=1pt, fill=white, inner sep=1pt] at (2.385,-0.591) {$y_t$};
  \draw[densely dotted] (2.384,1.268) -- (3.574,-0.424);
  \fill (2.384,1.268) circle (1.6pt) (3.574,-0.424) circle (1.6pt);
  \node[above left=1pt, fill=white, inner sep=1pt] at (2.384,1.268) {$x_s$};
  \node[below right=1pt, fill=white, inner sep=1pt] at (3.574,-0.424) {$y_s$};
  \draw[densely dotted] (4.062,2.160) -- (5.455,-0.160);
  \fill (4.062,2.160) circle (1.6pt) (5.455,-0.160) circle (1.6pt);
  \draw[dashed, PTmagenta] (1.236,0.657) circle (1.30);
  \draw[dashed, PTmagenta] (2.286,-0.605) circle (1.30);
  \draw[->, PTmagenta] (1.236,0.657) -- ++(118:1.30) node[pos=0.55, left=0pt] {$2\ell_x(s)$};
\end{tikzpicture}
&
\begin{tikzpicture}[>=stealth, every node/.style={font=\small}, x=2.7cm, y=3.1cm]
  \fill[pattern=north east lines, pattern color=PTblue!50] (0,1) -- (-0.3935,0.6065) -- (-0.4238,0.5769) -- (-0.4541,0.5488) -- (-0.4844,0.5220) -- (-0.5148,0.4966) -- (-0.5451,0.4724) -- (-0.5754,0.4493) -- (-0.6058,0.4274) -- (-0.6361,0.4066) -- (-0.6664,0.3867) -- (-0.6967,0.3679) -- (-0.7271,0.3499) -- (-0.7574,0.3329) -- (-1.3639,0) -- (0,0) -- cycle;
  \draw[->] (0.15,0) -- (-2.3,0) node[left] {$r$};
  \draw[->] (0,0) -- (0,1.2);
  \draw[dashed] (0,1) -- (-1,0);
  \draw[PTblue, line width=1.2pt] (0,1) -- (-0.3935,0.6065) -- (-0.4238,0.5769) -- (-0.4541,0.5488) -- (-0.4844,0.5220) -- (-0.5148,0.4966) -- (-0.5451,0.4724) -- (-0.5754,0.4493) -- (-0.6058,0.4274) -- (-0.6361,0.4066) -- (-0.6664,0.3867) -- (-0.6967,0.3679) -- (-0.7271,0.3499) -- (-0.7574,0.3329) -- (-1.3639,0);
  \draw (0,0) -- (0,-0.03) node[below] {$0$};
  \draw (-1,0) -- (-1,-0.03) node[below] {$1$};
  \draw (-2,0) -- (-2,-0.03) node[below] {$2$};
  \draw (0,1) -- (0.03,1) node[right] {$1$};
  \draw (-1.3639,0) -- (-1.3639,-0.03) node[below] {$D_A$};
  \draw[densely dotted] (-0.600,0) -- (-0.600,0.4315);
  \fill[PTmagenta] (-0.600,0.4315) circle (1.7pt) node[above left=1pt, fill=white, inner sep=1pt] {$Re^{-r}=e^{s_A(r)}$};
  \fill[PTmagenta] (-0.600,0) circle (1.7pt);
  \node[PTmagenta, below] at (-0.600,-0.14) {$-rv$};
  \fill (0,1) circle (1.7pt) node[above left=0pt] {$x_0$};
  \node[fill=white, inner sep=1.5pt] at (-0.27,0.25) {$Y$};
\end{tikzpicture}\\[2pt]
(a) & (b)
\end{tabular}
\end{center}
\caption{The two comparisons in the proof of the uniform gap. (a) Two straight trajectories at equal log potential. The radius-two logarithmic support at $x_s$ keeps $y_s$ outside the ball of radius $2\ell_x(s)$ centered at $x_s-2\ell_x(s)v$, and symmetrically for $y_s$. (b) The potential $e^{s_A(r)}$ at distance $r$ behind the observation point $x_0$ of a straight trajectory, in units of the value and length scale at $x_0$. The area under the graph is $Y(0)$. The dashed line is the half-space potential, for which the area is $1/2$. A center $-rv$ of positive ratio lies on the trajectory, and $Re^{-r}=e^{s_A(r)}$.}
\label{fig:rigidity}
\end{figure}
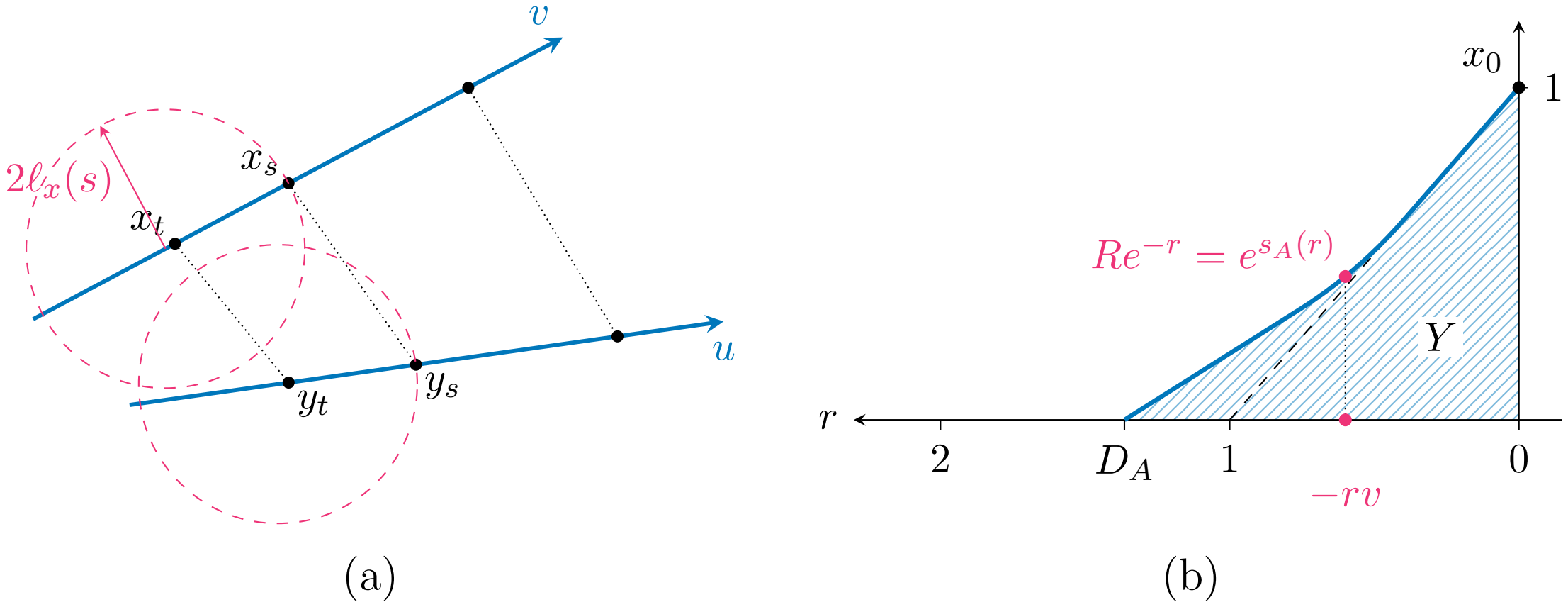

\begin{lemma}[Contraction at equal potential]\label{lem:contraction}
Let $x_s,y_s$ be two straight trajectories parametrized by the same log potential $s$, with positive nondecreasing continuous speeds $\ell_x(s),\ell_y(s)$, fixed unit directions $v,u$, and respective derivatives $\ell_x v,\ell_y u$. Suppose each trajectory admits the radius-two logarithmic support against every point of the other, i.e.
\[
 e^{t-s}\leq \exp\bigl(|(y_t-x_s)/\ell_x(s)+2v|-2\bigr)
\]
and the analogous inequality with $x,y$ interchanged. Then
\begin{equation}\label{eq:gap4}
 |x_s-y_s|\leq e^{(s-t)/2}|x_t-y_t|\quad\text{for all }s\geq t.
\end{equation}
If one forward displacement grows at exponential rate greater than $1/2$, the directions coincide. If in addition the initial positions are on the same line with that direction and both paths are defined for all log potentials, they coincide at every equal potential.
\end{lemma}
\begin{proof}
Put $d=x_s-y_s$. At equal potential the two support inequalities give $4\ell_x d\cdot v\leq |d|^2$ and $-4\ell_y d\cdot u\leq |d|^2$ (Figure \ref{fig:rigidity}(a)). Adding gives $(|d|^2)'\leq |d|^2$, hence \eqref{eq:gap4}. Distinct directions make the distance of the forward paths at least a fixed positive multiple of the faster displacement, up to a bounded offset, contradicting \eqref{eq:gap4}.

For the last assertion the two spatial ranges are intervals on the same oriented line with right endpoint $+\infty$. On their intersection the two support inequalities at a common spatial point force equality of the amplitudes. If the left endpoints differed, the amplitude of one path would tend to zero at an interior point of the other. This is impossible. Thus, the ranges, amplitudes and speeds coincide.
\end{proof}

\begin{theorem}\label{thm:uniform-gap}
 $w_\infty<e^{-2}$, or equivalently $b_\infty>1-e^{-2}$.
\end{theorem}
\begin{proof}
Suppose to the contrary that $w_{n_j}\rightarrow e^{-2}$.

\textit{Step 1. Limiting stationary paths.} Put $p=(1+e^2)^{-1}$, and use the stationary processes of Proposition \ref{prop:flux}. Corollary \ref{cor:rigidity} yields
\[
 \E|\kappa_j-I_j|\rightarrow0,\qquad \E|\zeta_j|\rightarrow0,\qquad \E I_j\rightarrow p,
\]
where $I_j(s)=1_{\{\kappa_j(s)>1/2\}}$. Define
\[
 A_j(s)=\int_0^s(1-\kappa_j(t))dt,\quad \widetilde A_j(s)=\int_0^s(1-I_j(t))dt,
\]
with signed integrals when $s<0$. The difference tends to zero in $L^1$ of the supremum norm on each compact interval by stationarity. The second function is nondecreasing and 1-Lipschitz. Therefore, the laws of $A_j$ are tight on $C_\loc(\RR)$, and along a subsequence converge to a law $P$ of nondecreasing 1-Lipschitz functions $A$ with $A(0)=0$. The law is invariant under $\theta_t A(s)=A(t+s)-A(t)$. Write $a(s)=A'(s)$ at differentiability times, choosing a Borel version, e.g.~zero where the derivative does not exist. By Fubini and stationarity the derivative exists at any prescribed time almost surely. We have $0\leq a\leq1$ and $\E A(1)=\E a(0)=1-p$. Birkhoff on the unit increments gives almost surely common forward/backward asymptotic slope $\bar a=\lim_{s\rightarrow\pm\infty}A(s)/s$, with $\E\bar a=1-p$; the Lipschitz bound fills noninteger times. The event
\[
 F=\{\bar a>1/2\}
\]
is shift invariant. The threshold $1/2$ is the contraction exponent in Lemma \ref{lem:contraction}. The paths in $F$ grow faster than this threshold.

The derivative $a(s)$ records the limiting local fraction of log time spent near $\kappa=0$. Rapid switching can put this fraction strictly between zero and one. For bounded continuous $f$ on path space, stationarity gives
\begin{equation}\label{eq:gap1}
 \E[(1-I_j(0))f(A_j)]=\E\int_0^1 f(\theta_s A_j)d\widetilde A_j(s)\longrightarrow \E\int_0^1 f(\theta_s A)dA(s)=\E[a(0)f(A)].
\end{equation}
Indeed, the joint laws of $(A_j,\widetilde A_j)$ converge to $(A,A)$; by Skorokhod's theorem \cite[Theorem 4.30]{Kal02} we may assume that the convergence is almost sure and uniform on compact intervals. The measures $d\widetilde A_j$ converge weakly on $[0,1]$ to $dA$ (no endpoint atoms), and $f(\theta_s A_j)$ converges uniformly in $s\in[0,1]$ by continuity on the compact set of shifts of a converging sequence of paths. Bounded convergence proves the displayed limit. The last equality uses stationarity of the derivative process.

By \eqref{eq:flux-trajectories} and $\E|\zeta_j|\rightarrow0$, on each bounded time interval
\[
\begin{gathered}
 L_{j,s}=e^{A_j(s)},\qquad \sup_s|v_{j,s}-v_{j,0}|=o_P(1),\\
 X_{j,s}=d_{A_j}(s)v_{j,0}+o_P(1),\qquad d_A(s)=\int_0^s e^{A(t)}dt.
\end{gathered}
\]
Here $o_P(1)$ denotes a quantity that tends to zero in probability. The direction error is bounded by $\int|\zeta_{j,s}|ds$, and tightness of $A_j$ handles its product with $e^{A_j}$. These facts hold also under any measures on paths with marginals dominated by a fixed constant times the stationary path laws.

\textit{Step 2. Limits of the contact measures.} Use the cap $C=1$. The ray density is then $g_j(\phi,r)=1_{\mathcal{C}}Ke^{-r}$, and $0\leq g_j\leq (1-\kappa_j)_+e^{-(1-\kappa_j)_+r}$. For $\kappa_j\geq1$ the right side is zero. Its conditional integral in $r$ is at most one, and for $r>0$ its density is at most $1/(er)$. The three limits in \eqref{eq:three-slacks} imply
\begin{equation}\label{eq:gap2}
 \E\int_0^\infty \left|g_j-(1-I_j(0))e^{-r}1_{(0,2)}(r)\right|dr\longrightarrow0.
\end{equation}
To check this, on $[0,2-\delta]$ the difference between $g_j$ and the dominating density is bounded by the third term of \eqref{eq:three-slacks} divided by $\delta/2$; on $[2-\delta,2+\delta]$ the bound $1/(er)$ controls both densities; and beyond $2+\delta$ the mass is bounded by the second term divided by $\delta/2$. The scalar dominating density converges in $L^1(0,2)$ in probability to the two-atom density because $\kappa_j-I_j\rightarrow0$ in probability, and its integral is bounded by one. Then let $\delta\downarrow0$.

Attach to each ray of $\mathcal{R}_j$ a stationary trajectory through its source, sampled conditionally on the normalized potential $\phi$ there. This is legitimate by regular conditional probabilities; all reconstruction identities at countably many prescribed times hold on the resulting joint measure. Its path marginal is dominated by the stationary path law, by the conditional ray-mass bound. Write $P_j$ for the law of $A_j$. For a bounded continuous product test $f(A)h(r)$, \eqref{eq:gap2} replaces the ray density by $(1-I_j(0))e^{-r}\mathbf{1}_{(0,2)}(r)$ with an $o(1)$ error. Applying \eqref{eq:gap1} to the remaining path factor gives the weak limit of the $(A,r)$ marginal
\begin{equation}\label{eq:gap3}
 d\Gamma(A,r)=a(0)e^{-r}1_{(0,2)}(r)\,dr\,dP(A).
\end{equation}
Include the ratio $R_j=e^r\phi_j(-rv_j)\in[0,1]$ on contacts. By tightness take a further subsequence with a weak limit $\widehat\Gamma$ on $(A,r,R)$; its $(A,r)$ marginal is given by \eqref{eq:gap3}.

By \eqref{eq:restricted-target}, the positive-gradient targets with $0<L<1$ have law $L\,dL\,d\mathfrak{f}_j$ under $R_j\,d\mathcal{R}_j$. Their mass is $1/2$ at every $j$. Near scalar equality, $\mathcal{Z}_j\rightarrow1/2$, so the mass of all other targets tends to zero. On that restricted measure sample a stationary target path conditionally on the normalized potential at the target. Its $(L,A')$ marginal is $L\,dL\,dP_j(A')$. Record also the cosine of the angle between the source and target gradient directions. Take a weak limit $M$ of these finite measures, with source variables $(A,r,R)$ and target variables $(A',L,\gamma)$. All these variables are tight: the source path marginal is dominated by $P_j$, the target path marginal is exactly $P_j/2$, the ratio and cosine lie in compact intervals, and the displacement is tight by \eqref{eq:gap2}. The target marginal of $M$ is $L\,dL\,dP(A')$, and its source marginal is $R\,d\widehat\Gamma$. The latter follows by bounded continuous testing and the vanishing omitted mass. In particular $0<L<1$, $0<r<2$, $R>0$ almost everywhere under $M$. Put $z=Re^{-r}>0$.

\textit{Step 3. Comparing source and target paths.} Consider a contact with positive ratio. In the source normalization the source path is $x_s=d_A(s)v$, with values $e^s$, while the target path is $y_h=-rv+L d_{A'}(h)u$, with values $z e^h$. Here $v,u$ denote unit vectors in a fixed plane with $v\cdot u=\gamma$, since the ambient dimension varies with $j$. We verify the support comparisons between these two paths without taking a limit of the potentials.

Fix rational times $s,h$. Write $x_{j,s},y_{j,h}$ for the two spatial observations in the initial source coordinates, and $v_{j,s},u_{j,h}$ for their directions. The affine reconstruction in Proposition \ref{prop:flux} gives values $e^s$ and $z_j e^h$, where $z_j=R_je^{-r_j}$, and length scales $e^{A_j(s)}$ and $L_j e^{A'_j(h)}$. This holds on the joint measure by the two marginal laws. The exceptional sets for \eqref{eq:near-log-support} at $s$ on the source path and at $h$ on the target path have mass tending to zero, by stationarity and the marginal domination. Outside these sets the comparison from the source to the target reads
\[
 \log z_j+h-s\leq \left|e^{-A_j(s)}(y_{j,h}-x_{j,s})+2v_{j,s}\right|-2+\epsilon_j,
\]
provided $|e^{-A_j(s)}(y_{j,h}-x_{j,s})|\leq R_j^{\mathrm{ball}}$, where $R_j^{\mathrm{ball}}\uparrow\infty$ is the radius in \eqref{eq:near-log-support}. The reverse comparison is obtained by exchanging the source and target, using length $L_je^{A'_j(h)}$ and subtracting $\log z_j+h$ from $s$. For each fixed pair of times both normalized distances are tight: the length paths are tight on compact intervals, and $L_j$ stays away from zero outside sets of arbitrarily small limiting mass, since the limiting law has $L>0$. Similarly $z_j>0$ in the limit, so logarithms cause no difficulty. Thus, the restrictions to growing balls discard mass tending to zero.

The estimates of the first step give $x_{j,s}=d_{A_j}(s)v_{j,0}+o_P(1)$ and $y_{j,h}=-r_jv_{j,0}+L_jd_{A'_j}(h)u_{j,0}+o_P(1)$ on these joint measures. Also $v_{j,s}-v_{j,0}$ and $u_{j,h}-u_{j,0}$ tend to zero in probability there. Squaring the norms in the comparisons now expresses their limits in terms of the scalar variables using $|av+bu|^2=a^2+b^2+2ab\gamma$. On sets where $L,z$ are bounded away from zero, the resulting expressions are continuous in these variables. Weak convergence and the errors tending to zero in probability imply, $M$-almost everywhere,
\begin{align*}
 \log z+h-s&\leq |e^{-A(s)}(y_h-x_s)+2v|-2,\\
 s-\log z-h&\leq |L^{-1}e^{-A'(h)}(x_s-y_h)+2u|-2.
\end{align*}
One may justify this by testing the positive part of each violation, truncated at one, and then removing the restrictions on $L,z$. Intersecting the full-measure sets for all rational $s,h$ and using continuity proves both comparisons for all real times. In particular they hold after shifting time by $-\log z$ to compare equal potentials.

Apply Lemma \ref{lem:contraction}, shifting the target time by $-\log z$ to compare equal potentials. If either path belongs to $F$, both paths coincide up to time shift. The initial positions are collinear when $u=v$, since the target position is $-rv$. The fast path has a finite backward endpoint, since its slope is $\bar a>1/2$ in both time directions. In the source normalization this implies
\begin{equation}\label{eq:gap5}
 A\in F\Longleftrightarrow A'\in F,\quad r<D_A:=\int_{-\infty}^0e^{A(s)}ds,\quad z=e^{s_A(r)},\quad L=e^{A(s_A(r))}
\end{equation}
on those pairs, where $s_A(r)<0$ is the unique time satisfying $d_A(s_A(r))=-r$. In particular, a positive-ratio contact cannot lie beyond the backward endpoint of a fast source trajectory.

\textit{Step 4. The mass deficit.} Write $\mathcal{Z}=\int R\,d\widehat\Gamma$. The two marginals of $M$ give $\mathcal{Z}=\int_0^1 L\,dL=1/2$. We estimate the contribution $\mathcal{Z}_F$ from source paths in $F$. Since the source marginal of $M$ is $R\,d\widehat\Gamma$, the comparison \eqref{eq:gap5} holds for $\widehat\Gamma$-almost every positive-ratio contact with source in $F$. Set $e^{s_A(r)}=0$ for $r\geq D_A$. Then $Re^{-r}\leq e^{s_A(r)}$ on $F$, including the contacts with $R=0$.

Along each path consider the normalized integral of the potential over the part of the trajectory behind the observation point,
\[
 Y(t)=\int_{-\infty}^t e^{s-t+A(s)-A(t)}\,ds.
\]
Indeed, $e^{s-t}$ is the relative potential and $e^{A(s)-A(t)}ds$ is arclength in units of the current length scale (Figure \ref{fig:rigidity}(b)). Since $0\leq A'\leq1$, we have $1/2\leq Y\leq1$. By the source marginal \eqref{eq:gap3} and the substitution $r=\int_s^0e^{A(u)}du$,
\[
 \mathcal{Z}_F\leq\E\!\left[1_F a(0)\int_0^2 e^{s_A(r)}\,dr\right]
 \leq\E[1_F a(0)Y(0)].
\]
The process $Y$ is stationary under the shifts $\theta_t$ and satisfies $Y'=1-(1+a)Y$ almost everywhere. Integrating over a unit time interval, taking expectations on the invariant event $F$, and writing $a=a(0)$, $Y=Y(0)$ gives $\E[1_F(1+a)Y]=P(F)$. Hence
\[
 \frac{P(F)}2-\mathcal{Z}_F\geq\E[1_F(Y-1/2)]
 \geq\frac14\E[1_F(1-a)].
\]
For the last inequality, subtract $\E[1_F(1+a)/2]$ from the stationary identity and use $1+a\leq2$ and $Y\geq1/2$.

On $F^c$, the bound $R\leq1$ and \eqref{eq:gap3} give $\mathcal{Z}_{F^c}\leq(1-e^{-2})\E[1_{F^c}a]$. By invariance and the definition of $F$, $\E[1_{F^c}a]=\E[1_{F^c}\bar a]\leq P(F^c)/2$. Thus, $P(F^c)/2-\mathcal{Z}_{F^c}\geq e^{-2}\E[1_{F^c}(1-a)]$. Adding the estimates and using $e^{-2}<1/4$ yields
\[
 \mathcal{Z}\leq\frac12-e^{-2}(1-\E a)=\frac12-\frac{e^{-2}}{1+e^2}<\frac12.
\]
This contradicts the mass of the target marginal and proves $w_\infty<e^{-2}$. Taking $\delta=(e^{-2}-w_\infty)/2$ gives Theorem \ref{thm:main}.
\end{proof}

\section{Bounds in finite dimensions}\label{sec:finite-dimensions}

Retaining the transverse factor $P_N(r,k)=(1+rk/N)_+^N$ with $N=n-1$ gives an upper bound for $w_n$ that depends on $n$. We first prove the analytic bound in Theorem \ref{thm:dimensions} with one explicit weight and then improve it by joining two weights.

\subsection{Comparison with an affine function}

Throughout this section $2\leq N<\infty$, $\beta=1-1/N$ and $\lambda=1+1/N$. Normalize an admissible weight in Lemma \ref{lem:renorm} by $f(2)=1$, and write
\[
 g_f=f+rf',\qquad \mathsf{A}=C-1/r=-\frac{(2-r)f'}{g_f},\qquad s=\int_0^2 f(r)\,dr.
\]
The line $\tfrac12-sk$ is tangent to $T_{f,N}$ at $k=0$. For $W(r)=\int_0^r u\mathcal{L}_N f(u)\,du$, differentiating \eqref{eq:dimension-operator} there gives $\lambda W(2)=\beta f(0)-s$. We call $f$ balanced if $s=\beta f(0)$. For such a weight the boundary terms involving $W$ vanish in the following comparison.

\begin{lemma}[Comparison with an affine function]\label{lem:convex-clipping}
Let $f$ be balanced. Assume $W\geq0$, $W\not\equiv0$, $\mathsf{A}\leq M$ and $C\geq K>0$. Put $L=M/\lambda$. If $K<L$, assume also that
\begin{equation}\label{eq:clipping-test}
 \Psi_{f,N}(k)-T_{f,N}(k)<\tfrac12-sk-T_{f,N}(k)\quad\text{for all }K\leq k\leq L.
\end{equation}
Then $\Psi_{f,N}(k)\leq\tfrac12-sk$ for all $k\in\RR$, strictly for $k\neq0$. If $2\beta f(0)>1$, then
\begin{equation}\label{eq:balanced-dimension-bound}
 w_n<\frac{1}{2\beta f(0)-1},\qquad N=n-1.
\end{equation}
\end{lemma}
\begin{proof}
The balance $s=\beta f(0)$ and \eqref{eq:dimension-operator} give
\begin{equation}\label{eq:cumulative-deficit}
 \frac12-sk-T_{f,N}(k)=\int_0^2\frac{W(r)}{r^2}\big[1+(rk-1)P_N(r,k)\big]dr.
\end{equation}
Indeed, the left side equals $-\int_0^2 (\mathcal{L}_N f)(Q_N-1)\,dr$. Integrate by parts, using $W(0)=W(2)=0$ and differentiating $(Q_N-1)/r$. The bracket, as a function of $x=rk$, vanishes at zero and has derivative $\lambda x(1+x/N)_+^{N-1}$. Thus, it is positive for $x\neq0$, and \eqref{eq:cumulative-deficit} is positive whenever $k\neq0$.

For $k\leq K$ we have $\Psi_{f,N}=T_{f,N}$. For $k\geq L$, the derivative formula \eqref{eq:dimension-derivative} gives $\Psi_{f,N}'\leq-2f(0)<-s$ almost everywhere. If $K\geq L$, the two ranges cover the real line. If $K<L$, \eqref{eq:clipping-test} supplies the comparison on the intervening interval. Averaging against the flux law and applying \eqref{eq:renorm} gives $m<1/(2s)$, since $m>0$ and hence $\mathfrak{f}(\kappa\neq0)>0$. Equation \eqref{eq:m-to-b} gives \eqref{eq:balanced-dimension-bound}.
\end{proof}

\subsection{An explicit bound for Wolff's constant}

For a constant offset $\mathsf{A}=M>1$, the normalized weight and its logarithmic derivative are
\[
 F_M(r)=\left(\frac{2M}{2+(M-1)r}\right)^{M/(M-1)},\qquad
 -\frac{F_M'(r)}{F_M(r)}=\frac{M}{2+(M-1)r}.
\]
Thus, $C=M+1/r$, $F_M'(2)=-1/2$, and $F_M+rF_M'=(2-r)F_M/[2+(M-1)r]>0$ on $[0,2)$. To make this weight balanced we take $M=q_N$, where
\begin{equation}\label{eq:balanced-cap}
 q_N^{1/(q_N-1)}=\frac{2N}{N+1}.
\end{equation}
The left side decreases strictly from $2$ to $1$ as $q_N$ varies from $2$ to $\infty$, so the solution $q_N>2$ is unique.

\begin{corollary}[A simple explicit estimate]\label{thm:dimension-explicit}
Put $s_N=2q_N(N-1)/(N+1)$. Every finite-first-moment probability law on curvatures satisfying the dimension-$N$ scalar tests has mean at most $1/(2s_N)$. In particular,
\begin{equation}\label{eq:common-explicit}
 w_n<\frac{n}{4(n-2)q_{n-1}-n}\quad\text{for all }n\geq3.
\end{equation}
\end{corollary}

\begin{proof}
Write $d=2+(M-1)r$. Since $(dF_M)'=-F_M$, we have $\int_0^2 F_M=2F_M(0)-2M$. Substitution into the identity for $W(2)$ above, together with differentiation of $F_M$, gives
\begin{equation}\label{eq:power-weight-data}
 \begin{split}
 \int_0^2 r\mathcal{L}_N F_M(r)\,dr &= \frac{2NM}{N+1}-F_M(0),\\
 \mathcal{L}_N F_M(r)&=\frac{M F_M(r)}{(N+1)d^2}
 \bigl(M[2(N-1)-Nr]-(N+1)(3-r)\bigr).
 \end{split}
\end{equation}
For $q=q_N$ we have $F_q(0)=q^{q/(q-1)}=2Nq/(N+1)$, so the first moment is zero and $s=\beta F_q(0)=s_N$. The affine factor in the second line decreases strictly and is negative at $2$. Vanishing of the moment forces one sign change, from positive to negative, so $W>0$ on $(0,2)$. Since $C=q+1/r>q/\lambda$, Lemma \ref{lem:convex-clipping} gives $\Psi_{F_q,N}(k)\leq\tfrac12-s_Nk$. Averaging and applying \eqref{eq:renorm} gives the scalar mean bound. For the gradient-flux law, \eqref{eq:balanced-dimension-bound} gives \eqref{eq:common-explicit}.
\end{proof}

Corollary \ref{thm:dimension-explicit} and the numerical bounds from Proposition \ref{prop:cap-certificates} prove Theorem \ref{thm:dimensions}.

\subsection{A refinement in every fixed dimension}

Increasing $M$ past $q_N$ raises $F_M(0)$, which improves \eqref{eq:balanced-dimension-bound} provided we can restore the balance. We replace the initial segment of $F_M$ by a solution of $\mathcal{L}_N f=0$. Put $t=0$ for $M=q_N$. For $M>q_N$, take the unique interior solution of
\begin{equation}\label{eq:join-balance}
 \int_t^2 r\mathcal{L}_NF_M(r)\,dr=0.
\end{equation}
Define $f=f_{N,M}$ to equal $F_M$ on $[t,2]$ and to solve $\mathcal{L}_N f=0$ on $[0,t]$, with matching value and derivative. Explicitly, on $[0,t]$,
\begin{equation}\label{eq:joined-weight}
 f(r)=F_M(t)-\frac{(N-1+t)F_M'(t)}{N+1}\left[\left(\frac{N-1+t}{N-1+r}\right)^{N+1}-1\right].
\end{equation}

\begin{theorem}[Improvement by joining two weights]\label{thm:joined-bound}
For every $N\geq2$ and $M\geq q_N$, the joined weight is admissible and balanced, with $W\geq0$, $W\not\equiv0$. It satisfies
\[
 a:=\frac{3(N+1)}{2(N-1)}< \mathsf{A}(r)\leq M,\qquad
 C(r)\geq\min\{a+1/t,M+1/2\},
\]
where $1/t=+\infty$ when $t=0$. Thus, every $M$ for which the hypotheses of Lemma \ref{lem:convex-clipping} hold gives \eqref{eq:balanced-dimension-bound}. In particular, let $M_N$ be the first $M>q_N$ satisfying
\begin{equation}\label{eq:common-parameter}
 t\,(M/\lambda-a)=1.
\end{equation}
This parameter exists in every finite dimension, and its bound \eqref{eq:balanced-dimension-bound} strictly improves the bound at $M=q_N$.
\end{theorem}
\begin{proof}
For $M>q_N$, the moment in \eqref{eq:power-weight-data} is positive since $M^{1/(M-1)}<2N/(N+1)$. The affine factor in the same formula decreases to $-2M-(N+1)$ at $r=2$. Thus, $\mathcal{L}_NF_M$ changes sign once, from positive to negative. The tail integral in \eqref{eq:join-balance} thus has a unique interior zero $t$, strictly before the sign change. Hence $W=0$ on $[0,t]$, $W>0$ on $(t,2)$, and $W(2)=0$, which gives the balance $s=\beta f(0)$. For $M=q_N$ these conclusions follow from the proof of Corollary \ref{thm:dimension-explicit} with $t=0$.

On $[t,2]$, $\mathsf{A}=M$ and $g_f=(2-r)f/[2+(M-1)r]$. For $t=0$ the cap bounds follow from $M=q_N>a$, since the affine factor in \eqref{eq:power-weight-data} is positive at zero. For $t>0$, the same factor is positive at $t$, so $2(N-1)-Nt>0$. On $[0,t]$, $f'<0$ and
\[
 g_f'=f'\frac{2(N-1)-Nr}{N-1+r}<0.
\]
Thus, $g_f>0$ there, and $f$ is positive. On this interval,
\[
 \frac{\mathsf{A}'}{\mathsf{A}}=\frac{\mathsf{A}[2(N-1)-Nr]-(N+1)(3-r)}{(2-r)(N-1+r)}.
\]
The threshold $(N+1)(3-r)/[2(N-1)-Nr]$ increases with $r$ and is strictly less than $\mathsf{A}(t)=M$ at the joining point. At a crossing of this threshold the derivative of $\mathsf{A}$ is zero, whereas the threshold has positive derivative. Thus, $\mathsf{A}$ lies above it throughout $[0,t]$ and increases to $M$. This proves the cap estimates and admissibility; in particular $C\geq1$.

As $M\downarrow q_N$, $t\downarrow0$. As $M\rightarrow\infty$, $F_M\rightarrow2/r$ with its derivatives locally on $(0,2]$. For sufficiently small fixed $u>0$,
\[
 \int_u^2 r\mathcal{L}_N(2/r)\,dr=\frac{2}{N+1}\left[2(N-1)(1/u-1/2)-N\log(2/u)\right]>0.
\]
Hence the joining points stay bounded away from zero as $M\rightarrow\infty$. Continuity gives \eqref{eq:common-parameter}, which ensures $C\geq M/\lambda$. Then hypothesis \eqref{eq:clipping-test} is not needed.

Finally, $f_{N,M}(0)$ strictly increases with $M$. To see this, differentiate the joined family at $M>q_N$, writing $w=\partial_M f_{N,M}$. The implicit function theorem applies to \eqref{eq:join-balance}, and the matching value and slope ensure that $w$ is continuous at $t$. On $[t,2)$, $w>0$, by comparison of the logarithmic derivatives $-F_M'/F_M=M/[2+(M-1)r]$. On $[0,t]$ the homogeneous equation gives $w(r)=h(r)w(0)+(1-h(r))w(t)$, where
\[
 0\leq h(r)\leq\left(\frac{N-1}{N-1+r}\right)^{N+1},\qquad \int_0^t h<\beta.
\]
The last inequality follows by integrating the upper bound over $[0,\infty)$. Differentiating $\int f=\beta f(0)$ now excludes $w(0)\leq0$. This proves the strict improvement.
\end{proof}

\appendix
\section{Weak identities for subharmonic potentials}\label{sec:regularize}\label{sec:justify}

We collect the weak calculus and integrability arguments used for the limiting potentials. These justify the measure-valued Poisson and heat calculations in \S\S\ref{sec:modified}--\ref{sec:stationary}. The Kato-type inequality below is used in \S\ref{sec:extremal}.

\subsection{Measure-valued Laplacians}

We use the standard facts about Sobolev functions, capacity and subharmonic functions in \cite{EG15,AG01,Hel09}.

Let $u$ be a nonnegative locally bounded subharmonic function and $\chi\in C_c^\infty$. Then $u\in H^1_\loc$ and
\begin{equation}\label{eq:caccioppoli}
 \int\chi^2|\nabla u|^2\leq4\int u^2|\nabla\chi|^2.
\end{equation}
For smooth $u$, test $\Delta u\geq0$ against $\chi^2u$ and apply the Cauchy--Schwarz inequality. Radial mollifications of $u$ are smooth, nonnegative and subharmonic, and by local boundedness they satisfy \eqref{eq:caccioppoli} uniformly, which passes it to $u$. Adding a constant puts every locally bounded subharmonic function in $H^1_\loc$. Its Riesz measure then lies in $H^{-1}_\loc$ and vanishes on sets of capacity zero. Radial mollifications converge pointwise to the subharmonic representative, by the mean value inequality and upper semicontinuity, and in $H^1_\loc$, hence quasi-everywhere along a subsequence, to the quasi-continuous representative \cite[\S4.8]{EG15}. Hence the two agree quasi-everywhere, and the subharmonic representative is quasi-continuous. The same holds for a function that becomes subharmonic after the addition of a smooth function. A tilde denotes the quasi-continuous representative.

\begin{lemma}[Pairing and chain rule]\label{lem:pairing}
Let $O\subset\RR^n$ be open and let $Y_1,\dots,Y_m\in H^1_\loc(O)\cap L^\infty_\loc(O)$ satisfy $\Delta Y_i=\nu_i+h_i$ in $\mathcal{D}'(O)$, where $h_i\in L^1_\loc(O)$ and $\nu_i$ is a signed Radon measure on $O$ whose total variation vanishes on sets of capacity zero.
\begin{enumerate}
\item[(a)] If $\psi\in H^1(O)\cap L^\infty(O)$ has compact support in $O$, then $-\int\nabla Y_i\cdot\nabla\psi=\int\tilde\psi\,d\nu_i+\int\psi h_i$.
\item[(b)] If $F\in C^2(\RR^m)$, then $F(Y)\in H^1_\loc(O)\cap L^\infty_\loc(O)$, the quasi-continuous representative of $F(Y)$ is $F(\tilde Y)$, and in $\mathcal{D}'(O)$
\[
 \Delta F(Y)=\sum_i\partial_iF(\tilde Y)\,\nu_i+\sum_i\partial_iF(Y)\,h_i+\sum_{i,k}\partial_{ik}F(Y)\,\nabla Y_i\cdot\nabla Y_k.
\]
\end{enumerate}
\end{lemma}
\begin{proof}
(a) The mollifications $\psi_k$ of $\psi$ are bounded by $\|\psi\|_\infty$, supported in a fixed compact subset of $O$ for large $k$, and converge to $\psi$ in $H^1$, hence along a subsequence almost everywhere and to $\tilde\psi$ quasi-everywhere \cite[\S4.8]{EG15}, \cite[\S2.1]{FOT11}. Let $k\rightarrow\infty$ in $-\int\nabla Y_i\cdot\nabla\psi_k=\int\psi_k\,d\nu_i+\int\psi_kh_i$, with $H^1$ convergence on the left and dominated convergence on the right, since $|\nu_i|$ vanishes on the exceptional set.

(b) Fix $O'\Subset O$. As $Y$ is bounded on $O'$, we may assume $F\in C^2_c(\RR^m)$. The chain rule \cite[Lemma 7.5]{GT01}, whose proof applies verbatim to vector-valued $Y$, gives $\nabla F(Y)=\sum_i\partial_iF(Y)\nabla Y_i$ and $\nabla[\partial_iF(Y)]=\sum_k\partial_{ik}F(Y)\nabla Y_k$. As a continuous function of quasi-continuous functions, $F(\tilde Y)$ is the quasi-continuous representative of $F(Y)$. For $\varphi\in C^\infty_c(O')$,
\[
 -\int\nabla F(Y)\cdot\nabla\varphi
 =-\sum_i\int\nabla Y_i\cdot\nabla\big(\varphi\,\partial_iF(Y)\big)
 +\sum_i\int\varphi\,\nabla Y_i\cdot\nabla\big(\partial_iF(Y)\big).
\]
Apply (a) to the first sum, with $\psi=\varphi\,\partial_iF(Y)$ and $\tilde\psi=\varphi\,\partial_iF(\tilde Y)$.
\end{proof}

The next lemma is a form of Kato's inequality for functions whose Laplacian is a measure \cite{BP04}.

\begin{lemma}[Kato-type inequality]\label{lem:kato}
Let $O\subset\RR^n$ be open and $w\in H^1_\loc(O)\cap L^\infty_\loc(O)$ with $\tilde w\geq0$ quasi-everywhere. Suppose that $\Delta w=\nu_1-\nu_2$ with positive Radon measures $\nu_1,\nu_2$ on $O$ that vanish on sets of capacity zero. Then $\nu_2\leq\nu_1$ on the Borel set $\{\tilde w=0\}$.
\end{lemma}
\begin{proof}
We test $\Delta w$ against cutoffs of $w$ near zero. Let $0\leq\varphi\in C^\infty_c(O)$ and $\epsilon>0$. The function $\psi_\epsilon=\varphi(1-w/\epsilon)_+$ is bounded, compactly supported and in $H^1$, with $\tilde\psi_\epsilon=\varphi(1-\tilde w/\epsilon)_+$ and $\nabla\psi_\epsilon=(1-w/\epsilon)_+\nabla\varphi-\epsilon^{-1}\varphi\mathbf{1}_{\{w<\epsilon\}}\nabla w$ \cite[Lemma 7.6]{GT01}. Lemma \ref{lem:pairing}(a) gives
\[
 \int\tilde\psi_\epsilon\,d(\nu_1-\nu_2)=-\int(1-w/\epsilon)_+\nabla w\cdot\nabla\varphi+\frac1\epsilon\int_{\{w<\epsilon\}}\varphi|\nabla w|^2
 \geq-\int(1-w/\epsilon)_+\nabla w\cdot\nabla\varphi.
\]
As $\epsilon\downarrow0$, the right side tends to zero, since $(1-w/\epsilon)_+\rightarrow\mathbf{1}_{\{w=0\}}$ and $\nabla w=0$ almost everywhere on $\{w=0\}$ \cite[Lemma 7.7]{GT01}. On the left, $\tilde\psi_\epsilon\rightarrow\varphi\mathbf{1}_{\{\tilde w=0\}}$ quasi-everywhere, hence $(\nu_1+\nu_2)$-almost everywhere, with bound $\varphi$. Hence $\int_{\{\tilde w=0\}}\varphi\,d(\nu_1-\nu_2)\geq0$ for every such $\varphi$.
\end{proof}

\section{Compactness of normalized potentials and recentering kernels}\label{sec:limits}

\subsection{Preliminary estimates}

The following estimate ensures uniform integrability of logarithmic growth increments, both in the realization argument of \S\ref{sec:variational} and in the proof of compactness of the class of invariant distributions.

\begin{lemma}\label{lem:cubes}
For positive locally finite measures $\mu,\eta$ on $\RR^n$ and $r>0$,
\begin{align}
 \int\frac{(g_{r^2}*\eta)(x)}{\mu(B(x,r))}\,\mu(dx)&\leq C_nr^{-n}\eta(\RR^n),\label{eq:cube1}\\
 \int\frac{g_{r^2}(z-x)(g_{r^2}*\eta)(x)}{\mu(B(x,r))}\,\mu(dx)&\leq C_nr^{-n}(g_{2r^2}*\eta)(z).\label{eq:cube2}
\end{align}
\end{lemma}
\begin{proof}
Partition $\RR^n$ into cubes $Q$ of diameter less than $r$. On $Q$ the denominator is at least $\mu(Q)$, so each integral is at most the sum over $Q$ of the supremum of its numerator on $Q$. Since $\sum_Q\sup_{x\in Q}g_{r^2}(x-w)\leq C_nr^{-n}$ uniformly in $w$, integration in $w$ against $\eta$ gives \eqref{eq:cube1}. For \eqref{eq:cube2}, use
\[
 g_{r^2}(z-x)g_{r^2}(x-w)=g_{2r^2}(z-w)\,g_{r^2/2}\big(x-(z+w)/2\big)
\]
and the same bound for $g_{r^2/2}$.
\end{proof}

\subsection{Limits of recentering kernels}

Let $\mathfrak{M}$ denote the space of positive Radon measures on $\RR^n$ with the vague topology, a Polish space \cite[Theorem A2.3]{Kal02}.

\begin{lemma}\label{lem:kernel}
Let $u_j\geq0$ with $\int u_jg=1$ and $u_j\rightarrow u$ in $L^2(g)$, where $u$ is subharmonic and nonconstant. Let $\delta_j\geq0$ with $\delta_j\rightarrow0$, let $\sigma_j\in\mathfrak{M}$ satisfy $\sigma_j\leq\Delta u_j+\delta_j\,dx$ and $\sigma_j\rightarrow\Delta u$ vaguely, and let $z_j\rightarrow z$ in $\RR^n$. Then $D_u=\Delta\mathsf{P}_1u$, $(\mathsf{P}_1\sigma_j)(z_j)\rightarrow D_u(z)>0$, and the probability measures
\[
 \pi_j(db)=\frac{g(z_j-b)\,\sigma_j(db)}{(\mathsf{P}_1\sigma_j)(z_j)}\quad\text{converge weakly to}\quad
 \pi_{u,z}(db)=\frac{g(z-b)\,\mu_u(db)}{D_u(z)}.
\]
\end{lemma}
\begin{proof}
Cauchy--Schwarz, applied to the Gaussian kernel and its derivatives divided by $g$, gives local uniform convergence of every derivative of $\mathsf{P}_1u_j$ to that of $\mathsf{P}_1u$. For any nonnegative $v\in L^2(g)$ with $\Delta v+\delta\geq0$, test the measure against $\zeta_Rg(z-\cdot)$ and let $R\rightarrow\infty$. The measure integral converges monotonically, while the differentiated test functions are bounded by $C_z(1+|b|^2)g(z-b)$, integrable against $v$ by Cauchy--Schwarz. Hence
\[
 \mathsf{P}_1(\Delta v+\delta)(z)=\Delta\mathsf{P}_1v(z)+\delta.
\]
With $v=u$, this gives $D_u=\Delta\mathsf{P}_1u>0$. With $v=u_j$, it gives $\limsup_j(\mathsf{P}_1\sigma_j)(z_j)\leq D_u(z)$. Vague convergence and local uniform convergence of the Gaussian weights give convergence of the weighted integrals against every compactly supported continuous function. By positivity the lower limit of their total masses is at least $D_u(z)$. Thus, the total masses converge and the normalized measures converge vaguely to the stated probability measure. Since the limit has mass one, the convergence is weak.
\end{proof}

We shall use the continuity of $(u,z,b)\mapsto(\mathcal{T}_bu,z-b)$ from $\{u\in L^2(g):u\geq0,\ u\neq0\}\times\RR^n\times\RR^n$ to $L^2_\loc\times\RR^n$, which holds because $L^2(g)\hookrightarrow L^2_\loc$ is continuous, translation is jointly continuous on $L^2_\loc\times\RR^n$, and $(u,b)\mapsto(\mathsf{P}_1u)(b)$ is continuous and positive.

\begin{lemma}\label{lem:postlimit}
For each $j$, let $(U_j,Z_j,\sigma_j,\delta_j)$ be a random element of $L^2(g)\times\RR^n\times\mathfrak{M}\times[0,\infty)$ with the following properties.
\begin{enumerate}
\item Almost surely $U_j\geq0$, $\int U_jg=1$, $\Delta U_j+\delta_j\geq0$, and $\sigma_j\leq\Delta U_j+\delta_j\,dx$. Moreover, $\sigma_j\neq0$ unless $U_j\equiv1$.
\item The vector $Z_j$ has law $\gamma_n$ and is independent of $U_j$.
\item $\delta_j\rightarrow0$ in probability, and $\langle\sigma_j-\Delta U_j,\varphi\rangle\rightarrow0$ in probability for every $\varphi\in C^\infty_c(\RR^n)$.
\item We have $U_j\rightarrow U$ in law in $L^2(g)$. Let $\Pi$ be the law of $U$.
\item If, conditionally on $(U_j,Z_j,\sigma_j,\delta_j)$, $B_j$ has law $\pi_j(db)=g(Z_j-b)\sigma_j(db)/(\mathsf{P}_1\sigma_j)(Z_j)$ when $U_j\not\equiv1$ and $B_j=0$ when $U_j\equiv1$, then $(\mathcal{T}_{B_j}U_j,Z_j-B_j)$ has the same law as $(U_j,Z_j)$.
\end{enumerate}
Then $\Pi$-almost every $U$ is a nonnegative subharmonic function with $\int Ug=1$, and the recentering of Definition \ref{def:admissible}, with $B=0$ on $\{U\equiv1\}$, preserves $\Pi\otimes\gamma_n$.
\end{lemma}
\begin{proof}
By (v), $\E|B_j|^2\leq4n$, since both Gaussian displacements have law $\gamma_n$. Also (i) gives $\sigma_j(B(0,R))\leq C_R(\|U_j\|_{L^2(g)}+\delta_j)$ by testing with $\zeta_R$. The local mass bounds give tightness in the vague topology, so by (iii), (iv), and Skorokhod's theorem \cite[Theorem 4.30]{Kal02}, along a subsequence we may couple $(U_j,Z_j,\sigma_j,\delta_j)\rightarrow(U,Z,\sigma,0)$ almost surely. After passing to a further subsequence if necessary, the convergence in probability in (iii) holds almost surely for a countable determining family in $C_c^\infty$. Testing against this family gives $\sigma=\Delta U\geq0$ by (i) and (iii). The mean-one and nonnegativity conditions pass to the limit, and $(U,Z)\sim\Pi\otimes\gamma_n$ by independence.

Let $H$ be bounded continuous on $L^2_\loc\times\RR^n$ and vanish on $\{1\}\times\RR^n$. By (v), $\E H(U_j,Z_j)=\E I_j$, where
\[
 I_j=\int H(\mathcal{T}_bU_j,Z_j-b)\,\pi_j(db)
\]
and we set $\pi_j=\delta_0$ on the constant component. On $\{U\neq1\}$, Lemma \ref{lem:kernel} gives weak convergence of $\pi_j$, while continuity of recentering gives uniform convergence of the integrands on compact sets. Thus, $I_j\rightarrow\int H(\mathcal{T}_bU,Z-b)\,\pi_{U,Z}(db)$. On $\{U=1\}$, the integral over $|b|\leq R$ tends to zero by the same continuity, and its complement is bounded in expectation by $4n\|H\|_\infty/R^2$. Bounded convergence and then $R\rightarrow\infty$ show that this component contributes zero.

It follows that $\E H(U,Z)=\E H(\mathcal{T}_BU,Z-B)$ for every such $H$, with $B$ drawn from $\pi_{U,Z}$ off the constant component and $B=0$ on it. Multiplying arbitrary bounded continuous tests by continuous cutoffs increasing to the indicator of the complement of the closed set $\{1\}\times\RR^n$ shows that the two laws agree there. They also agree on the constant component: recentering fixes that profile and cannot send a nonconstant potential to a constant one. Finally, the continuous injection $L^2(g)\hookrightarrow L^2_\loc$ is a Borel isomorphism onto its image by the Lusin--Souslin theorem \cite[Theorem 15.1]{Kec95}. In particular, the recentered potential belongs to $L^2(g)$ almost surely, since its law in $L^2_\loc$ agrees with the law of $U$. The asserted equality of laws therefore holds in $L^2(g)\times\RR^n$.
\end{proof}

\subsection{Compactness and continuity}

The set $\overline{\mathcal{P}}_n$ consists of the laws satisfying (i) and (ii) of Definition \ref{def:admissible} on the class of nonnegative subharmonic functions $u$ with $u\in L^2(g)$ and $\int ug=1$, with recentering point $B=0$ on the constant profile.

\begin{proposition}\label{prop:compact}
The set $\overline{\mathcal{P}}_n$ is compact in the weak topology of laws on $L^2(g)$. For every $0<r<1$, there is a constant $C_{n,r}$ such that
\begin{equation}\label{eq:uniform-inverse-mean}
 \sup_{\Pi\in\overline{\mathcal{P}}_n}\int M_u(r)^{-1}\,d\Pi(u)\leq C_{n,r}.
\end{equation}
In particular, $\mathcal{G}$ is continuous on $\overline{\mathcal{P}}_n$.
\end{proposition}
\begin{proof}
By \eqref{eq:growthlaw} on the nonconstant part, every $\Pi\in\overline{\mathcal{P}}_n$ has $\E_\Pi\mathcal{R}(U)\leq2$. The sublevel sets of $\mathcal{R}$ in the class of nonnegative normalized functions are compact by \eqref{eq:profileent}, so Markov's inequality makes $\overline{\mathcal{P}}_n$ tight.

Let $\Pi_j\in\overline{\mathcal{P}}_n$ converge weakly to $\Pi$. Nonnegativity, subharmonicity in the distributional sense, and the mean-one condition pass to the limit in $L^2(g)$. For $0<r<1$, $\mathcal{S}_r$ is continuous on this class, because $u\mapsto u(r\,\cdot)$ is bounded on $L^2(g)$ (use $g(y/r)\leq g(y)$) and $M_u(r)>0$ depends continuously on $u$. Thus, $\Pi$ is dilation invariant. Lemma \ref{lem:postlimit} applies to $(U_j,Z_j)\sim\Pi_j\otimes\gamma_n$, $\sigma_j=\Delta U_j$, and $\delta_j=0$, giving recentering invariance. Hence $\overline{\mathcal{P}}_n$ is closed and tight, and therefore compact by Prohorov's theorem \cite[Theorem 16.3]{Kal02}.

It remains to verify \eqref{eq:uniform-inverse-mean}. It suffices to consider $\Pi\in\mathcal{P}_n$, since the constant profile contributes one to the integral. Fix $0<r<1$. The heat representation at the origin gives
\[
 M_u(r)=\frac12\int_0^{r^2}(\mathsf{P}_s\mu_u)(0)\,ds\geq c_{n,r}\mu_u(B(0,1)),\qquad
 1-M_u(r)\leq C_{n,r}d_u.
\]
The lower bound follows by integrating over $r^2/2\leq s\leq r^2$, and the upper bound uses $g_s\leq r^{-n}g$ for $r^2\leq s\leq1$. In particular,
\[
 M_u(r)^{-1}\leq1+C_{n,r}\frac{d_u}{\mu_u(B(0,1))}.
\]
The denominator is positive almost surely by Theorem \ref{thm:growth}. Recentering cancels the normalization in the ratio, so by \eqref{eq:recenter-integral} and \eqref{eq:cube2} with radius one,
\begin{align*}
 \int\frac{d_u}{\mu_u(B(0,1))}\,d\Pi(u)
 &=\iint\int\frac{g(z-x)D_u(x)}{D_u(z)\,\mu_u(B(x,1))}\,\mu_u(dx)\,d\gamma_n(z)\,d\Pi(u)\\
 &\leq C_n\iint\frac{(\mathsf{P}_2\mu_u)(z)}{D_u(z)}\,d\gamma_n(z)\,d\Pi(u)=C_n.
\end{align*}
Indeed, the last integral is the recentering average of $g_2(z-x)/g(z-x)$, so it equals $\int(g_2/g)\,d\gamma_n=1$. All the integrands are nonnegative, and these applications of the recentering identity are justified by truncation and monotone convergence. This proves \eqref{eq:uniform-inverse-mean}.

For $0<r<1$, $u\mapsto-\log M_u(r)$ is continuous and nonnegative on the normalized subharmonic class. By \eqref{eq:uniform-inverse-mean} its integrals are uniformly integrable, since $\log y=o(y)$ as $y\rightarrow\infty$. Taking $r=1/2$ proves continuity of $\mathcal{G}$ under weak convergence.
\end{proof}

\section{The weak contact area formula}\label{sec:contact-regularity}

We justify the change of variables in Theorem \ref{thm:signed-contact} for the weak potentials of the variational theorem. By \eqref{eq:weighted-hessian} and local $H^1$ convergence,
\[
 V^2\in W^{2,1}_\loc,\qquad D^2(V^2)=2VH_V+2\nabla V\otimes\nabla V.
\]
Since $V$ is locally bounded and belongs to $H^1_\loc$, also $V^2\in H^1_\loc$. On each band of values bounded away from zero, compose $V^2$ with a smooth truncation of the square root with bounded first and second derivatives. The second-order Sobolev chain rule applies: its quadratic first-derivative term is locally integrable since $\nabla(V^2)\in L^2_\loc$. The resulting $W^{2,1}_\loc$ function agrees with $V$ on the band and has approximate derivatives $\nabla V,H_V$ almost everywhere there.

At a common Lebesgue point $x$ of a $W^{2,1}$ function and its derivatives, subtract its quadratic Taylor polynomial and call the remainder $W$. The mean absolute Hessian of $W$ on $B(x,s)$ is $o(1)$ as $s\downarrow0$. By Poincar\'e, the mean oscillation of $\nabla W$ on each ball of radius $2^{-j}s$ is $o(2^{-j}s)$, uniformly as $s\downarrow0$. Telescoping the averages on these balls to their limit $\nabla W(x)=0$ gives mean absolute gradient $o(s)$. Applying Poincar\'e again, the mean oscillation of $W$ on the same balls is $o((2^{-j}s)^2)$. Telescoping to $W(x)=0$ gives mean absolute value $o(s^2)$. At density points of the band an upper $C^2$ support must therefore have the same slope and a Hessian at least the approximate Hessian: otherwise its Taylor difference on a cone contradicts these estimates.

We first construct the contact map on all sources, including those where the weak derivatives are not yet known to exist. Fix a bounded exhaustion of strict contact pairs $(x,y,\lambda)$ on which $V(x)$, $\lambda$ and $|x-y|$ are bounded above and below by positive constants, and $x,y$ are bounded. The upper support at each source is $V(x)h(\lambda|z-y|)/h(\lambda|x-y|)$. Its gradient $p_x$ at $x$ has magnitude $\lambda a(\lambda|x-y|)V(x)>0$. On a ball of common positive radius about $x$, its first-order Taylor remainder is bounded above by $C|z-x|^2$, since $h'$ is locally Lipschitz and the displacement is bounded away from zero. Thus,
\[
 V(z)-V(x)-p_x\cdot(z-x)\leq C|z-x|^2.
\]
The submean inequality implies that the mean of the left side over a ball about $x$ is nonnegative. Hence its mean absolute value is $O(s^2)$ on balls of radius $s$ sufficiently small. We call this the mean affine estimate. This also shows that $p_x$ is independent of the chosen upper support: subtract the two affines, divide the mean absolute difference by $s$, and let $s\downarrow0$. For two source points $x,x'$ at distance $s$, compare these affines on the intersection of the balls of radius $2s$. The mean absolute difference is $O(s^2)$, which by norm equivalence on affine functions on a ball of radius comparable to $s$ gives $|p_x-p_{x'}|=O(s)$. Evaluating the two upper supports at the other source gives $|V(x)-V(x')|=O(s)$. Uniform bounds give the Lipschitz estimates also for pairs at larger distances. Thus, values and slopes are Lipschitz on each exhausted source set, and $|p_x|$ is bounded below. At every such source put $\ell=V(x)/|p_x|$ and $v=p_x/|p_x|$.

The contact slope is Borel on the set of sources: it is recovered as the limit of gradients of convolution with a smooth radial compactly supported approximate identity, by the mean affine estimate. Define this limit wherever it exists and use a fixed value elsewhere. With $r=\lambda|x-y|a(\lambda|x-y|)$, the upper support slope implies $y=x-r\ell v$, $\lambda=1/(\ell a(q(r)))$, even at exceptional sources. Conversely these formulas and the contact inequality with strict value ratio describe the Borel set of pairs $(x,r)$ to be mapped. The inequality against a continuous upper support is equivalent to its almost everywhere version, by the submean inequality, and hence can be tested by integration on bounded balls. On each exhaustion the augmented map \eqref{eq:augmented-ray}, defined using the contact slope, is Lipschitz in $(x,r)$: the restrictions of $V,p_x$ are Lipschitz and all the scalar denominators are bounded away from zero. We may take a countable disjoint Borel partition of the contact set into these pieces and use Lipschitz extensions on each piece.

For the differential of the augmented map, use the $W^{2,1}_\loc$ truncated square root on a positive-value band as above. At almost every point of each contact piece in the product variables $(x,r)$, the piece has density one and the truncated Sobolev function and its gradient are approximately differentiable, by Fubini. Their spatial approximate differentials are $\nabla V,H_V$, and their displacement derivatives are zero. The mean affine estimate identifies the contact slope with $\nabla V$ at these points. As two approximately differentiable functions agreeing on a set of density one have the same approximate differential there, the Lipschitz extensions of $V,p_x$ have these same derivatives. The chain rule gives the derivative matrix and Jacobian in \S\ref{sec:contact}.

The exceptional spatial set is Lebesgue null, so its product with the displacement interval is null in dimension $n+1$, as are the finitely many values of $r$ where $C$ is not smooth. On each Lipschitz piece its image under the augmented map is also null in dimension $n+1$. Defining the map by the support slopes at exceptional sources therefore ensures that these sources contribute no additional target mass. Every strict target-cost pair is in the image of the full map, because the envelope attains its maximum at a nonzero displacement. At a differentiability point of $\log E_\lambda(V,y)$ the formulas for its spatial and cost derivatives in \S\ref{sec:contact} determine the unique source and displacement. Since the log envelope is locally Lipschitz, this holds for almost every target-cost pair. Thus, outside the null images and the nondifferentiability set, the map on the disjoint pieces covers the strict target-cost set with multiplicity one. The ordinary Lipschitz area formula on these pieces proves the desired change of variables for every nonnegative measurable weight, by summing over the pieces.

\section{Numerical bounds in low dimensions}\label{sec:finite-certificates}

The finite computation in Proposition \ref{prop:cap-certificates} is performed by \texttt{verify\_cap\_bounds.py} \cite{BJ26code}. It uses integer interval arithmetic with outward rounding on the grid $2^{-128}\mathbb{Z}$ and exact rational input. For polynomial positivity on an interval of one sign, replace interval coefficients by the endpoints minimizing their monomials, then test positivity of the Bernstein coefficients of the resulting rational polynomial, bisecting as needed.

\begin{proposition}\label{prop:cap-certificates}
In dimensions three, four, and five we have $w_3<0.083$, $w_4<0.099$, and $w_5<0.107$, respectively.
\end{proposition}
\begin{proof}
Set $N=n-1$, $\beta=1-1/N$ and $\lambda=1+1/N$. The law of $\kappa$ under $\mathfrak{f}$ has mean $w_n/(1+w_n)$. By Lemma \ref{lem:renorm}, it suffices to find $\theta>0$ and an admissible $f$ for which
\begin{equation}\label{eq:two-piece-test}
 k+\theta\Psi_{f,N}(k)<W/(1+W)\quad\text{for all }k\in\RR,
\end{equation}
where $W$ is the desired bound for $w_n$.
For $M>2$ and $0<\rho<1$ put $x(r)=2+(M-1)r$ and $p=M/(M-1)$. Take $f=1$ on $[0,\rho]$ and $f(r)=(x(\rho)/x(r))^p$ on $[\rho,2]$. Then $\mathsf{A}=C-1/r$ is zero on the first interval and $M$ on the second. We use the following rational parameters.
\[
\begin{array}{c|cccc}
 n&M&\rho&\theta&W\\\hline
 3&62&5/29&80/51&83/1000\\
 4&18&7/30&6/5&99/1000\\
 5&12&11/40&17/16&107/1000
\end{array}
\]

We first justify the corner at $\rho$. Smooth the jump in $\mathsf{A}$ by a monotone transition on $[\rho,\rho+\epsilon]\subset[0,1]$ and solve
$(\log f_\epsilon)'=-\mathsf{A}_\epsilon/[2+(\mathsf{A}_\epsilon-1)r]$ with $f_\epsilon(0)=1$. Then $f_\epsilon+rf_\epsilon'>0$ on $[0,2)$, $C_\epsilon\geq1$, and $f'_\epsilon(2)=-f_\epsilon(2)/2$. The weights converge uniformly to $f$ and their derivatives converge in $L^1$. On any compact curvature interval the integral defining the clipping correction is supported away from $r=0$, so $\Psi_{f_\epsilon,N}\rightarrow\Psi_{f,N}$ uniformly there. For $k\leq -N/\rho$ the transverse cutoff lies in the constant part of the weight, giving $\Psi_{f_\epsilon,N}=1-\beta k$. For $k\geq M/\lambda$, \eqref{eq:dimension-derivative} gives $\Psi'_{f_\epsilon,N}\leq-2$. The table satisfies $\beta\theta<1$ and $2\theta\geq1$. Thus, a strict uniform margin in \eqref{eq:two-piece-test} on $[-N/\rho,M/\lambda]$ establishes the inequality for an admissible smooth approximation on all of $\RR$.

For $-N/\rho\leq k\leq-N/2$, both the boundary term in $T_{f,N}$ and the clipping term vanish. The left side of \eqref{eq:two-piece-test} becomes
\[
 k+\theta(-k)(1-\beta k)I(k),\qquad
 I(k)=\int_0^{-N/k}f(r)(1+rk/N)^{N-1}\,dr .
\]
The integral increases with $k$. On a subinterval $[l,h]$ we use the upper bound $h+\theta(-l)(1-\beta l)I(h)$. On $[-N/2,M/\lambda]$ the uncorrected term $T_{f,N}$ is a polynomial in $k$ whose coefficients depend on $f(2)$ and the moments of $f$ up to order $N-1$. Clipping occurs only on the constant part of the weight, for $k>1/\rho$. Its contribution is
\[
 k\int_1^{k\rho}\frac{(y-1)(1+y/N)^N}{y^2}\,dy .
\]
This is a polynomial in $k$ because the coefficient of $y^{-1}$ in the integrand vanishes. We check the resulting two polynomials on $[-N/2,1/\rho]$ and $[1/\rho,M/\lambda]$.

For $b\in[\rho,2]$ the moment $\int_0^b r^i f(r)\,dr$ equals
\[
 \frac{\rho^{i+1}}{i+1}
 +\frac1{(M-1)^{i+1}}\sum_{j=0}^i\binom ij(-2)^{i-j}
 \frac{x(b)^{j+1} f(b)-x(\rho)^{j+1}}{j+1-p}.
\]
The program evaluates these moments at rational $b$. Here $f(b)=z^{M/(M-1)}$ with $z=x(\rho)/x(b)$ rational. Thus, $u\leq2^{128}f(b)<u+1$, where $u$ is the integer part of the $(M-1)$-st root of $2^{128(M-1)}z^M$. The integer root is certified by checking $u^{M-1}\leq2^{128(M-1)}z^M<(u+1)^{M-1}$. Bisection certifies the negative-curvature upper bounds and Bernstein positivity of $W/(1+W)$ minus each polynomial. For each row the finite strict inequalities yield a uniform margin in \eqref{eq:two-piece-test}. The arithmetic and certification output are documented with the code.
\end{proof}

\section*{Development of the results and AI assistance}

This project began in mid-October 2026, when R.J., motivated by the challenges posed in \cite{ABG26}, used Claude Opus~5.5 (Anthropic) to find an adaptive form of Bourgain's alternative giving an exponential lower bound on $b_n$. Over the following weeks we developed this argument with Claude Fable~5.2, Claude Opus~5.5, GPT-6, and GPT-6.2 (OpenAI), and by late November it gave a two-decimal bound on $b_3$.

In early December we turned to a different approach, based on modifying the Green potential and studying its normalized blow-ups. Within a few days we obtained a lower bound on $b_n$ independent of the dimension, and then improved it in several stages to the bound $1-e^{-2}$ and the strict inequality of Theorem \ref{thm:main}. Throughout, we chose the directions to pursue, compared the successive versions of the argument, identified the ideas around which to organize the paper, and decided its scope and which results to include. Each new version of the argument was reviewed in separate sessions that had not produced it.

The text of the manuscript, including the proofs, was drafted with Claude Opus~5.5, Claude Fable~5.2, GPT-6, and GPT-6.2, and revised through several rounds that we directed and reviewed. We are responsible for the content of this paper.

\raggedbottom
\bibliography{drop}
\bibliographystyle{amsalpha}

\end{document}